\documentclass[11pt,a4paper]{amsart}

\usepackage[a4paper,
            left=2cm,
            right=2cm,
            top=2cm,
            bottom=2cm]{geometry}
\usepackage{hyperref}
\usepackage{cleveref}
\usepackage{newtxtext}
\usepackage{newtxmath}
\usepackage{tikz}
\usetikzlibrary{cd}
\usepackage[mathscr]{euscript}
\usepackage{mathtools}
\usepackage{subcaption}
\usepackage{adjustbox}

\usepackage{algorithm}
\usepackage{algorithmic}

\usepackage{enumitem}
\usepackage[bbgreekl]{mathbbol}
\DeclareSymbolFontAlphabet{\mathbbm}{bbold}
\DeclareSymbolFontAlphabet{\mathbb}{AMSb}%

\DeclareFontFamily{U}{bbold}{}
\DeclareFontShape{U}{bbold}{m}{n}{%
  <-5.5> bbold5 <5.5-6.5> bbold6 <6.5-7.5> bbold7 <7.5-8.5> bbold8
  <8.5-9.5> bbold9 <9.5-11.5> bbold10 <11.5-16> bbold12 <16-> bbold17}{}

\newcommand{\graf}{\mathsf{\Gamma}}
\newcommand{\grafd}{\mathsf{\Delta}}
\newcommand{\grafl}{\mathsf{\Lambda}}

\newcommand{\sfC}{\mathsf{C}}

\newcommand{\sfF}{\mathsf{F}}
\newcommand{\sfK}{\mathsf{K}}
\newcommand{\sfP}{\mathsf{P}}

\newcommand{\sfS}{\mathsf{S}}
\newcommand{\sfT}{\mathsf{T}}

\newcommand{\sft}{\mathsf{t}}
\newcommand{\sfu}{\mathsf{u}}
\newcommand{\sfr}{\mathsf{r}}
\newcommand{\sfv}{\mathsf{v}}
\newcommand{\sfw}{\mathsf{w}}
\newcommand{\sfx}{\mathsf{x}}
\newcommand{\sfy}{\mathsf{y}}

\newcommand{\bbB}{\mathbb{B}}
\newcommand{\bbF}{\mathbb{F}}

\newcommand{\bbZ}{\mathbb{Z}}

\newcommand{\cI}{\mathcal{I}}

\newcommand{\cRI}{\mathcal{RI}}

\newcommand{\cUC}{\mathrm{UC}}
\newcommand{\cUD}{\mathrm{UD}}
\newcommand{\cUK}{\mathrm{UK}}
\newcommand{\cUP}{\mathrm{UP}}

\newcommand{\bfv}{\mathbf{v}}

\newcommand{\barbfv}{\bar{\mathbf{v}}}

\newcommand{\barbfu}{\bar{\mathbf{u}}}

\newcommand{\interior}[1]{\mathring{#1}}

\newcommand{\grapegraph}{\mathscr{G}\mathsf{rape}}

\newcommand{\larg}{\mathsf{large}}
\newcommand{\norm}{\mathsf{normal}}
\newcommand{\rich}{\mathsf{rich}}

\newcommand{\grape}[2][0]{
\draw[thick, fill] (#2.center) circle(2pt) -- +({30+#1}:0.5) circle(2pt) +(0,0) -- +({-30+#1}:0.5) circle(2pt);
\draw[thick] (#2.center) +({30+#1}:0.5) arc ({120+#1}:{-120+#1}:{0.5 / sqrt(3)});
}

\DeclareMathOperator{\val}{val}

\newcommand\loops\ell
\newcommand\itimes{\mathbin{\interior{\times}}}

\newcommand{\qisom}{\simeq_{\mathrm{q.i.}}}
\renewcommand\bar\overline

\numberwithin{equation}{section}

\theoremstyle{plain}
\newtheorem{theorem}[equation]{Theorem}
\newtheorem{lemma}[equation]{Lemma}
\newtheorem{corollary}[equation]{Corollary}
\newtheorem{proposition}[equation]{Proposition}
\newtheorem{claim}[equation]{Claim}
\newtheorem{maintheorem}{Theorem}

\newtheorem{introcor}[maintheorem]{Corollary}

\theoremstyle{definition}
\newtheorem{definition}[equation]{Definition}

\newtheorem{convention}[equation]{Convention}

\newtheorem{example}[equation]{Example}

\theoremstyle{remark}
\newtheorem{remark}[equation]{Remark}

\AddToHook{env/theorem/begin}{\crefalias{equation}{theorem}}
\AddToHook{env/lemma/begin}{\crefalias{equation}{lemma}}
\AddToHook{env/corollary/begin}{\crefalias{equation}{corollary}}
\AddToHook{env/proposition/begin}{\crefalias{equation}{proposition}}
\AddToHook{env/claim/begin}{\crefalias{equation}{claim}}
\AddToHook{env/definition/begin}{\crefalias{equation}{definition}}
\AddToHook{env/assumption/begin}{\crefalias{equation}{assumption}}
\AddToHook{env/convention/begin}{\crefalias{equation}{convention}}
\AddToHook{env/observation/begin}{\crefalias{equation}{observation}}
\AddToHook{env/example/begin}{\crefalias{equation}{example}}
\AddToHook{env/remark/begin}{\crefalias{equation}{remark}}
\AddToHook{env/question/begin}{\crefalias{equation}{question}}
\AddToHook{env/conjecture/begin}{\crefalias{equation}{conjecture}}

\crefname{theorem}{Theorem}{Theorems}
\crefname{lemma}{Lemma}{Lemmas}
\crefname{proposition}{Proposition}{Propositions}
\crefname{definition}{Definition}{Definitions}
\crefname{corollary}{Corollary}{Corollaries}
\crefname{example}{Example}{Examples}
\crefname{assumption}{Assumption}{Assumptions}
\crefname{remark}{Remark}{Remarks}
\crefname{conjecture}{Conjecture}{Conjectures}
\crefname{maintheorem}{Theorem}{Theorems}
\crefname{observation}{Observation}{Observations}
\crefname{convention}{Convention}{Conventions}
\crefname{claim}{Claim}{Claims}
\crefname{algorithm}{Algorithm}{Algorithms}

\usepackage{marginnote}

\begin{document}

\title[Quasi-isometry classification of two families of graph braid groups]{Quasi-isometry classification of \(2\)-braid groups\\ over bunches of grapes and \(4\)-braid groups over trees} \author{Byung Hee An} \address{Department of Mathematics Education, Kyungpook National University, Daegu, Korea} \email{anbyhee@knu.ac.kr} \author{Sangrok Oh} \address{Innovation Center for MathScience Research \& Education, Pusan National University, Busan, Korea} \email{SangrokOh.math@gmail.com}

\begin{abstract}
Motivated by the role of flats and product regions in the quasi-isometry classification of right-angled Artin and right-angled Coxeter groups, we study the same problem for graph $2$-braid groups. Since $2$-braid groups over trees are free, we consider \emph{bunches of grapes}, graphs obtained by attaching cycles at vertices of a finite tree. 

Building on our companion paper~\cite{AnO26}, in which we described maximal product subcomplexes and their intersections for graph $2$-braid groups, we introduce three types of graph operations on bunches of grapes that preserve the quasi-isometry type of the $2$-braid group. For each bunch of grapes whose $2$-braid group is nonfree, these operations yield a canonical \emph{quasi-minimal representative}. We prove that two such bunches have quasi-isometric $2$-braid groups if and only if their quasi-minimal representatives are isomorphic. Our proof uses the intersection complex both to guide the construction of quasi-isometries and to recover the quasi-minimal representative.

By applying results from our companion paper to quasi-minimal representatives, we enlarge both the class of graph $2$-braid groups known to be quasi-isometric to a right-angled Artin group and the class known not to be. As a further application, we classify $4$-braid groups over finite trees up to quasi-isometry, showing that the nonfree groups in this family realize precisely the same quasi-isometry types as the nonfree $2$-braid groups over bunches of grapes. Our classification yields algorithms for deciding quasi-isometry in both families.
\end{abstract}

\subjclass[2020]{20F65, 20F36, 20F67, 57M60} \keywords{Graph braid group, quasi-isometry, intersection complex, special cube complex}

\maketitle
\setcounter{tocdepth}{1}
\tableofcontents

\section{Introduction}\label{Sec:Intro}
A central problem in geometric group theory is to determine when two finitely generated groups in a given family are quasi-isometric. Among groups arising from nonpositively curved cube complexes, substantial progress toward such a classification has been made for right-angled Artin groups (RAAGs) \cite{BJN,BKS(a),Hua17RAAGI,Hua25RAAGII,Mar20} and right-angled Coxeter groups \cite{DT17,NT19,BX20,E24}. In this paper, we pursue the same question for \emph{graph braid groups}, whose cubical models arise naturally from configuration spaces of points on graphs. For a finite connected graph \(\graf\) with at least one edge, the graph \(n\)-braid group \(\bbB_n(\graf)\) is the fundamental group of the unordered configuration space of \(n\) points on \(\graf\). After a suitable subdivision of \(\graf\), this space deformation retracts onto the unordered discrete configuration space \(\cUD_n(\graf)\), a compact special cube complex.

Among the topics studied for graph braid groups are the homology of their configuration spaces \cite{ADCK2020} and their relationship with RAAGs, including embeddings in both directions \cite{CW,Sab07} and the question of which graph braid groups are themselves RAAGs \cite{FS08,KKP12,CD14,KLP16}. Their large-scale geometry has been studied through hyperbolicity \cite{Gen21GBG}, hierarchical hyperbolicity \cite{Ber21}, and graph-of-groups decompositions \cite{Ber23}. These geometric and algebraic questions come together in \cite{AOP26}, where an explicit hierarchically hyperbolic structure is used to study which RAAGs occur as subgroups of a given graph braid group.

In their work on the quasi-isometry classification of graph \(2\)-braid groups, Fernandes \cite{Fer12} and the second author \cite{Oh22} pursued an idea familiar from the study of RAAGs and right-angled Coxeter groups: the large-scale arrangement of flats and product regions can reveal features of the defining graph. In the two-strand case, the \emph{intersection complex} records which maximal product regions in the universal cover of the unordered discrete configuration space have a product region in common; see \Cref{Def:IntersectionComplex}. Since this complex is a quasi-isometry invariant \cite{Oh22,OhProducts}, it is natural to ask how much of the underlying graph can be recovered from the quasi-isometry type of its \(2\)-braid group.

Trees provide a natural starting point, but since their \(2\)-braid groups are free, the quasi-isometry type retains little information about the underlying tree. To pass beyond the free case while retaining the branching structure of a tree, we allow cycles to be attached at its vertices. Up to subdivision and smoothing, the resulting graphs \(\graf\) are represented by \emph{bunches of grapes}. If all the cycles are attached at a single vertex, then the \(2\)-braid group is still free. If cycles are attached at two distinct vertices, then the particles can move independently around a pair of disjoint cycles. The resulting torus is locally convex in \(\cUD_2(\graf)\), so \(\bbB_2(\graf)\) contains a copy of \(\bbZ^2\) and is no longer free.

In this paper, we classify the \(2\)-braid groups over bunches of grapes up to quasi-isometry, answering a question posed in our companion paper \cite[Question~2]{AnO26}. Although nonisomorphic bunches can have quasi-isometric \(2\)-braid groups, we show that in the nonfree case two such groups are quasi-isometric if and only if the canonical representatives of their defining graphs are isomorphic.

\subsection*{Product regions in bunches of grapes}
Following our companion paper \cite{AnO26}, we represent a bunch of grapes \(\graf\) by a pair \((\sfT,\loops)\), where \(\sfT\) is a finite tree and \(\loops:V(\sfT)\to\bbZ_{\ge0}\) records the number of triangles attached at each vertex. We call \(\sfT\) the \emph{stem}, its edges the \emph{twigs}, and the attached cycles the \emph{grapes}. Unless otherwise specified, we use the \emph{minimal simplicial model},\footnote{Among all simple graphs homeomorphic to \(\graf\), the one with the fewest vertices is unique up to isomorphism and is called the minimal simplicial model of \(\graf\); see \cite[\S5]{AnO26}.} so that every bivalent vertex of the stem carries a grape. A bunch is \emph{large} if grapes occur at two or more distinct vertices of its stem, and \emph{normal} if it is large and every leaf of the stem carries a grape. By \Cref{lemma:large}, the large bunches are precisely those whose \(2\)-braid groups are not free.

Products of disjoint cycles are the simplest examples of standard product subcomplexes in \(\cUD_2(\graf)\). More generally, if \(\graf_1\) and \(\graf_2\) are disjoint connected nontrivial leafless subgraphs of \(\graf\), then the configurations with one point in each subgraph form a product \(\graf_1\itimes\graf_2\) in \(\cUD_2(\graf)\). The products obtained in this way are precisely the \emph{standard product subcomplexes} of \(\cUD_2(\graf)\); see \Cref{Prop:ProductSubcomplexesUD2}. Those that are maximal under inclusion are called \emph{maximal product subcomplexes}, and we denote their union by \(\cUP_2(\graf)\).

In \cite{AnO26}, we showed that for a normal bunch of grapes \(\graf\), the maximal product subcomplexes of \(\cUD_2(\graf)\) are in one-to-one correspondence with the twigs of the stem and that a collection of these subcomplexes has nonempty intersection precisely when the corresponding twigs lie on a common path; see \Cref{Lem:RIconnected}. We also showed that for two normal bunches of grapes \(\graf\) and \(\graf'\), their \(2\)-braid groups are quasi-isometric if and only if the one-ended groups \(\pi_1(\cUP_2(\graf))\) and \(\pi_1(\cUP_2(\graf'))\) are quasi-isometric; see \Cref{Thm:QIbetweenGBGs}.

\subsection*{Graph operations and canonical representatives}

The correspondence between maximal product subcomplexes and twigs leads us to ask which features of the stem and the grape multiplicities can be recovered from the quasi-isometry type of the \(2\)-braid group. Our approach is first to identify graph operations that preserve this quasi-isometry type and then to use them to obtain a canonical representative.

More precisely, starting from a large bunch of grapes \(\graf\), we consider the following three types of graph operations.
\begin{enumerate}
\item \emph{Pruning and splicing twigs (see \Cref{section:eliminating}).} At this stage, we repeatedly remove a leaf of the stem carrying no grapes together with its incident twig and then splice the two twigs at each remaining bivalent vertex carrying no grapes. This gives the `normal' representative.
\item \emph{Picking grapes (see \Cref{Subsection:PickingGrapes}).} In a normal bunch, a grape at a vertex carrying \(c\) grapes is \emph{pickable} if \(c+d\ge4\), where \(d\) is the valence of the vertex in the stem. By picking such grapes one at a time or reversing these moves, we replace each leaf multiplicity \(c\) by \(\min\{c,2\}\) and set the multiplicity at every other vertex to one. As a result, we obtain the `rich' representative, in which every vertex of the stem carries at least one grape.
\item \emph{Pruning redundant substems (see \Cref{Subsection:Quasi-folding}).} In a rich bunch, consider the substems obtained by deleting a vertex of the stem and then adjoining that vertex and the corresponding twig to each component. If three or more of these substems are isomorphic by maps fixing the common vertex and preserving grape multiplicities, then we prune one of them, retaining the common vertex and its grapes. We repeat this operation until no further pruning is possible.
\end{enumerate}
By applying these operations in the order described above, we obtain a bunch of grapes in which each non-leaf vertex of the stem carries one grape, each leaf carries one or two grapes, and at each vertex no three of the substems in (3) are isomorphic in the above sense. We call the resulting bunch a \emph{quasi-minimal representative} of \(\graf\).

While it is easily seen that the first two stages determine the normal and rich representatives uniquely, different prunings at the third stage need not commute. Our first main result shows that these operations preserve the quasi-isometry type of the \(2\)-braid group and yield a canonical representative despite the choices involved in the last stage.

\begin{maintheorem}[Graph operations and canonical representatives]\label{Mainthm:Canonical}
Let \(\graf\) be a large bunch of grapes.
\begin{enumerate}
\item If \(\graf'\) is obtained from \(\graf\) by one of the operations described above, then \(\bbB_2(\graf)\) and \(\bbB_2(\graf')\) are quasi-isometric.
\item The procedure above computes a quasi-minimal representative \(\graf_{\mathsf{min}}\) of \(\graf\), unique up to isomorphism.
\end{enumerate}
In particular, \(\bbB_2(\graf)\) and \(\bbB_2(\graf_{\mathsf{min}})\) are quasi-isometric.
\end{maintheorem}

For pruning and splicing twigs, we prove the first assertion of \Cref{Mainthm:Canonical} by comparing free-product decompositions of the two braid groups and applying the Papasoglu--Whyte theorem (\Cref{PW}). For the other two operations, the key idea is to use intersection complexes to guide the gluing of quasi-isometries. When picking a grape, we work in the universal covers of \(\cUP_2(\graf)\) and \(\cUP_2(\graf')\). Since the stem is unchanged, we match lifts of maximal product subcomplexes corresponding to the same twig. These lifts are the vertices of the respective intersection complexes, and as we build an isomorphism between the two complexes, we construct quasi-isometries between the matched lifts so that the maps agree on overlaps. When pruning a redundant substem, we first carry out a similar construction for the products corresponding to the twigs incident to the vertex where the substem is attached. We then extend the resulting quasi-isometry using the graph-of-groups decomposition at that vertex (\Cref{Section:GOGdecomposition}). For details of these two constructions, see the proofs of \Cref{theorem:loop reducing,theorem:quasi folding}.


\subsection*{Rigidity and quasi-isometry classification}

By \Cref{Mainthm:Canonical}, two large bunches of grapes with isomorphic quasi-minimal representatives have quasi-isometric \(2\)-braid groups. To prove the converse, we now use the intersection complex as a quasi-isometry invariant (\Cref{theorem:IsobetInt}). In view of \Cref{Thm:QIbetweenGBGs}, it suffices to show that a quasi-minimal bunch \(\graf\) is determined up to isomorphism by the intersection complex of the universal cover of \(\cUP_2(\graf)\). Our rigidity theorem (\Cref{theorem:Quasi-minimalRepresentative}) establishes precisely this and yields the following classification.

\begin{maintheorem}[Rigidity and classification]\label{Mainthm:Classification}
For large bunches of grapes \(\graf,\graf'\), the following are equivalent:
\begin{enumerate}
\item \(\bbB_2(\graf)\) and \(\bbB_2(\graf')\) are quasi-isometric;
\item \(\graf_{\mathsf{min}}\) and \(\graf'_{\mathsf{min}}\) are isomorphic.
\end{enumerate}
\end{maintheorem}

The key to the rigidity argument is that the intersection complex records not only which maximal product subcomplexes meet but also the product structure of their intersections. For instance, among three twigs on a common path, the middle twig is the only one whose corresponding product can be omitted without changing the intersection (\Cref{lem:OrderOnSimplex}). This allows us to recover the order of the twigs along the path up to reversal. We use this order to locate the center of the stem and then recover the stem and its grape multiplicities inductively.

Although the proof of \Cref{Mainthm:Classification} uses the geometry of universal covers, deciding quasi-isometry in this case requires only computations on finite graphs. Combining \Cref{Mainthm:Canonical,Mainthm:Classification} with the elementary quasi-isometry classification of finitely generated free groups, we obtain the following corollary.

\begin{introcor}\label[corollary]{cor:introAlgorithm}
There is an algorithm which, given two bunches of grapes \(\graf\) and \(\graf'\), decides whether \(\bbB_2(\graf)\) and \(\bbB_2(\graf')\) are quasi-isometric.
\end{introcor}

\subsection*{Applications}

We apply the classification to compare graph \(2\)-braid groups with RAAGs and to classify \(4\)-braid groups over trees up to quasi-isometry.

\subsubsection*{Comparison with right-angled Artin groups}

In our companion paper \cite{AnO26}, we gave a sufficient condition for a \(2\)-braid group over a bunch of grapes to be isomorphic to a RAAG and two conditions that rule out even a quasi-isometry to a RAAG. Applying these criteria to the quasi-minimal representative gives the following consequence of \Cref{Mainthm:Canonical}; see \Cref{section:RAAGapplication}.

\begin{introcor}[\Cref{cor:QItoRAAG,cor:NotQItoRAAG}]\label[corollary]{cor:introRAAG}
Let \(\graf\) be a large bunch of grapes, and let \(\sfT_{\mathsf{min}}\) be the stem of \(\graf_{\mathsf{min}}\).
\begin{enumerate}
\item If \(\sfT_{\mathsf{min}}\) is a path, then \(\bbB_2(\graf)\) is quasi-isometric to a RAAG.
\item If \(\sfT_{\mathsf{min}}\) has two distinct vertices each adjacent to at least two leaves, or if it has three leaves whose pairwise distances are all distinct, then \(\bbB_2(\graf)\) is not quasi-isometric to any RAAG.
\end{enumerate}
\end{introcor}

For example, suppose that the stem consists of three paths of positive length joined at a common endpoint and that each vertex carries one grape. If the three paths have the same length, then pruning one of them leaves a path, so the first assertion applies. If their lengths are pairwise distinct, then no pruning is possible and the three leaves have distinct pairwise distances, so the second assertion applies. If exactly two of the lengths are equal, then neither criterion applies.

It is still an open problem to characterize the quasi-minimal bunches whose \(2\)-braid groups are quasi-isometric to RAAGs. Such a characterization would answer the question for every large bunch of grapes.

\subsubsection*{Tree \(4\)-braid groups}

Sabalka \cite[Theorem~6.9]{Sab09} showed that, for \(n=4\) or \(5\), the isomorphism type of the \(n\)-braid group over a finite tree determines the tree up to homeomorphism. To see how much of this rigidity persists under quasi-isometry for \(n=4\), we associate to each finite tree \(\grafl\) with at least one edge a bunch of grapes \(\graf(\grafl)\) whose \(2\)-braid group has the same large-scale geometry as \(\bbB_4(\grafl)\). At each vertex of valence \(d\), we attach \(\binom{d-1}{2}\) grapes, so the vertices supporting grapes are precisely the \emph{essential vertices} of \(\grafl\), that is, those of valence at least three.

\begin{maintheorem}[Tree \(4\)-braid groups]\label{Mainthm:TBGIntro} 
For every finite connected tree \(\grafl\) with at least one edge, the group \(\bbB_4(\grafl)\) is quasi-isometric to \(\bbB_2(\graf(\grafl))\). Consequently, there is an algorithm deciding whether \(\bbB_4(\grafl_1)\) and \(\bbB_4(\grafl_2)\) are quasi-isometric for two such trees \(\grafl_1,\grafl_2\).

Moreover, the quasi-isometry types of \(4\)-braid groups over trees with at least two essential vertices are precisely those of \(2\)-braid groups over large bunches of grapes.
\end{maintheorem} 

If \(\grafl\) has at least two essential vertices, then \Cref{Mainthm:Classification,Mainthm:TBGIntro} give a complete quasi-isometry invariant of \(\bbB_4(\grafl)\), namely \(\graf(\grafl)_{\mathsf{min}}\). For example, if \(\grafl\) has exactly two essential vertices, both of valence at least four, then \(\graf(\grafl)_{\mathsf{min}}\) consists of a single twig with two grapes at each endpoint. Fixing one valence and varying the other thus gives infinitely many nonfree \(4\)-braid groups that are all quasi-isometric but, by Sabalka's theorem, pairwise nonisomorphic.

The proof of the first assertion of \Cref{Mainthm:TBGIntro} also gives an isomorphism after taking the free product of \(\bbB_4(\grafl)\) with a free group:
\[\bbB_4(\grafl)*\bbF_{R_\grafl} \cong \bbB_2(\graf(\grafl)),\]
where \(R_\grafl\) is defined before \Cref{Prop:SingleEdgeStabilization}. For the last assertion, we show that if \(\graf\) is quasi-minimal, then we can adjoin leaves to its stem to obtain a tree \(\grafl\) such that \(\graf(\grafl)_{\mathsf{min}}\) and \(\graf\) are isomorphic; see \Cref{Cor:TreeRealization}.

\subsection*{Organization of the paper}

In \Cref{section:background}, we recall the results from \cite{OhProducts,AnO26} used throughout the paper, in particular the description of \(\cUP_2(\graf)\) and its intersection complexes and the reduction of the quasi-isometry problem for normal bunches of grapes to that for \(\pi_1(\cUP_2(\graf))\).

In \Cref{Section:GOGdecomposition}, we use a separating vertex to give a graph-of-groups decomposition of a free factor of the \(2\)-braid group, and in \Cref{section:PW} we give a relative version of the Papasoglu--Whyte constructions. We use these results in \Cref{section:Operations} to prove the first assertion of \Cref{Mainthm:Canonical}.

In \Cref{section:quasi-minimal}, we prove the second assertion of \Cref{Mainthm:Canonical} and deduce \Cref{Mainthm:Classification} from the rigidity theorem (\Cref{theorem:Quasi-minimalRepresentative}), which we prove in \Cref{section:QIBetweenConfSpaces}. We discuss the applications to RAAGs in \Cref{section:RAAGapplication} and prove \Cref{Mainthm:TBGIntro} in \Cref{section:TreeBraidGroups}. The appendix gives the algorithms.

Our companion paper~\cite{AnO26} and the present paper grew out of the first and second parts, respectively, of our original preprint (\href{https://arxiv.org/abs/2502.10366v1}{arXiv:2502.10366v1}).

\subsection*{Acknowledgments}
The first author was supported by the Samsung Science and Technology Foundation under Project Number SSTF-BA2022-03. The second author was supported by the BK21 FOUR program, funded by the Ministry of Education (MOE, Korea) and the National Research Foundation of Korea (NRF).

\subsection*{AI disclosure}
The original preprint was written without AI assistance. In preparing the present version, the authors used ChatGPT (GPT-6 Pro) to assist with drafting and editing the manuscript in English, checking references, and reviewing and revising parts of the mathematical arguments. The authors take full intellectual responsibility for the content of this paper.

\section{Background from the companion paper}\label{section:background}

We follow the notation of our companion paper \cite{AnO26}, recalling the results used below and a few elementary consequences. Unless otherwise stated, our defining graphs are finite and connected and have at least one edge. For a graph \(\graf\), we write \(V(\graf)\) and \(E(\graf)\) for its vertex and edge sets, respectively, and \(\val_{\graf}(\sfv)\) for the valence of \(\sfv\). A vertex of valence one is a \emph{leaf}, and a vertex of valence at least three is \emph{essential}. We call an edge incident to a leaf a \emph{hanging edge}. For a subgraph \(\grafl\subseteq\graf\), its complement \(\grafl^c=\graf\setminus\grafl\) is the subgraph induced by the vertices outside \(\grafl\). We write \(A\cong B\) when \(A\) and \(B\) are isomorphic in the relevant category, and \(A\qisom B\) when they are quasi-isometric.

\subsection{Graph braid groups and bunches of grapes}

For a graph \(\graf\), let \(\cUC_n(\graf)\) be the unordered configuration space of \(n\) distinct points on \(\graf\), so that \(\bbB_n(\graf)=\pi_1(\cUC_n(\graf))\). The unordered discrete configuration space \(\cUD_n(\graf)\) consists of configurations whose points lie in open cells with pairwise disjoint closures. Each component of \(\cUD_n(\graf)\) is a compact cube complex that is both special and weakly special \cite[Theorem~2.10]{AnO26}. We use \emph{special} in the two-sided sense of Haglund and Wise (\(A\)-special in \cite[Definition~3.2]{HW08}) and \emph{weakly special} in the sense of \cite{Hua17QuasiFlat}.

We say that \(\graf\) is \emph{sufficiently subdivided} for \(n\) strands if it has at least \(n\) vertices and
\begin{enumerate}[label=(SS\arabic*)]
\item\label{item:SS1} every path in \(\graf\) between two distinct vertices of valence other than two has length at least \(n-1\), and
\item\label{item:SS2} every cycle of \(\graf\) has length at least \(n+1\).
\end{enumerate}
Under these hypotheses \(\cUC_n(\graf)\) deformation retracts onto \(\cUD_n(\graf)\), so \(\bbB_n(\graf)\cong\pi_1(\cUD_n(\graf))\); see \cite{Abrams00} for the original discretization theorem and \cite[Theorem~2.4]{KKP12} and \cite{PS12} for the path bound in \ref{item:SS1}. For \(n=2\), the length bounds in \ref{item:SS1} and \ref{item:SS2} are \(1\) and \(3\), respectively, so every simple graph with at least two vertices is sufficiently subdivided. In particular, the minimal simplicial models used below satisfy these conditions.

Following \cite[Definition~6.1]{AnO26}, a \emph{bunch of grapes} is a pair \(\graf=(\sfT,\loops)\), where \(\sfT\) is a finite tree and \(\loops:V(\sfT)\to\bbZ_{\ge0}\) specifies the number of \(3\)-cycles attached at each vertex. The tree \(\sfT\) is called the \emph{stem}, an edge of \(\sfT\) is called a \emph{twig}, and the attached cycles are called \emph{grapes}.
As in \cite[Assumption~6.4]{AnO26}, we use the minimal simplicial model unless otherwise specified or unless we are considering a proper subgraph. In this model, every bivalent vertex \(\sfv\in\sfT\) satisfies \(\loops(\sfv)\ge1\). We give each edge unit length and consider only cubical isometries between these models, so two models are isometric if and only if they are isomorphic as graphs.

Following \cite[Assumption~6.4 and Remark~6.5]{AnO26} for the first two conditions, we call \(\graf\)
\begin{itemize}
\item \emph{large} if at least two distinct vertices of \(\sfT\) carry grapes;
\item \emph{normal} if it is large and each leaf of \(\sfT\) carries a grape;
\item \emph{rich} if it is large and each vertex of \(\sfT\) carries a grape.
\end{itemize}
We denote the three classes by \(\grapegraph_{\larg}\), \(\grapegraph_{\norm}\), and \(\grapegraph_{\rich}\), respectively, so that
\[\grapegraph_{\rich}\subseteq\grapegraph_{\norm}\subseteq\grapegraph_{\larg}.\]
For a subtree \(\sfT'\subseteq\sfT\), called a \emph{substem}, we write \(\graf_{\sfT'}=(\sfT',\loops|_{\sfT'})\) for the corresponding \emph{sub-bunch} and put \(\loops(\sfT')=\sum_{\sfv\in V(\sfT')}\loops(\sfv)\).
In particular, \(\graf_\sfv\) denotes the sub-bunch consisting of \(\sfv\) and the grapes at \(\sfv\).

\subsection{Product subcomplexes and intersection complexes}\label{subsec:productregions}

We first recall the terminology of \cite{OhProducts} for product subcomplexes and intersection complexes. Let \(Y\) be a compact connected square complex that is both special and weakly special, with the conventions of the preceding subsection; we allow \(Y\) to have dimension less than two.
\begin{itemize}
\item A \emph{product structure} in \(Y\) is a cubical local isometry \(\iota:\grafd_1\times\grafd_2\to Y\), where \(\grafd_1\) and \(\grafd_2\) are finite connected graphs with at least one edge each, and the restriction of \(\iota\) to each coordinate fiber is an embedding.
\item A \emph{product subcomplex} is a product structure up to precomposition by a product isomorphism, allowing interchange of the two factors. The structure and its class are \emph{standard} if both factors are leafless.
\end{itemize}
The complex \(Y\) is \emph{simple} if every standard product structure in \(Y\) is an embedding. We henceforth assume that \(Y\) is simple, so that each standard product subcomplex is determined by its image, with which we identify it \cite[Definition~5.1 and Theorem~5.2]{OhProducts}. A \emph{maximal product subcomplex} of \(Y\) is thus a standard product subcomplex maximal under inclusion.

For a covering map \(p:\widetilde X\to X\) and a connected subcomplex \(A\subseteq X\), we call each component of \(p^{-1}(A)\) a \emph{lift} of \(A\). Following \cite[\S2.1]{AnO26}, we call a map \(\bar\iota:\bar A\to\bar Y\) between universal covers an \emph{elevation} of a local isometry \(\iota:A\to Y\) if \(p_Y\circ\bar\iota=\iota\circ p_A\), where \(p_A\) and \(p_Y\) are the universal covering maps. If \(\iota\) is an inclusion, then its elevations identify \(\bar A\) with the lifts of \(A\) in \(\bar Y\). We use \emph{downstairs} and \emph{upstairs} to refer to \(Y\) and its universal cover \(\bar Y\), respectively.

Since \(\bar Y\) is \(\mathrm{CAT}(0)\), we may likewise identify each standard product subcomplex of \(\bar Y\) with its image, an isometrically embedded cubical product of two nontrivial leafless trees \cite[\S2.2]{OhProducts}. The maximal ones are precisely the lifts of the maximal product subcomplexes of \(Y\) \cite[Proposition~2.9]{OhProducts}. When coordinates are needed, we choose a representative product structure.

\begin{definition}[Intersection complex]\label{Def:IntersectionComplex}
For \(X=Y\) or \(X=\bar Y\), the \emph{intersection complex} \(\cI(X)\) is the labeled triangular complex\footnote{As in \cite[\S2.1, footnote~1]{AnO26}, we call a regular cell complex a triangular complex if each of its cells is an embedded simplex.} defined as follows.
\begin{enumerate}
\item \emph{Vertices.} The vertices are the maximal product subcomplexes of \(X\).
\item \emph{Simplices.} Given distinct vertices \(M_0,\ldots,M_k\), take one \(k\)-simplex \(\triangle\) for each component \(Q\) of \(M_0\cap\cdots\cap M_k\) containing a standard product subcomplex.
\item \emph{Cores and faces.} The \emph{core} \(K_\triangle\) is the unique largest standard product subcomplex in \(Q\); the component itself need not be standard. A face obtained by omitting some of the \(M_i\) corresponds to the component of the remaining intersection containing \(Q\). Thus each specified face incidence \(\tau\subseteq\triangle\) gives a factorwise inclusion \(K_\triangle\hookrightarrow K_\tau\), up to interchange of factors.
\item \emph{Labels.} The \emph{compact label} \(\operatorname{Label}(\triangle)\) is \(K_\triangle\) downstairs and \(p_Y(K_\triangle)\) upstairs, in each case with its product structure. Indeed, \(p_Y\) restricts to a universal covering from each upstairs core onto the corresponding downstairs core \cite[Theorem~5.2]{OhProducts}.
\end{enumerate}
\end{definition}

We write \(\lvert\cI(X)\rvert\) for the underlying complex, forgetting the labels. To record the core in \(X\) itself, we use the realization map
\begin{equation}\label{Eq:g_I}
\mathfrak g_{\cI}:\cI(X)\longrightarrow 2^X,
\end{equation}
which sends each point in the interior of \(\triangle\) to \(K_\triangle\). For a subcomplex of \(\cI(X)\), we take the union of the cores of its simplices.

\begin{definition}[(Iso)morphism, {\cite[Definition~4.8]{AnO26}}]\label{Def:Morphism}
Let \(Y'\) satisfy the same hypotheses as \(Y\), and choose \(X\in\{Y,\bar Y\}\) and \(X'\in\{Y',\overline{Y'}\}\). A map \(\Phi:\cI(X)\to\cI(X')\) is a \emph{morphism} if it satisfies the following conditions:
\begin{enumerate}
\item The map \(\Phi\) is combinatorial and dimension-preserving: it maps each simplex isomorphically onto its image simplex and respects the specified face incidences.
\item For every finite chain of face incidences \(\triangle_0\subsetneq\cdots\subsetneq\triangle_k\) with \(k\ge0\), choose compatible elevations of the inclusions between compact labels, giving nested universal covers \(P_k\subseteq\cdots\subseteq P_0\) of the compact labels. Write \(P'_k\subseteq\cdots\subseteq P'_0\) for the corresponding chain for the image simplices. There are maps \(\phi_i:P_i\to P'_i\), each a product of quasi-isometries with the same matching of factors throughout the chain, such that the diagrams
\[
\begin{tikzcd}[column sep=3pc]
P_i\ar[r,"\phi_i"]&P'_i\\
P_{i+1}\ar[u,hookrightarrow]\ar[r,"\phi_{i+1}"]&P'_{i+1}\ar[u,hookrightarrow]
\end{tikzcd}
\qquad (0\le i<k)
\]
commute up to bounded distance: \(\sup_{x\in P_{i+1}}d_{P'_i}(\phi_i(x),\phi_{i+1}(x))<\infty\). The maps and bounds may depend on the chain.
\end{enumerate}
A morphism is an \emph{isomorphism} if its underlying combinatorial map is invertible. We use the same definitions for subcomplexes with their inherited labels and for disjoint unions of intersection complexes.
\end{definition}

Along a specified face incidence, equality of labels means that the corresponding inclusion of cores is onto. Morphisms preserve and reflect this equality, as well as equality of the matched factors \cite[following Definition~4.8]{AnO26}. We will use both the quotient map relating the two intersection complexes and the quasi-isometry invariance of the upstairs complex.

\begin{theorem}[Deck quotient, {\cite[Theorem~4.9]{AnO26}}]\label{Thm:TPBCM}
The deck action of \(\pi_1(Y)\) on \(\bar Y\) induces an action by isomorphisms on \(\cI(\bar Y)\), with quotient morphism \(\rho_Y:\cI(\bar Y)\to\cI(Y)\) and \(\lvert\cI(Y)\rvert\cong\lvert\cI(\bar Y)\rvert/\pi_1(Y)\).
\end{theorem}

\begin{theorem}[Quasi-isometry invariance, {\cite[Theorem~4.10]{AnO26}}]\label{theorem:IsobetInt}
If \(q:\bar Y\to\overline{Y'}\) is a quasi-isometry, with \(Y,Y'\) as in \Cref{Def:Morphism}, then \(q\) induces an isomorphism \(\cI(q):\cI(\bar Y)\to\cI(\overline{Y'})\).
\end{theorem}

\begin{remark}\label{Rmk:IntersectionComplexGeneral}
The upstairs complex \(\cI(\bar Y)\) is simplicial. Downstairs, \(\cI(Y)\) is finite, and simplicity ensures that its closed simplices are embedded, although different components of the same intersection may give distinct simplices with the same vertices \cite[Proposition~3.4 and Theorem~5.2]{OhProducts}. In the general two-sided weakly special setting, the downstairs quotient can even have a loop edge before subdivision \cite[Remark~3.9 and Proposition~6.9]{OhProducts}.
\end{remark}

\subsubsection{The case of graph \texorpdfstring{\(2\)}{2}-braid groups}
Let \(\graf\) be a finite connected simple graph. For disjoint subgraphs \(\graf_1,\graf_2\subseteq\graf\), write \(\graf_1\itimes\graf_2\) for the subcomplex of \(\cUD_2(\graf)\) consisting of configurations with one point in each subgraph. The following description of product subcomplexes is an immediate consequence of \cite[Lemma~4.3, Example~4.19, Lemma~5.1, and Corollary~5.2]{AnO26} and shows that \Cref{Def:IntersectionComplex} applies to every connected subcomplex of \(\cUD_2(\graf)\).

\begin{proposition}\label{Prop:ProductSubcomplexesUD2}
Let \(A\subseteq \cUD_2(\graf)\) be a connected cubical subcomplex. Then \(A\) is special and weakly special, and every product structure in \(A\) is an embedding. In particular, \(A\) is simple. Its product subcomplexes are precisely the products \(\graf_1\itimes\graf_2\) contained in \(A\), where \(\graf_1,\graf_2\) are disjoint connected nontrivial subgraphs of \(\graf\). Such a product is standard if and only if both factors are leafless, and maximal in \(A\) if and only if it is standard and neither factor can be enlarged to a connected leafless subgraph disjoint from the other while keeping the resulting product in \(A\).
\end{proposition}

\begin{definition}\label{Def:UP2}
We write \(\cUP_2(\graf)=\cUD_2(\graf)^{\max}\) for the union of the maximal product subcomplexes of \(\cUD_2(\graf)\).
\end{definition}

\begin{remark}\label{Rmk:SubcomplexofUD_2}
\Cref{Prop:ProductSubcomplexesUD2} does not require the subcomplex \(A\) to be locally convex. In particular, since each standard product in \(\cUD_2(\graf)\) lies in a maximal one, \(\cUP_2(\graf)\) and \(\cUD_2(\graf)\) have the same standard products and the same downstairs intersection complex \cite[Lemma~4.12]{AnO26}. Here and below we take intersection complexes componentwise, with \(\cI(\varnothing)=\varnothing\).
\end{remark}

\begin{lemma}\label{lemma:large}
For a bunch of grapes \(\graf\),
\[
\text{\(\graf\) is not large}\quad\Longleftrightarrow\quad\text{\(\bbB_2(\graf)\) is free}\quad\Longleftrightarrow\quad \cUP_2(\graf)=\varnothing.
\]
\end{lemma}
\begin{proof}
The first two conditions are each equivalent to the absence of a pair of disjoint cycles in \(\graf\) by \cite[Remark~6.5]{AnO26}, and the third is equivalent to the same condition by \cite[Lemma~5.8]{AnO26}.
\end{proof}

We recall one family from the classification in \cite[Theorem~3.11]{AnO26}.

\begin{example}[Elementary bunches of grapes]\label{Ex:FreeGroupCase}
Let \(\sfS_k\) denote the \(k\)-star, with \(\sfS_0\) a single vertex. For \(k,c\ge0\) with \(k+2c\ge2\), attaching \(c\) grapes at the center of \(\sfS_k\) gives an \emph{elementary bunch of grapes} whose \(2\)-braid group is free; see \cite[Definition~3.9 and Theorem~3.10]{AnO26}. Here we retain the central vertex of \(\sfS_2\).
\end{example}

\subsection{Intersection complexes of normal bunches of grapes}

Throughout this subsection, let \(\graf=(\sfT,\loops)\) be a normal bunch of grapes and let \(\sfP=[\sfv_0,\dots,\sfv_n]\) be a path substem of \(\sfT\) with \(n\ge1\). Following \cite[\S6.1]{AnO26}, we define
\begin{itemize}
\item the \emph{\(\sfP\)-components of \(\sfT\)}, denoted by \(\sfT_{\sfP,1}\) and \(\sfT_{\sfP,2}\), to be the components containing \(\sfv_0\) and \(\sfv_n\), respectively, in the forest obtained from \(\sfT\) by deleting the interiors of the twigs of \(\sfP\);
\item the \emph{\(\sfP\)-components of \(\graf\)} to be the corresponding sub-bunches \(\graf_{\sfP,1}=\graf_{\sfT_{\sfP,1}}\) and \(\graf_{\sfP,2}=\graf_{\sfT_{\sfP,2}}\).
\end{itemize}
In particular, for a twig \(\sft\), put \(M(\sft)=\graf_{\sft,1}\itimes\graf_{\sft,2}\).

\begin{lemma}[{\cite[Corollary~6.9 and Lemma~6.10]{AnO26}}]\label{Lem:RIconnected}
The assignment \(\sft\mapsto M(\sft)\) gives a bijection between the twigs of \(\sfT\) and the maximal product subcomplexes of \(\cUP_2(\graf)\). A collection \(M(\sft_1),\ldots,M(\sft_m)\) has nonempty intersection if and only if the twigs \(\sft_1,\ldots,\sft_m\) are \emph{collinear}, that is, they lie on a common path. If \(\sfP\) is the smallest path containing them, then their intersection is the standard product \(\bigcap_{i=1}^m M(\sft_i)=\graf_{\sfP,1}\itimes\graf_{\sfP,2}\).
\end{lemma}

\begin{lemma}[{\cite[Lemma~6.11]{AnO26}}]\label{lem:Intofmaximal}
If chosen lifts of \(M(\sft_1),\ldots,M(\sft_m)\) in \(\bar{\cUP_2(\graf)}\) intersect pairwise, then the twigs \(\sft_i\) are collinear. In this case, if \(\sfP\) is the smallest path containing these twigs, then the common intersection of the chosen lifts is the unique lift of \(\graf_{\sfP,1}\itimes\graf_{\sfP,2}\) contained in all of them.
\end{lemma}

\begin{lemma}\label{Lem:IsometricRI}
If \(\graf'=(\sfT,\loops')\in\grapegraph_\norm\) with the same stem \(\sfT\), then the twig correspondence induces a canonical isomorphism of the underlying simplicial complexes \(\Phi:|\cI(\cUP_2(\graf))|\rightarrow|\cI(\cUP_2(\graf'))|\).
\end{lemma}
\begin{proof}
By \Cref{Lem:RIconnected}, a set of twigs spans a simplex in either complex precisely when its members are collinear.
\end{proof}

\begin{remark}\label{Ex:PathofLengthN}
Although the stem determines the underlying downstairs complex, the labels also record the grapes. If \(\sfP\) is the smallest path containing the twigs of a simplex \(\triangle\), then, up to interchange of the factors,
\[
\operatorname{Label}(\triangle)=\graf_{\sfP,1}\itimes\graf_{\sfP,2},
\qquad
\pi_1(\operatorname{Label}(\triangle))\cong
\bbF_{\loops(\sfT_{\sfP,1})}\times\bbF_{\loops(\sfT_{\sfP,2})},
\]
where \(\bbF_r\) denotes the free group of rank \(r\).
The same formula holds for every upstairs simplex projecting onto \(\triangle\). An isomorphism of intersection complexes therefore preserves the number of cyclic factors, since it matches factors up to quasi-isometry and \(\bbZ\) is not quasi-isometric to a nonabelian free group.

If \(\sfP\) has length \(k+1\), then the simplex consisting of \emph{all} its twigs has dimension \(k\). We say that this simplex, and each upstairs simplex projecting onto it, is \emph{induced from} \(\sfP\). Downstairs, the maximal simplices are precisely those induced from paths joining two leaves \cite[Lemma~6.15]{AnO26}. Since the projection sends maximal simplices to maximal simplices and preserves dimension \cite[Proposition~4.20]{AnO26}, an upstairs simplex is maximal if and only if its projection is maximal.
\end{remark}

The following results from the companion paper explain why we use \(\cI(\bar{\cUP_2(\graf)})\) to study the quasi-isometry type of \(\bbB_2(\graf)\).

\begin{theorem}[{\cite[Proposition~6.6, Remark~6.7, and Theorems~6.12--6.13]{AnO26}}]\label{Thm:QIbetweenGBGs}
The subcomplex \(\cUP_2(\graf)\) is locally convex in \(\cUD_2(\graf)\), and \(\bbB_2(\graf)\cong\pi_1(\cUP_2(\graf))\ast\bbF_N\), where \(\pi_1(\cUP_2(\graf))\) is one-ended and \(N\ge\loops(\sfT)\ge2\). Consequently, for \(\graf_1,\graf_2\in\grapegraph_\norm\), we have
\[\bbB_2(\graf_1)\qisom\bbB_2(\graf_2)\quad\Longleftrightarrow\quad \pi_1(\cUP_2(\graf_1))\qisom\pi_1(\cUP_2(\graf_2)).\]
\end{theorem}
\begin{proof}
Local convexity, the splitting, and the rank bound follow from \cite[Proposition~6.6 and Remark~6.7]{AnO26}, and one-endedness follows from \cite[Theorem~6.13]{AnO26}. In each splitting, \(\pi_1(\cUP_2(\graf_i))\) is the only one-ended factor. The two directions of the equivalence therefore follow from the Papasoglu--Whyte theorem in the form recalled in \Cref{PW}.
\end{proof}

\begin{theorem}[{\cite[Theorem~6.13]{AnO26}}]\label{theorem:structureofI}
The downstairs intersection complex \(\cI(\cUP_2(\graf))\) is a connected simplicial complex carrying a developable complex of groups whose development is \(\cI(\bar{\cUP_2(\graf)})\). The latter is contractible and flag, and \(\mathfrak g_{\cI}(\cI(\bar{\cUP_2(\graf)}))=\bar{\cUP_2(\graf)}\).
\end{theorem}
\begin{proof}
The assertions about the complex of groups and its development follow from \cite[Theorem~6.13]{AnO26}. For the last equality, the cores of the upstairs vertices are the lifts of the maximal product subcomplexes, and these cover \(\bar{\cUP_2(\graf)}\) by the definition of \(\cUP_2(\graf)\).
\end{proof}

We finish by recalling how the intersection complex detects the order of twigs along a path. For \(k\ge2\), let \(\cI_{\le k}(\cUP_2(\graf))\) and \(\cI_{\le k}(\bar{\cUP_2(\graf)})\) denote the subcomplexes generated by simplices induced from paths of length at most \(k\), and write \(\rho_{\le k}\) for the restriction of \(\rho=\rho_{\cUP_2(\graf)}\) to the upstairs subcomplex.

\begin{lemma}[{\cite[Lemmas~6.16 and~6.19]{AnO26}}]\label{lemma:deformation retract}
For every \(k\ge2\), there are strong deformation retractions
\[
r_{\le k}:\cI(\cUP_2(\graf))\to\cI_{\le k}(\cUP_2(\graf)),\qquad \bar r_{\le k}:\cI(\bar{\cUP_2(\graf)})\to\cI_{\le k}(\bar{\cUP_2(\graf)})
\]
such that \(\rho_{\le k}\circ\bar r_{\le k}=r_{\le k}\circ\rho\). These retractions can be chosen to be natural under isomorphisms of intersection complexes, by composing the successive symmetric retractions in \cite[Lemmas~6.16 and~6.19]{AnO26}.
\end{lemma}

\begin{definition}\label{def:OrderOnSimplex}
Let \(\triangle\) be a simplex in the downstairs or upstairs intersection complex. Its vertices correspond, via \(\rho\) in the upstairs case, to twigs on a common path in \(\sfT\). The order in which these twigs occur along the path, taken up to reversal, is the \emph{canonical order} on the vertices of \(\triangle\).
\end{definition}

\begin{lemma}\label{lem:OrderOnSimplex}
Every isomorphism between intersection complexes of normal bunches of grapes preserves the canonical order on the vertices of each simplex up to reversal.
\end{lemma}
\begin{proof}
Consider any three vertices of a simplex. By \Cref{Lem:RIconnected,lem:Intofmaximal}, the middle vertex is the unique one whose omission from the corresponding \(2\)-simplex leaves the core unchanged: omitting either extreme vertex strictly enlarges one of the two factors. Since isomorphisms preserve and reflect equality of labels along face incidences, they preserve this betweenness relation and hence the canonical order up to reversal.
\end{proof}

\section{Graph-of-groups decompositions}\label{Section:GOGdecomposition}
For a vertex \(\sfv\) of a graph \(\graf\), we call each component \(\graf_i\) of \(\graf\setminus\{\sfv\}\) a \emph{\(\hat{\sfv}\)-component} and the subgraph \(\graf_i^+\) induced by \(V(\graf_i)\cup\{\sfv\}\) the corresponding \emph{extended \(\hat{\sfv}\)-component}. Write
\[
\mathcal C(\graf,\sfv)=\{\graf_i\mid i\in I\},\qquad \mathcal C^+(\graf,\sfv)=\{\graf_i^+\mid i\in I\},\qquad I'=\{i\in I\mid\pi_1(\graf_i)\ne1\}.
\]
Throughout this section, let \(\graf\) be a finite connected simple graph without leaves but with a separating vertex \(\sfv\). To describe a graph-of-groups decomposition of a free factor of \(\bbB_2(\graf)\), put \(\graf_i^c=\graf\setminus\graf_i\) and consider
\[
\cUP_2(\graf;\sfv)=\bigcup_{i\in I'}\graf_i\itimes\graf_i^c,\qquad \cUD_2(\graf;\sfv)=\cUP_2(\graf;\sfv)\cup\bigcup_{i\in I'}\cUD_2(\graf_i^+).
\]
The factors \(\graf_i\) and \(\graf_i^c\) need not be leafless, so the first subcomplex need not lie in \(\cUP_2(\graf)\). If \(I'=\varnothing\), then both subcomplexes are empty. In this case every cycle passes through \(\sfv\), and \(\graf\) is planar because it is a subgraph of the cone over the forest \(\graf\setminus\{\sfv\}\). Thus \(\bbB_2(\graf)\) is free by \cite[Theorem~3.11]{AnO26}. Henceforth suppose that \(I'\ne\varnothing\). Both subcomplexes are connected: the products indexed by distinct \(i,j\in I'\) meet along \(\graf_i\itimes\graf_j\), and \(\cUD_2(\graf_i^+)\) meets the corresponding product along \(\graf_i\itimes\{\sfv\}\).

\begin{lemma}\label{Lem:UPvLocallyConvex}
The space \(\cUP_2(\graf;\sfv)\) is a compact locally convex subcomplex of \(\cUD_2(\graf)\). In particular, each component of its preimage in \(\bar{\cUD_2(\graf)}\) is a convex copy of \(\bar{\cUP_2(\graf;\sfv)}\).
\end{lemma}
\begin{proof}
The subcomplex is finite and hence compact. To check local convexity, suppose that \(e\itimes\{\sfy\}\) and \(\{\sfx\}\itimes f\) meet at \(\{\sfx,\sfy\}\) in \(\cUP_2(\graf;\sfv)\) and span a square \(e\itimes f\) in \(\cUD_2(\graf)\). Since \(e\) and \(f\) have disjoint closures, we may interchange them so that \(e\) avoids \(\sfv\). Choose \(i\in I'\) such that \(\{\sfx\}\itimes f\subseteq\graf_i\itimes\graf_i^c\). The whole edge \(e\) lies in the component of \(\graf\setminus\{\sfv\}\) containing \(\sfx\), so whichever of \(\graf_i\) and \(\graf_i^c\) contains \(\sfx\) also contains \(e\). Thus \(e\itimes f\subseteq\graf_i\itimes\graf_i^c\), as required.
\end{proof}

\begin{remark}\label{Rmk:UPvConvexityMeaning}
The same proof applies to the union of \(\graf_i\itimes\graf_i^c\) over any subset of \(I\). The definition of \(\cI(\cUP_2(\graf;\sfv))\) itself does not require local convexity; see \Cref{Prop:ProductSubcomplexesUD2}.
\end{remark}

\begin{lemma}\label{Lem:D'}
Write \(\bbB_2(\graf;\sfv)=\pi_1(\cUD_2(\graf;\sfv))\). Then for some \(N\ge0\),
\[\bbB_2(\graf) \cong \bbB_2(\graf;\sfv) \ast \bbF_N.\]
If \(I'\ne I\), then \(N>0\).
\end{lemma}
\begin{proof}
Each cell of \(\cUD_2(\graf)\) lies in \(\cUD_2(\graf_i^+)\) for some \(i\) or in \(\graf_i\itimes\graf_j^+\) for some \(i\ne j\). If \(I'=I\), then \(\cUD_2(\graf;\sfv)=\cUD_2(\graf)\). In general, we recover \(\cUD_2(\graf)\) from \(\cUD_2(\graf;\sfv)\) in three stages:
\[
X = \cUD_2(\graf;\sfv)\cup\bigcup_{i\in I\setminus I'}\cUD_2(\graf_i^+),\qquad
Y = X\cup\bigcup_{\substack{i\in I\setminus I'\\j\in I'}}\graf_i\itimes\graf_j^+,\qquad
\cUD_2(\graf) =Y\cup\bigcup_{\substack{i,j\in I\setminus I'\\i\ne j}}\graf_i\itimes\graf_j^+.
\]
The intersections of distinct pieces of the forms \(\cUD_2(\graf_i^+)\) and \(\graf_i\itimes\graf_j^+\) are as follows:
\begin{enumerate}
\item\label{enum:intersection1} \(\cUD_2(\graf^+_i)\cap \cUD_2(\graf^+_j)=\varnothing\),
\item\label{enum:intersection2} \((\graf_i\itimes\graf_j^+)\cap \cUD_2(\graf^+_{i'})=\begin{cases}
\graf_i\itimes\{\sfv\} & i=i';\\
\varnothing & i\neq i',
\end{cases}\)
\item\label{enum:intersection3} \((\graf_i\itimes\graf_j^+)\cap(\graf_{i'}\itimes\graf_{j'}^+)=
\begin{cases}
\graf_i\itimes\{\sfv\} & i=i', j\neq j';\\
\graf_i\itimes\graf_j & i=j', j=i';\\
\varnothing & \text{otherwise}.
\end{cases}\)
\end{enumerate}
If \(i\notin I'\), then \(\graf_i\) is a tree. Since \(\graf\) has no leaves, the only possible leaf of \(\graf_i^+\) is \(\sfv\), so \(\graf_i^+\) contains a cycle. Moreover, \(\graf_i^+\) is planar and all its cycles pass through \(\sfv\), so \(\bbB_2(\graf_i^+)\) is free as above. By \eqref{enum:intersection1}--\eqref{enum:intersection3},
\[
X=\cUD_2(\graf;\sfv)\sqcup\bigsqcup_{i\notin I'}\cUD_2(\graf_i^+).
\]
For \(i\notin I'\) and \(j\in I'\), the product \(\graf_i\itimes\graf_j\) already lies in \(\cUP_2(\graf;\sfv)\). Thus \(Y\) is obtained from \(X\) by adjoining the products \(\graf_i\itimes e\), one for each edge \(e\) from \(\sfv\) to \(\graf_j\). Each such product joins \(\cUD_2(\graf_i^+)\) to \(\cUD_2(\graf;\sfv)\) along copies of the tree \(\graf_i\). Hence \(Y\) is connected and, for some \(N_1\ge0\),
\[
\pi_1(Y)\cong\bbB_2(\graf;\sfv)\ast\left(\mathop{\ast}_{i\notin I'}\bbB_2(\graf_i^+)\right)\ast\bbF_{N_1}.
\]
For each remaining unordered pair \(\{i,j\}\subseteq I\setminus I'\) with \(i\ne j\), the products \(\graf_i\itimes\graf_j^+\) and \(\graf_j\itimes\graf_i^+\) have free fundamental groups and meet along the contractible product \(\graf_i\itimes\graf_j\). Their union meets \(Y\) in the disjoint trees \(\graf_i\itimes\{\sfv\}\) and \(\graf_j\itimes\{\sfv\}\); different pairs meet only in \(Y\). Van Kampen's theorem therefore gives \(\bbB_2(\graf)\cong\pi_1(Y)\ast\bbF_{N_2}\) for some \(N_2\ge0\).

If \(I'\ne I\), choose \(i\in I\setminus I'\) and a cycle \(\sfC\subseteq\graf_i^+\). The subcomplex \(\cUD_2(\sfC)\) is locally convex in \(\cUD_2(\graf_i^+)\), since a square with both moves in \(\sfC\) lies in \(\cUD_2(\sfC)\). Hence \(\bbB_2(\sfC)\cong\bbZ\) injects into \(\bbB_2(\graf_i^+)\), so \(N>0\).
\end{proof}

For each \(i\in I'\), all edges of \(\graf_i\itimes\{\sfv\}\) move the same particle, so the inclusions of this subcomplex into \(\cUP_2(\graf;\sfv)\) and \(\cUD_2(\graf_i^+)\) are local isometries and induce the injections
\[
\begin{tikzcd}
\pi_1(\cUP_2(\graf;\sfv)) & \pi_1(\graf_i)\cong\pi_1(\graf_i\itimes\{\sfv\})
\arrow[from=l, hookleftarrow, "\alpha_i"]
\arrow[r, hookrightarrow, "\beta_i"] & \bbB_2(\graf_i^+).
\end{tikzcd}
\]
Since the attaching subcomplexes for different \(i\) are disjoint, van Kampen's theorem gives
\[
\bbB_2(\graf;\sfv)\cong\left(\pi_1(\cUP_2(\graf;\sfv))\ast\mathop{\ast}_{i\in I'}\bbB_2(\graf_i^+)\right)\bigg/\!\sim,
\]
where \(\sim\) identifies \(\alpha_i(g)\) with \(\beta_i(g)\) for each \(g\in\pi_1(\graf_i)\). The inclusions of the adjoining spaces are therefore \(\pi_1\)-injective, and their universal covers embed in \(\bar{\cUD_2(\graf;\sfv)}\).

To obtain the graph of groups \(\mathcal G(\bbB_2(\graf;\sfv))\), we further decompose \(\cUP_2(\graf;\sfv)\) into the products \(\graf_i\itimes\graf_i^c\). With \(\bbB_{1,1}(A,B)=\pi_1(A)\times\pi_1(B)\), the vertex and edge groups, indexed by \(i,j\in I'\), are
\[
\begin{aligned}
\text{vertex groups:}\quad & \bbB_{1,1}(\graf_i,\graf_i^c), && \bbB_2(\graf_i^+);\\
\text{edge groups:}\quad & \bbB_{1,1}(\graf_i,\graf_j)\quad(i\ne j), && \bbB_{1,1}(\graf_i,\{\sfv\})\cong\pi_1(\graf_i).
\end{aligned}
\]
Indeed, the product spaces indexed by distinct \(i,j\) meet along \(\graf_i\itimes\graf_j\), while \(\cUD_2(\graf_i^+)\) meets only \(\graf_i\itimes\graf_i^c\), along \(\graf_i\itimes\{\sfv\}\). There are no triple intersections, so inserting edge cylinders gives a graph of spaces with the same homotopy type. The edge homomorphisms are injective by the diagram above and by injectivity on fundamental groups for inclusions of subgraphs.

\begin{figure}[ht]
\[
\begin{tikzpicture}[baseline=-.5ex]
\begin{scope}[blue]
\draw (-2,-2) -- node[pos=0.3,above, sloped] {\(\bbB_{1,1}(\graf_2,\graf_4)\)} (2,2);
\draw[white, line width=10] (-2,2) -- (2,-2);
\draw (-2,2) -- node[pos=0.7,above, sloped] {\(\bbB_{1,1}(\graf_1,\graf_3)\)} (2,-2);
\draw[fill] (-2,2) circle (2pt) node[above] {\(\bbB_{1,1}(\graf_1,\graf_1^c)\)} -- node[midway, below] {\(\bbB_{1,1}(\graf_1,\graf_2)\)} (2,2) circle (2pt) node[above] {\(\bbB_{1,1}(\graf_2,\graf_2^c)\)} -- node[midway, above, sloped] {\(\bbB_{1,1}(\graf_2, \graf_3)\)} (2,-2) circle (2pt) node[below] {\(\bbB_{1,1}(\graf_3,\graf_3^c)\)} -- node[midway, above] {\(\bbB_{1,1}(\graf_3, \graf_4)\)} (-2,-2) circle (2pt) node[below] {\(\bbB_{1,1}(\graf_4,\graf_4^c)\)} -- node[midway, above, sloped] {\(\bbB_{1,1}(\graf_1,\graf_4)\)} (-2,2);
\end{scope}
\draw[fill] (-5, 2) circle (2pt) node[above] {\(\bbB_2(\graf_1^+)\)} -- node[midway,below] {\(\pi_1(\graf_1)\)} (-2,2);
\draw[fill] (5, 2) circle (2pt) node[above] {\(\bbB_2(\graf_2^+)\)} -- node[midway,below] {\(\pi_1(\graf_2)\)} (2,2);
\draw[fill] (-5, -2) circle (2pt) node[below] {\(\bbB_2(\graf_4^+)\)} -- node[midway,above] {\(\pi_1(\graf_4)\)} (-2,-2);
\draw[fill] (5, -2) circle (2pt) node[below] {\(\bbB_2(\graf_3^+)\)} -- node[midway,above] {\(\pi_1(\graf_3)\)} (2,-2);
\end{tikzpicture}
\]
\caption{The graph-of-groups decomposition \(\mathcal{G}(\bbB_2(\graf;\sfv))\) for \(|I'|=4\); the blue subgraph is \(\mathcal{G}(\pi_1(\cUP_2(\graf;\sfv)))\).}
\label{Fig:GraphofGroupsDecomposition}
\end{figure}
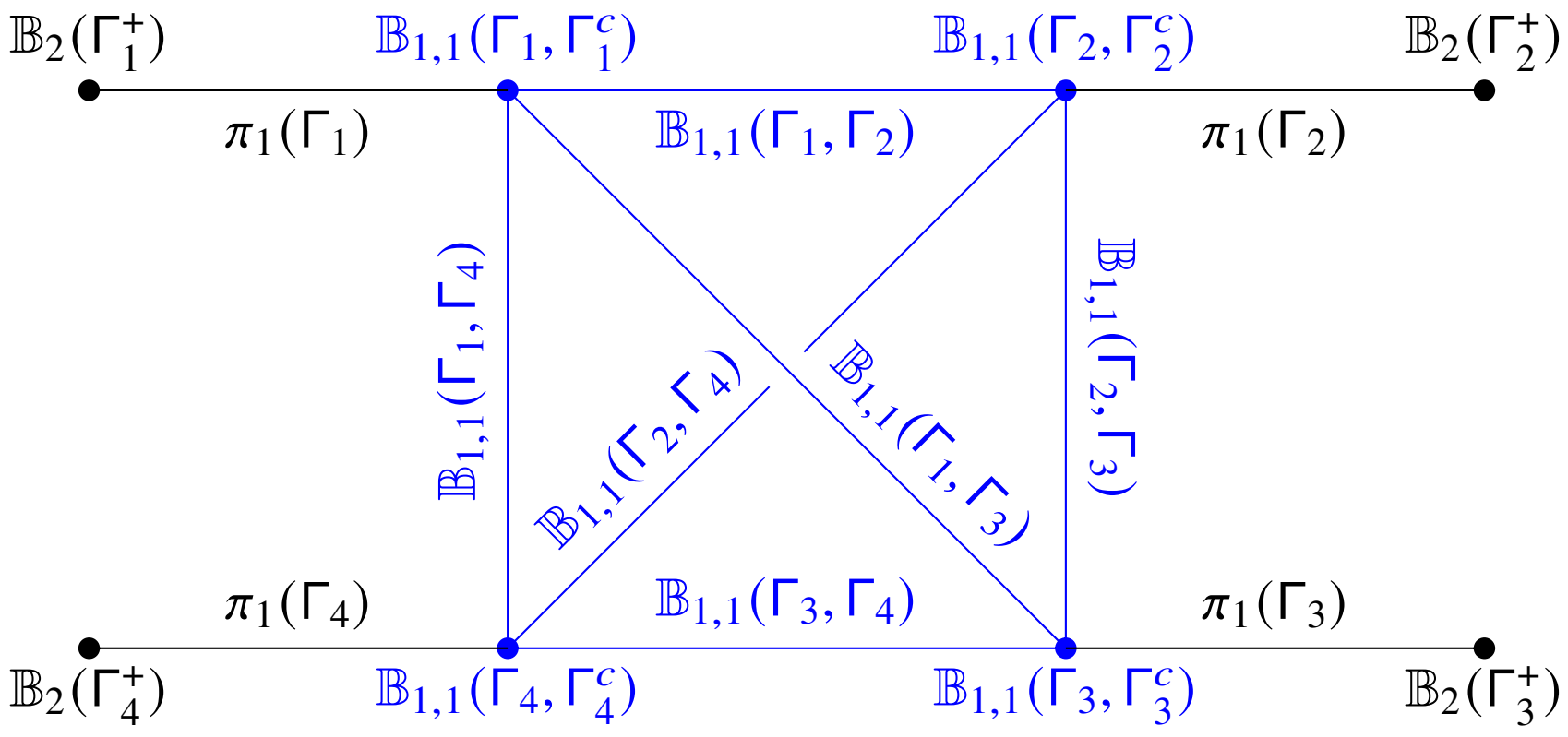

The underlying graph consists of the complete graph \(\sfK_k\), where \(k=|I'|\), with one additional edge joining each vertex to a new vertex. Restricting the graph of groups to \(\sfK_k\) gives \(\mathcal G(\pi_1(\cUP_2(\graf;\sfv)))\), shown in blue in \Cref{Fig:GraphofGroupsDecomposition}. The Bass--Serre trees of the full graph of groups and its restriction are denoted, respectively, by
\[
\mathcal T=\mathcal T(\bbB_2(\graf;\sfv))\qquad\text{and}\qquad\mathcal T(\pi_1(\cUP_2(\graf;\sfv))).
\]

The preimage of \(\sfK_k\) in \(\mathcal T\) consists of disjoint copies of \(\mathcal T(\pi_1(\cUP_2(\graf;\sfv)))\). To recover \(\mathcal T\) from these copies, proceed as follows:
\begin{enumerate}
\item\label{BSTitem1} Start with one such copy and, at each vertex labeled by \(\bbB_{1,1}(\graf_i,\graf_i^c)\), attach one edge for each left coset of \(\pi_1(\graf_i)\) in that group, with its other endpoint labeled by \(\bbB_2(\graf_i^+)\).
\item\label{BSTitem2} At each new vertex labeled by \(\bbB_2(\graf_i^+)\), attach one edge for each remaining left coset of \(\pi_1(\graf_i)\) in that group. At the other endpoint of each edge, attach a copy of \(\mathcal T(\pi_1(\cUP_2(\graf;\sfv)))\) at a vertex labeled by \(\bbB_{1,1}(\graf_i,\graf_i^c)\).
\item\label{BSTitem3} In each new copy, attach the edges from \eqref{BSTitem1} not already present.
\end{enumerate}
Repeating \eqref{BSTitem2} and \eqref{BSTitem3} exhausts \(\mathcal T\).

There is a canonical set map
\begin{equation}\label{Eq:SetmapforT}
\mathfrak{g}_{\mathcal{T}}:\mathcal{T}(\bbB_2(\graf;\sfv))\to 2^{\bar{\cUD_2(\graf;\sfv)}}
\end{equation}
sending each vertex to the corresponding lift of its vertex space, and each point in the interior of an edge to the corresponding lift of its edge space. As for \(\mathfrak g_{\cI}\), the image assigned to a subcomplex is the union of the images assigned to its points.

\begin{remark}\label{Rmk:GOGIntersectionComplex}
Suppose that \(\graf_i\) and \(\graf_i^c\) are nontrivial and leafless for every \(i\in I'\), as in \Cref{Subsection:Quasi-folding}, where \(\graf\) is rich and \(\sfv\) is a stem vertex. Then
\[
\cI(\bar{\cUP_2(\graf;\sfv)})\cong\mathcal T(\pi_1(\cUP_2(\graf;\sfv))),
\]
where the vertices and edges of the Bass--Serre tree are labeled by the corresponding vertex and edge spaces with their product structures.
Indeed, by \Cref{Prop:ProductSubcomplexesUD2}, a standard product has the form \(A\itimes B\) for disjoint connected leafless factors. At least one factor, say \(A\), avoids \(\sfv\), so it lies in some \(\graf_i\) with \(i\in I'\), since \(A\) contains a cycle. As \(\cUP_2(\graf;\sfv)\) contains no configuration with both particles in \(\graf_i\), we have \(B\subseteq\graf_i^c\). The products \(\graf_i\itimes\graf_i^c\) are standard by hypothesis and none contains another (consider a configuration \(\{\sfx,\sfv\}\) with \(\sfx\in\graf_i\)), so these are precisely the maximal products. Upstairs their lifts meet exactly across the edges of the Bass--Serre tree: adjacent lifts intersect in a lift of the standard product \(\graf_i\itimes\graf_j\), and the attaching subspaces in each lift are pairwise disjoint. Under this identification, the restriction of \(\mathfrak g_{\mathcal T}\) to each copy of the intersection complex is given by \(\mathfrak g_{\cI}\) followed by the corresponding embedding \(\bar{\cUP_2(\graf;\sfv)}\hookrightarrow\bar{\cUD_2(\graf;\sfv)}\).
\end{remark}

\section{Free products of graphs}\label{section:PW}
In this section, we revisit the free-product construction of Papasoglu and Whyte \cite{PW02} and explain how it gives the relative quasi-isometries needed below. We begin with the following special case of their classification theorem.

\begin{theorem}[{\cite[Theorems~0.3 and~0.4]{PW02}}]\label{PW}
Let \(G_1,G_2\) be infinite finitely generated groups and \(m,n\ge1\). If \(G_1\qisom G_2\), then \(G_1*\bbF_m\qisom G_2*\bbF_n\). If both groups are one-ended, then
\[G_1*\bbF_m\qisom G_2*\bbF_n\qquad\Longleftrightarrow\qquad G_1\qisom G_2.\]
\end{theorem}

In \cite[\S1]{PW02}, Papasoglu and Whyte define the free product of two infinite connected based graphs \(\grafl_1,\grafl_2\) of bounded valence as a geometric model for a free product of groups. Their construction has the following properties:
\begin{enumerate}
\item It consists of copies of \(\grafl_1\) and \(\grafl_2\), with each vertex in a copy of one graph joined by exactly one connecting edge to a vertex in a copy of the other.
\item Collapsing each copy to a point gives a tree. Each connecting edge therefore separates the free product, and we call its endpoints \emph{gates}.
\end{enumerate}
If the \(\grafl_i\) are Cayley graphs of groups \(G_i\) with respect to finite generating sets, then their free product is a geometric model for \(G_1*G_2\).

Now join two finite connected graphs \(\graf_1,\graf_2\) by an edge with endpoints \(\sfv_i\in\graf_i\). In the universal cover of the resulting graph, the gates in each copy of \(\bar{\graf_i}\) are precisely the lifts of \(\sfv_i\). To match the connecting edges, we require the maps on these copies to induce bijections on the corresponding fibers. We therefore define the free product downstairs. For two factors, the construction below simply subdivides this connecting edge once. The remainder of this section may be skipped on a first reading.

\begin{figure}[ht]
\[
\bar{*\mathcal{A}}=
\begin{tikzpicture}[baseline=-.5ex]
\begin{scope}
\draw[fill] (0,0) circle (2pt);
\foreach \i in {1,2,3,4,5} {
\draw[thick, fill] (0,0) -- ({72*\i+18}:1) circle (2pt);
\draw ({72*\i+18}:1) ++({72*\i+18+90}:0.25) -- ++({72*\i+18-90}:0.5);
\begin{scope}[shift=({72*\i+18}:1.7)]
\foreach \k in {1,2,3,4,5} {
\draw ({72*\i+20-90+\k*72}:0.9) node {\(\scriptscriptstyle\bar{\graf_{\pgfmathparse{int(mod(\i+\k+1,5)+1)}\pgfmathresult}}\)};
\foreach \j in {-1,0,1} {
\begin{scope}[shift=({72*\i+18}:-0.7),rotate={\j*5},shift=({72*\i+18}:0.7)]
\begin{scope}[rotate=180,scale=0.7, opacity=0.5]
\if\k0
\fill (0,\k) circle (2pt);
\fi
\draw (0,0) -- ({72*\k+18}:1);
\fill (0,0) -- ({72*\k+18}:1) circle (2pt);
\if\i\k
\else
\draw ({72*\k+18}:1) ++({72*\k+18+90}:0.25) -- ++({72*\k+18-90}:0.5);
\fi
\end{scope}
\end{scope}
}
}
\end{scope}
}
\end{scope}
\end{tikzpicture}
\]
\caption{Part of the universal cover of a free product of five based graphs. Each short bar indicates a copy of the corresponding \(\bar{\graf_i}\).}
\label{figure:universal cover}
\end{figure}
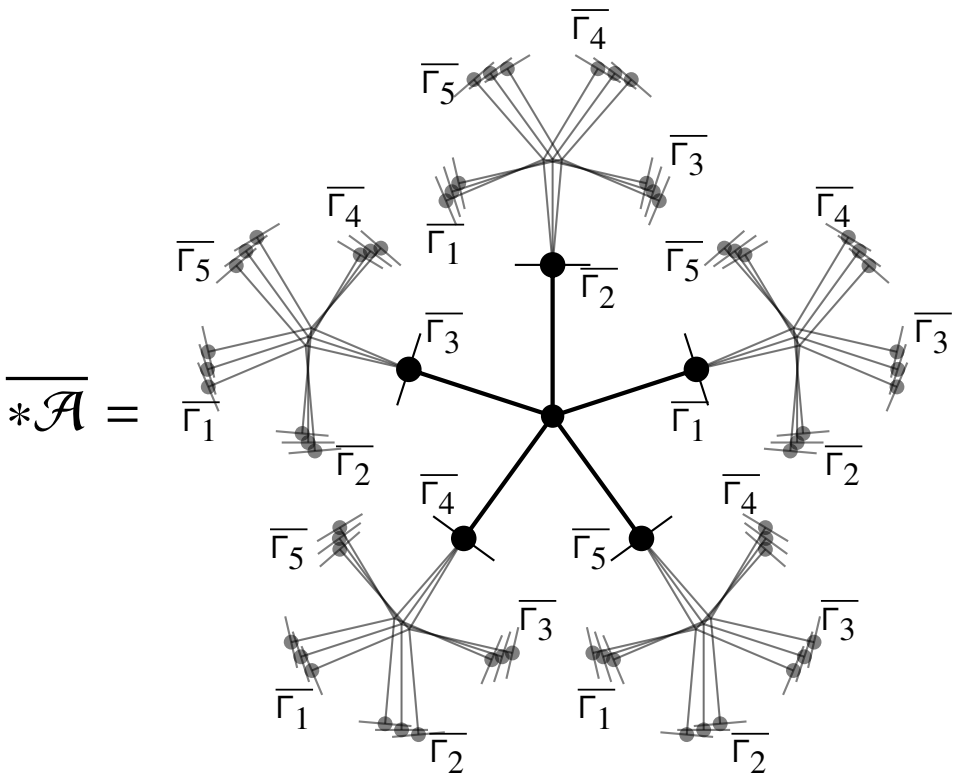

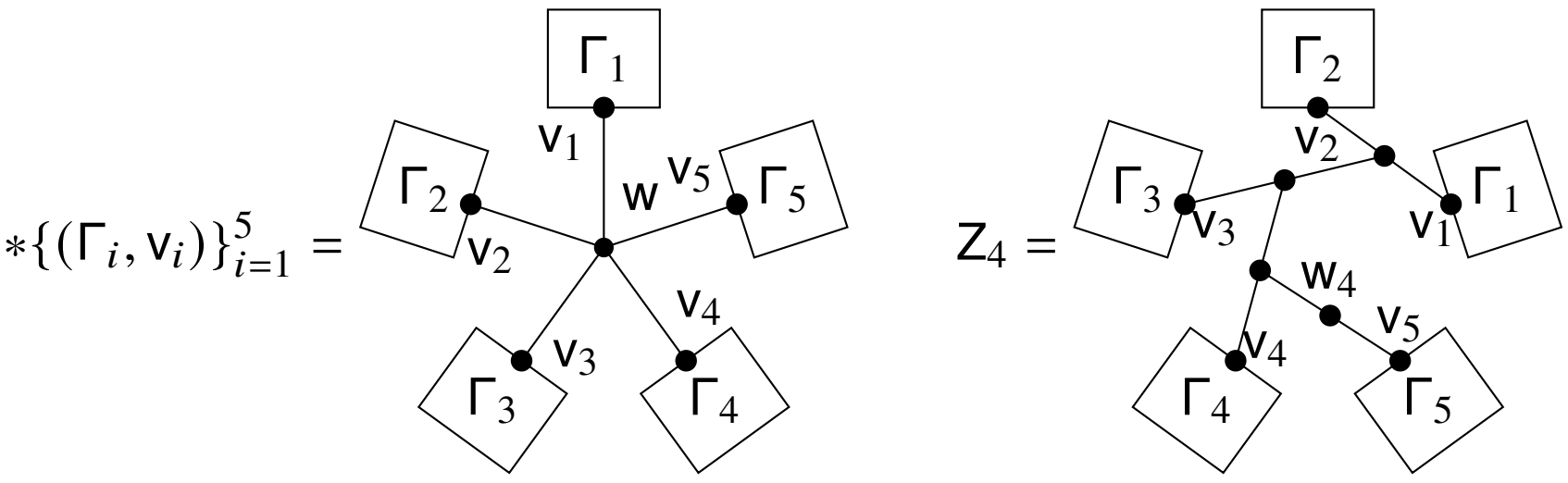
\begin{figure}[ht]
\[
*\{(\graf_i,\sfv_i)\}_{i=1}^{5}=
\begin{tikzpicture}[baseline=-.5ex]
\fill (0,0) circle (2pt);
\node at (54:0.45) {\(\sfw\)};
\foreach \i in {1,2,3,4,5} {
\draw[fill] (0,0) -- ({72*\i+18}:1) circle (2pt);
\draw ({72*\i+18+22}:0.81) node {\(\sfv_{\i}\)};
\begin{scope}[rotate={72*\i+18}]
\draw (1,-0.4) rectangle (1.7, 0.4) node[pos=0.5] {\(\graf_{\i}\)};
\end{scope}
}
\end{tikzpicture}
\qquad
\mathsf{Z}_4=
\begin{tikzpicture}[baseline=-.5ex]
\foreach \i in {1,2,3,4,5} {
\begin{scope}[rotate={72*(\i-1)+18}]
\draw (1,-0.4) rectangle (1.7, 0.4) node[pos=0.5] {\(\graf_{\i}\)};
\end{scope}
}
\draw[fill] (18:1) circle (2pt) node[below=1ex, left=-1ex] {\(\sfv_1\)} -- coordinate[midway] (m1) ({72+18}:1) circle (2pt) node[below] {\(\sfv_2\)};
\draw[fill] (m1) circle(2pt) -- coordinate[midway] (m2) ({72*2+18:1}) circle (2pt) node[below=1ex, right=-.5ex] {\(\sfv_3\)};
\draw[fill] (m2) circle (2pt) -- coordinate[midway] (m3) ({72*3+18:1}) circle (2pt) node[above=.5ex, right=-.5ex] {\(\sfv_4\)};
\draw[fill] (m3) circle (2pt) -- coordinate[midway] (m4) ({72*4+18:1}) circle (2pt) node[above=0ex] {\(\sfv_5\)};
\draw[fill] (m4) circle (2pt) node[above] {\(\sfw_4\)};
\end{tikzpicture}
\]
\caption{Free product of graphs as an \(m\)-ary operation and as a composition of binary operations.}
\label{figure:m-ary vs binary}
\end{figure}

For an indexed family \(\mathcal A=\{(\graf_i,\sfv_i)\}_{i=1}^m\) of finite connected based graphs, \(m\ge2\), the \emph{free product} \(*\mathcal A\) is obtained from the disjoint union of the \(\graf_i\) and an \(m\)-star by identifying the \(i\)-th leaf with \(\sfv_i\). We call the \(\graf_i\) the \emph{factors} and the star the \emph{connecting star}. We also write \((\graf_1,\sfv_1)*\cdots*(\graf_m,\sfv_m)\) for \(*\mathcal A\); see \Cref{Remark:FreeProduct,figure:m-ary vs binary}. In \(\bar{*\mathcal A}\), each lift of the connecting star meets one copy of each \(\bar{\graf_i}\) at a gate; see \Cref{figure:universal cover}.

\begin{convention}\label{Conv:Pair}
Let \(X\) be a metric space.
In a pair \((X,A)\), the \emph{marked set} \(A\) has the induced metric and is \(C\)-dense in \(X\) for some \(C\ge0\). For a universal covering map \(p:\bar X\to X\), we write \(\bar{(X,A)}=(\bar X,p^{-1}(A))\). In particular, for a based graph \((\graf,\sfv)\), the marked set in \(\bar{(\graf,\sfv)}\) is the entire fiber over \(\sfv\).
\end{convention}

\begin{definition}[Relative (quasi-)isometry]\label{Def:RelQI}
For \(L\ge1\), a quasi-isometry \(q:X_1\to X_2\) is a \emph{relative \(L\)-quasi-isometry} of the pairs \((X_i,A_i)\) if its restriction is an \(L\)-bilipschitz bijection:
\[
q_0=q|_{A_1}:A_1\longrightarrow A_2,\qquad L^{-1}d_{X_1}(a,b)\le d_{X_2}(q_0(a),q_0(b))\le Ld_{X_1}(a,b)\quad(a,b\in A_1).
\]
A \emph{relative isometric embedding} is an isometric embedding \(q:X_1\to X_2\) with \(q(A_1)\subseteq A_2\); a \emph{relative isometry} is an isometry with \(q(A_1)=A_2\).
\end{definition}

For example, if both marked sets are \(C\)-dense and \(r_1:X_1\to A_1\) is a retraction moving points by at most \(C\), then \(q_0\) has the following \((L,2LC)\)-quasi-isometric extension:
\[
X_1\xrightarrow{\ r_1\ } A_1\xrightarrow{\ q_0\ }A_2\hookrightarrow X_2 .
\]
We allow other extensions since the map on a lifted factor may already be prescribed. We write \(q^{-1}\) for a chosen quasi-inverse of a quasi-isometry \(q\), requiring \(q^{-1}|_{A_2}=q_0^{-1}\) in the relative case. If \(q\) restricts to prescribed isometries between copies, then we may likewise require \(q^{-1}\) to restrict to their inverses, provided these choices agree on overlaps: this changes the quasi-inverse by only a bounded distance.

\begin{remark}\label{Remark:FreeProduct}
The \(m\)-ary free product and the iterated binary free product need not be isomorphic as graphs. To compare them, let \(\mathsf Z_1=(\graf_1,\sfv_1)*(\graf_2,\sfv_2)\) and successively form
\[\mathsf Z_k=(\mathsf Z_{k-1},\sfw_{k-1})*(\graf_{k+1},\sfv_{k+1})\qquad(2\le k\le m-1),\]
where \(\sfw_j\) denotes the center of the connecting \(2\)-star of \(\mathsf Z_j\); see \Cref{figure:m-ary vs binary}. The two constructions attach the same factors to the leaves of two finite trees. Mapping one tree to the other relative to the leaves and lifting gives a relative quasi-isometry \(\bar{(\mathsf Z_{m-1},V)}\rightarrow\bar{(*\mathcal A,V)}\) for \(V=\{\sfv_1,\ldots,\sfv_m\}\), which matches the copies of each \(\bar{(\graf_i,\sfv_i)}\) bijectively by relative isometries. Collapsing the tree also gives a quasi-isometry to the universal cover of the wedge \(\vee_i(\graf_i,\sfv_i)\).
\end{remark}

For two relative quasi-isometries \(q_i:(X_i,A_i)\to(Y_i,B_i)\), \(i=1,2\), agreement on the overlap is expressed by the following commutative diagram, where the middle column records the intersections of the spaces and of their marked sets:
\[
\begin{tikzcd}[column sep=4em, row sep=2em]
(X_1,A_1)\arrow[d,"q_1"] & (X_0,A_0)\arrow[l,hook']\arrow[r,hook]\arrow[d,"q_1|_{X_0}"] & (X_2,A_2)\arrow[d,"q_2"]\\
(Y_1,B_1)& (Y_0,B_0)\arrow[l,hook']\arrow[r,hook] & (Y_2,B_2)
\end{tikzcd}
\]
We require the same compatibility for the chosen quasi-inverses of the \(q_i\). For a similar compatibility condition in the setting of trees of spaces, where the corresponding diagram is required to commute up to uniformly bounded error, see \cite[Figure~1 and Corollary~2.16]{CM17}.

The following gluing lemma will be applied to the one-skeleta of cube complexes, with the edge-path metric on their vertex sets.

\begin{lemma}\label{Lem:RelQI}
Let \(\graf=\bigcup_\alpha\graf_\alpha\) and \(\grafl=\bigcup_\alpha\grafl_\alpha\) be connected graphs covered by connected subgraphs. Suppose that the quasi-isometries \(q_\alpha:V(\graf_\alpha)\to V(\grafl_\alpha)\) and their chosen quasi-inverses have uniform constants in the intrinsic metrics, including a uniform bound on the distances of both compositions from the identity. If the \(q_\alpha\) agree on overlaps and the chosen quasi-inverses \(q_\alpha^{-1}\) do likewise, then
\[
\bigcup_\alpha q_\alpha:V(\graf)\longrightarrow V(\grafl),\qquad
\bigcup_\alpha q_\alpha^{-1}:V(\grafl)\longrightarrow V(\graf)
\]
are quasi-isometries with constants independent of the number of subgraphs, and each is a quasi-inverse of the other. If these maps restrict to mutually inverse bijections between given marked subsets of \(V(\graf)\) and \(V(\grafl)\), then they are relative quasi-isometries. The same conclusions hold for maps defined on the entire metric graphs with unit-length edges, with the marked sets still taken to consist of vertices.
\end{lemma}
\begin{proof}
Since each edge lies in some subgraph, its endpoints map a uniformly bounded distance apart in either direction. Thus both maps are Lipschitz and their compositions remain a uniformly bounded distance from the identity. On the marked sets the restrictions are therefore bilipschitz.

If the maps are defined on the entire metric graphs with unit edges, then a geodesic of length at most one meets at most two open edges, so its endpoints map a uniformly bounded distance apart. Subdividing longer geodesics gives the quasi-isometry bounds. On marked sets of vertices the restrictions are bilipschitz since distinct vertices are at distance at least one.
\end{proof}

In applying this lemma to square complexes with the cubical \(\ell^1\) metric, we first glue the maps on vertex sets. Since each point is within distance two of a vertex of the same cell and the local quasi-isometry constants are uniform, the resulting bounds extend to the maps on the whole complexes.

\begin{lemma}\label{Lem:RelQIProduct}
If \(q_i:(X_i,A_i)\to(Y_i,B_i)\) are relative \(L\)-quasi-isometries for \(i=1,2\), then so is their product for the \(\ell^1\) metrics:
\[
q_1\times q_2:(X_1\times X_2,A_1\times A_2)\longrightarrow(Y_1\times Y_2,B_1\times B_2).
\]
\end{lemma}

We will also use the following consequence of Whyte's theorem on quasi-isometries of nonamenable spaces \cite{Why99}.

\begin{lemma}\label{Lem:MarkedTreeMatching}
For \(i=1,2\), let \(\graf_i\) be a finite connected graph with nonabelian free fundamental group and let \(A_i\subseteq V(\bar{\graf_i})\) be the full preimage of a nonempty subset of \(V(\graf_i)\). Every quasi-isometry \(q:\bar{\graf_1}\to\bar{\graf_2}\) admits a bilipschitz bijection
\[
q_0:A_1\longrightarrow A_2,\qquad \sup_{a\in A_1}d\bigl(q_0(a),q(a)\bigr)<\infty.
\]
Thus a bounded modification of \(q\) agrees with \(q_0\) on \(A_1\). If \(q\) maps pairwise disjoint subtrees avoiding \(A_1\) isometrically onto pairwise disjoint subtrees avoiding \(A_2\), then we may keep these restrictions unchanged and choose a quasi-inverse of the modified map that agrees with their inverses and with \(q_0^{-1}\) on \(A_2\).
\end{lemma}
\begin{proof}
Since \(A_1\) and \(A_2\) are coarsely dense, moving \(q|_{A_1}\) a bounded distance into \(A_2\) gives a quasi-isometry \(A_1\to A_2\). Both sets are uniformly discrete, have bounded geometry, and are quasi-isometric to nonabelian free groups, so Whyte's theorem gives a bilipschitz bijection \(q_0\) at bounded distance from this map. Changing \(q\) only on \(A_1\) preserves its prescribed restrictions; on \(A_2\) and on the disjoint image subtrees we can likewise use the exact inverses, since this changes any quasi-inverse of \(q\) by only a bounded distance.
\end{proof}

We now write the comparisons of \cite[\S1]{PW02} in the relative form needed here. In the remaining lemmas, all factors are finite connected based graphs with nontrivial fundamental group. A prescribed map on a lifted factor is understood up to precomposition and postcomposition by deck transformations; for two copies of the same based graph, we use elevations of their fixed identification.

\begin{lemma}[Relative version of {\cite[Lemma~1.1]{PW02}}]\label{Lemma1.1inPW}
Let \((\graf,\sfv)\) and \((\grafl,\sfw)\) be based graphs as above, and let \(\mathsf Z\) be obtained by joining disjoint copies of the graphs \(\bar{\graf_i}\) and \(\bar{\grafl_j}\) by connecting edges, where \((\graf_i,\sfv_i)\) and \((\grafl_j,\sfw_j)\) are finite based graphs and the gates in each copy form the fiber over its base vertex. Assume the following:
\begin{itemize}
\item Each connecting edge joins a copy of some \(\bar{\graf_i}\) to a copy of some \(\bar{\grafl_j}\), exactly one connecting edge meets each gate, and collapsing each copy to a point gives a tree.
\item For each copy we are given a relative quasi-isometry \(\bar{(\graf,\sfv)}\rightarrow\bar{(\graf_i,\sfv_i)}\) or \(\bar{(\grafl,\sfw)}\rightarrow\bar{(\grafl_j,\sfw_j)}\) with uniform quasi-isometry constants on the graphs and uniform bilipschitz constants on the fibers.
\end{itemize}
Write \(V\) for the set of all gates in \(\mathsf Z\), \(\mathsf Z_1=(\graf,\sfv)*(\grafl,\sfw)\), and \(V_1=\{\sfv,\sfw\}\). Then there is a relative quasi-isometry
\[
\varphi:\bar{(\mathsf Z_1,V_1)}\longrightarrow(\mathsf Z,V)
\]
with the following properties:
\begin{enumerate}
\item The map \(\varphi\) induces a bijection between the copies of \(\bar\graf\) and those of the \(\bar{\graf_i}\), and likewise for \(\bar\grafl\) and the \(\bar{\grafl_j}\). On each copy it agrees with the prescribed map up to deck transformations.
\item The map \(\varphi\) takes each connecting \(2\)-star to the edge joining the corresponding copies, and every connecting edge is obtained in this way exactly once.
\end{enumerate}
\end{lemma}
\begin{proof}
As in the proof of \cite[Lemma~1.1]{PW02}, start with a copy of \(\bar\graf\) and choose a copy of \(\bar{\graf_i}\) in \(\mathsf Z\). The prescribed map matches the gates bijectively, so we can map each incident connecting \(2\)-star linearly onto the corresponding edge. On each adjacent copy, compose the prescribed map with a deck transformation to match the gate at the other end. Since collapsing the copies gives a tree, we can continue inductively. The maps agree at the gates, as do their chosen quasi-inverses, so the result follows from \Cref{Lem:RelQI}.
\end{proof}

\begin{lemma}[Relative version of {\cite[Lemma~1.4]{PW02}}]\label{Lemma1.4inPW}
Let \((\graf,\sfv)\) and \((\grafl,\sfw)\) be finite based graphs as above, let \((\grafl',\sfw')\) be a copy of the latter, and set
\[(\mathsf Z_1,V_1)=((\graf,\sfv)*(\grafl,\sfw),\{\sfv,\sfw\})\quad\text{and}\quad
(\mathsf Z_2,V_2)=(*\{(\graf,\sfv),(\grafl,\sfw),(\grafl',\sfw')\},\{\sfv,\sfw,\sfw'\}).\]
Then there is a relative quasi-isometry \(\bar{(\mathsf Z_1,V_1)}\to\bar{(\mathsf Z_2,V_2)}\) matching the following copies bijectively by relative isometries:
\begin{itemize}
\item the copies of \(\bar{(\graf,\sfv)}\) on the two sides;
\item the copies of \(\bar{(\grafl,\sfw)}\) on the first side with those of \(\bar{(\grafl,\sfw)}\) and \(\bar{(\grafl',\sfw')}\) on the second, taken together.
\end{itemize}
\end{lemma}
\begin{proof}
Following \cite[proof of Lemma~1.4]{PW02}, suppress the centers of the connecting \(2\)-stars and root the tree of copies at a copy of \(\bar\graf\). For each copy of \(\bar\graf\), let \([x_0,y_0]\) be the connecting edge toward the root, with \(x_0\) in that copy; at the root choose any connecting edge. Translate a fixed forward orbit of a gate under a nontrivial deck transformation to obtain distinct gates \(x_0,x_1,\ldots\) with uniformly bounded steps. Keeping \([x_0,y_0]\) fixed, slide the attachment at \(x_i\) to \(x_{i-1}\) for \(i\ge1\), then slide the extra attachment at \(x_0\) across to \(y_0\).

In each copy of \(\bar\grafl\), every gate except possibly the one that originally led toward the root now has one edge to a copy of \(\bar\graf\) and one to another copy of \(\bar\grafl\). If an edge of either type is missing at the exceptional gate, then we repeat the shift starting at that gate, moving only the attachments of the missing type. These uniformly bounded slides induce a quasi-isometry fixing the copies pointwise.

Subdivide the new edges between copies of \(\bar\grafl\). The bipartition of each resulting tree of such copies identifies their union with the universal cover of \((\grafl,\sfw)*(\grafl',\sfw')\). Since the graph downstairs has rank at least two, \Cref{Lem:MarkedTreeMatching} applied to the identity matches the gates bijectively with the new midpoints at bounded distance. Using this matching in each such component, we slide the edges leading to copies of \(\bar\graf\) to the corresponding midpoints, leaving the copies themselves fixed. This gives the required connecting \(3\)-stars.
\end{proof}

For \(m\ge1\), let \((\mathsf R_m,\sfr_m)\) be the bouquet of \(m\) loops with its central vertex. When the loops represent grapes, we subdivide each into three edges, which changes distances in the universal cover by a factor of at most three. By \cite[Theorem~2.1]{PW02}, the free product of at least two infinite finitely generated groups retains its quasi-isometry type after taking a further free product with \(\bbF_m\). For our application we also need to know how the comparison acts on the original graph factors.

\begin{lemma}\label{Lem:PWLem5}
For a family \(\mathcal A=\{(\graf_1,\sfv_1),\ldots,(\graf_n,\sfv_n)\}\) of finite based graphs, \(n\ge2\), put \(V=\{\sfv_1,\ldots,\sfv_n\}\) and let
\[
\mathsf Z_1=*\mathcal A,\qquad
\mathsf Z_2=*(\mathcal A\cup\{(\mathsf R_m,\sfr_m)\}),\qquad
\mathsf Z_3=(\mathsf Z_1,c)\vee(\mathsf R_m,\sfr_m),
\]
where \(c\) is the center of the connecting star. For \(1\le i<j\le3\), there is a relative quasi-isometry \(\varphi_{i,j}:\bar{(\mathsf Z_i,V)}\to\bar{(\mathsf Z_j,V)}\) that bijectively matches the copies of each \(\bar{(\graf_k,\sfv_k)}\) on the two sides and restricts to a relative isometry on each copy.
\end{lemma}
\begin{proof}
To construct \(\varphi_{1,3}\), we compare the universal covers of \(\mathsf Z_1\) and \(\mathsf Z_3\) with that of \((\mathsf Z_1,c)*(\mathsf Z_1,c)\). To duplicate one factor of \(\mathcal A\), group the remaining factors as a single based graph, apply \Cref{Lemma1.4inPW}, and regroup as in \Cref{Remark:FreeProduct}. Duplicating each factor in turn and placing one copy of each on each side gives the first comparison. On each copy of \(\bar{\graf_i}\), the resulting map covers the identity on \(\graf_i\).

In \(\bar{\mathsf Z_3}\), the lifts of the bouquet edges join copies of \(\bar{\mathsf Z_1}\) in a tree, with \(2m\) edge ends at every lift of \(c\). Since \(\pi_1(\mathsf Z_1)\) is nonabelian free, we can match these ends bijectively to the lifts of \(c\) in each copy at uniformly bounded distance: attach \(2m\) hanging edges at \(c\), one for each end of a bouquet edge, and apply \Cref{Lem:MarkedTreeMatching} to a lift of the map collapsing the new edges, marking the new leaves in the source and \(c\) in the target. Sliding each end to the corresponding lift of \(c\) gives a quasi-isometry as in the proof of \Cref{Lemma1.4inPW}. There is now one connecting edge at each gate, so the bipartition of the tree and \Cref{Lemma1.1inPW} give the second comparison using isometries covering the identity on \(\mathsf Z_1\) on each copy.

This gives \(\varphi_{1,3}\), while collapsing the edge from the center of the connecting star in \(\mathsf Z_2\) to \(\sfr_m\) gives \(\varphi_{2,3}\) by a homotopy equivalence relative to \(\mathsf Z_1\). Thus
\[
\bar{(\mathsf Z_1,V)}\xrightarrow{\ \varphi_{1,3}\ }\bar{(\mathsf Z_3,V)}\xleftarrow{\ \varphi_{2,3}\ }\bar{(\mathsf Z_2,V)},\qquad
\varphi_{1,2}=\varphi_{2,3}^{-1}\circ\varphi_{1,3}.\qedhere\]
\end{proof}

\begin{lemma}\label{Lem:PWLem1}
Let \((\graf_i,\sfv_i)\), \(i=1,2,3\), be three copies of the same finite based graph \((\graf,\sfv)\). For \(n\ge1\), set
\[
(\mathsf Z,V)=((\graf_1,\sfv_1)*(\graf_2,\sfv_2),\{\sfv_1,\sfv_2\}),\qquad
(\mathsf Z_n,V_n)=((\graf_3,\sfv_3)*(\mathsf R_n,\sfr_n),\{\sfv_3\}).
\]
There is a relative quasi-isometry \(\varphi:\bar{(\mathsf Z,V)}\rightarrow\bar{(\mathsf Z_n,V_n)}\) that induces a bijection between the copies of \(\bar{(\graf_1,\sfv_1)}\) and \(\bar{(\graf_2,\sfv_2)}\), taken together, and the copies of \(\bar{(\graf_3,\sfv_3)}\). Its restriction to each copy is a relative isometry.
\end{lemma}
\begin{proof}
Let \(\mathsf Z'=*\{(\graf_1,\sfv_1),(\graf_2,\sfv_2),(\mathsf R_n,\sfr_n)\}\). Duplicating \((\graf_3,\sfv_3)\) by \Cref{Lemma1.4inPW} and then removing the bouquet by \Cref{Lem:PWLem5} gives
\[
\bar{(\mathsf Z_n,V_n)}\longrightarrow\bar{(\mathsf Z',V)}\longrightarrow\bar{(\mathsf Z,V)}.
\]
Both maps match the marked sets bijectively and restrict to isometries on the corresponding copies of \(\bar\graf\), so we can choose a quasi-inverse of the composition with the required restrictions.
\end{proof}

Combining these comparisons gives the relative quasi-isometry used in \Cref{Subsection:Quasi-folding}.

\begin{lemma}\label{Lemma:PWConclusion}
Consider two finite indexed families of based graphs
\[\mathcal A=\{(\graf_i,\sfv_i)\}_{i=1}^n,\qquad \mathcal B=\{(\grafl_j,\sfw_j)\}_{j=1}^m,\qquad n,m\ge2.\]
Let \(R\) be a set of pairs \((i,j)\) in which every index on each side occurs, and for each \((i,j)\in R\) prescribe a relative quasi-isometry
\[\varphi_{i,j}:\bar{(\graf_i,\sfv_i)}\longrightarrow\bar{(\grafl_j,\sfw_j)}.\]
Set \(A=\{\sfv_1,\ldots,\sfv_n\}\) and \(B=\{\sfw_1,\ldots,\sfw_m\}\). Then there is a relative quasi-isometry
\[\varphi:\bar{(*\mathcal A,A)}\longrightarrow\bar{(*\mathcal B,B)}\]
that gives a bijection between the copies of the \(\bar{\graf_i}\) and those of the \(\bar{\grafl_j}\). If a copy of \(\bar{\graf_i}\) corresponds to a copy of \(\bar{\grafl_j}\), then \((i,j)\in R\) and the restriction of \(\varphi\) to that copy is \(\varphi_{i,j}\), up to deck transformations. The same holds if a bouquet is attached at the center of either connecting star.
\end{lemma}
\begin{proof}
Duplicate factors by \Cref{Remark:FreeProduct,Lemma1.4inPW} until both families have one factor for each allowed pair \((i,j)\). Match the edges of the two connecting stars by their common index \((i,j)\); on each new factor use \(\varphi_{i,j}\) up to a deck transformation matching the prescribed gate, as in \Cref{Lemma1.1inPW}. To obtain \(\varphi\), precompose with the duplication map on the first side and postcompose with a quasi-inverse of the duplication map on the second side that agrees with the inverse isometries on the matched copies. The assertion about bouquets follows from \Cref{Lem:PWLem5}.
\end{proof}

\section{Operations on large bunches of grapes}\label{section:Operations}
In this section, we introduce three types of operations on large bunches of grapes and show that each preserves the quasi-isometry type of the corresponding \(2\)-braid group.

\subsection{Pruning and splicing twigs}\label{section:eliminating}
In this subsection, we also allow the nonminimal models that arise during pruning. We use the following result to describe how pruning a bare twig affects the braid group.

\begin{lemma}\label{NoHangingEdge}
Let \(\sfw\) be a leaf of a finite connected graph \(\graf'\), let \(\sfv\) be its unique neighbor, and suppose that \(\graf=\graf'\setminus\{\sfw\}\) contains an edge. Then \(\bbB_2(\graf')\cong\bbB_2(\graf)\ast\bbF_N\), where \(N=\val_{\graf}(\sfv)-1\).
\end{lemma}
\begin{proof}
If \(\val_{\graf}(\sfv)\ge2\), then the formula follows from \cite[Corollary~3.17]{AnO26} after subdivision. Otherwise, adjoining the leaf merely lengthens the hanging edge at \(\sfv\), and \(N=0\).
\end{proof}

\begin{definition}[Pruning and splicing twigs]
\label{Def:Elimination}
Let \(\graf=(\sfT,\loops)\in\grapegraph_{\larg}\).
\begin{enumerate}
\item
The operation of \emph{pruning a bare twig} consists of choosing a \emph{bare} twig, that is, a twig \(\sft=[\sfv,\sfw]\) with \(\sfw\) a leaf of \(\sfT\) and \(\loops(\sfw)=0\), and deleting \(\sfw\) together with \(\sft\) from \(\graf\).
\item
The operation of \emph{splicing twigs} consists of choosing two twigs \(\sft_1=[\sfu,\sfv]\) and \(\sft_2=[\sfv,\sfw]\) meeting at a bivalent vertex \(\sfv\) of \(\sfT\) with \(\loops(\sfv)=0\) and replacing their union with the single twig \([\sfu,\sfw]\).
\end{enumerate}
\end{definition}


The following description shows that the normal representative does not depend on the order of pruning and splicing.

\begin{lemma}\label{lemma:elimination}
Let \(\graf=(\sfT,\loops)\in\grapegraph_{\larg}\). Repeatedly pruning bare twigs leaves the smallest subtree of \(\sfT\) containing all the vertices carrying grapes, together with their grapes. Splicing the twigs at the remaining bivalent vertices carrying no grapes gives a normal bunch \(\graf_{\mathsf{normal}}\), called the \emph{normal representative} of \(\graf\). The result is independent of the order of pruning and splicing.
\end{lemma}
\begin{proof}
Pruning leaves this subtree unchanged, and splicing either leaves it unchanged or suppresses one of its bivalent vertices carrying no grapes. Each operation reduces the number of vertices. If the stem still properly contains the subtree, then any vertex farthest from it is a leaf carrying no grapes. Thus the process ends precisely when only the indicated subtree remains and all such bivalent vertices have been suppressed.
\end{proof}
\begin{theorem}\label{theorem:2-free factor}
Let \(\graf\in\grapegraph_{\larg}\) and let \(\graf_{\mathsf{normal}}\in\grapegraph_{\norm}\) be the normal representative of \(\graf\).
Then \(\bbB_2(\graf)\) is quasi-isometric to \(\bbB_2(\graf_{\mathsf{normal}})\).   
\end{theorem}
\begin{proof}
Splicing twigs preserves the homeomorphism type of the graph and hence its \(2\)-braid group. By \Cref{lemma:elimination}, we may first prune all bare twigs. Applying \Cref{NoHangingEdge} at each step gives
\[
\bbB_2(\graf)\cong\bbB_2(\graf_{\mathsf{normal}})*\bbF_k
\qquad\text{for some }k\ge0.
\]
By \Cref{Thm:QIbetweenGBGs}, \(\bbB_2(\graf_{\mathsf{normal}})\cong\pi_1(\cUP_2(\graf_{\mathsf{normal}}))*\bbF_N\) for some \(N\ge2\), so \Cref{PW} gives the required quasi-isometry. Since a single pruning or splicing move leaves the normal representative unchanged up to isomorphism by \Cref{lemma:elimination}, it also preserves the quasi-isometry type of the \(2\)-braid group.
\end{proof}



\subsection{Picking grapes}\label{Subsection:PickingGrapes}
The second operation changes the number of grapes at a vertex while leaving the stem unchanged. The condition below identifies a class of grapes that can be removed without changing the quasi-isometry type of the \(2\)-braid group.

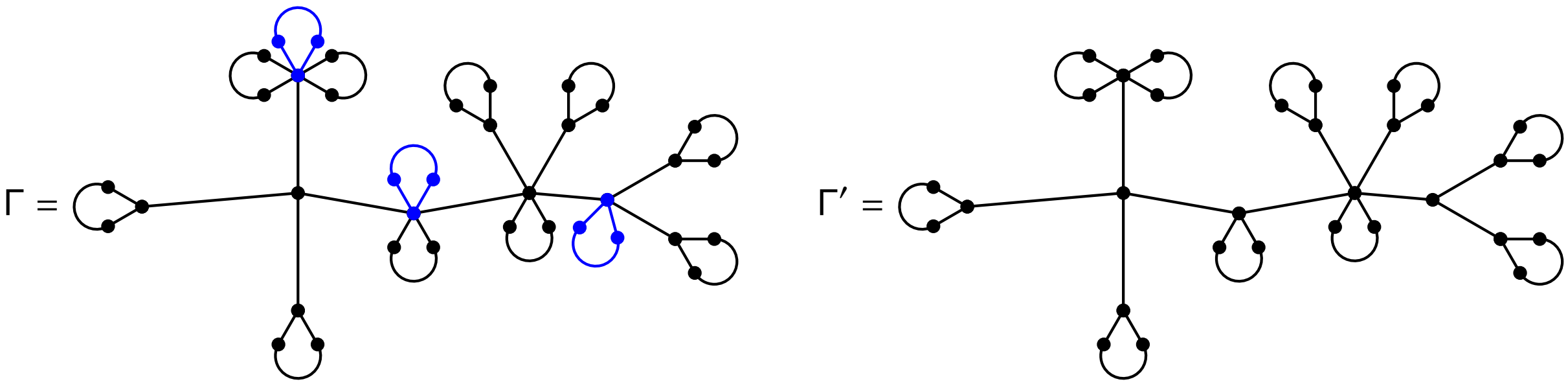
\begin{figure}[ht]
\[
\graf=\begin{tikzpicture}[baseline=-.5ex, scale=0.8]
\draw[thick,fill] (0,0) circle (2pt) node (A) {} -- ++(5:2) circle(2pt) node(B) {} -- +(0,1.5) circle (2pt) node (C) {}+(0,0) -- +(0,-1.5) circle (2pt) node(D) {} +(0,0) -- ++(-10:1.5) circle(2pt) node(E) {} -- ++(10:1.5) circle(2pt) node(F) {} -- +(120:1) circle(2pt) node(G) {} +(0,0) -- +(60:1) circle (2pt) node(H) {} +(0,0) -- ++(-5:1) circle (2pt) node(I) {} -- +(30:1) circle(2pt) node(J) {} +(0,0) -- +(-30:1) circle (2pt) node(K) {};
\grape[180]{A}
\grape[0]{C} \grape[180]{C}
\grape[-90]{D}
\grape[-90]{F}
\grape[120]{G}
\grape[60]{H}
\grape[-30]{K}
\grape[30]{J}
\grape[-90]{E}
\begin{scope}[blue]
\grape[90]{C}
\grape[90]{E}
\grape[-105]{I}
\end{scope}
\end{tikzpicture}
\qquad
\graf'=\begin{tikzpicture}[baseline=-.5ex, scale=0.8]
\draw[thick,fill] (0,0) circle (2pt) node (A) {} -- ++(5:2) circle(2pt) node(B) {} -- +(0,1.5) circle (2pt) node (C) {}+(0,0) -- +(0,-1.5) circle (2pt) node(D) {} +(0,0) -- ++(-10:1.5) circle(2pt) node(E) {} -- ++(10:1.5) circle(2pt) node(F) {} -- +(120:1) circle(2pt) node(G) {} +(0,0) -- +(60:1) circle (2pt) node(H) {} +(0,0) -- ++(-5:1) circle (2pt) node(I) {} -- +(30:1) circle(2pt) node(J) {} +(0,0) -- +(-30:1) circle (2pt) node(K) {};
\grape[180]{A}
\grape[0]{C} \grape[180]{C}
\grape[-90]{D}
\grape[-90]{F}
\grape[120]{G}
\grape[60]{H}
\grape[-30]{K}
\grape[30]{J}
\grape[-90]{E}
\end{tikzpicture}
\]
\caption{The bunch \(\graf'\) is obtained from \(\graf\) by picking the grapes drawn in blue.}
\label{figure:pickable grapes}
\end{figure}

\begin{definition}[Picking grapes]\label{definition:picking}
Let \(\graf=(\sfT,\loops)\in\grapegraph_{\norm}\). 
The operation of \emph{picking a grape} consists of choosing a \emph{pickable} grape, that is, a grape \(\sfC\) at a stem vertex \(\sfv\) satisfying \(\loops(\sfv)+\val_{\sfT}(\sfv)\ge4\), and deleting \(\sfC\setminus\{\sfv\}\) from \(\graf\). Equivalently, the resulting bunch \(\graf'=(\sfT',\loops')\) is given by
\begin{align*}
\sfT' &= \sfT
\qquad\text{and}\qquad
\loops'(\sfw) =\begin{cases}
\loops(\sfw) & \sfw\neq \sfv;\\
\loops(\sfv)-1 & \sfw=\sfv.
\end{cases}
\end{align*}
\end{definition}
Attaching a grape reverses a picking move if and only if the new grape is pickable in the resulting bunch. Picking a grape leaves the bunch in \(\grapegraph_{\norm}\); see \Cref{figure:pickable grapes}.

\begin{theorem}\label{theorem:loop reducing}
Suppose that a bunch of grapes \(\graf'\) is obtained from \(\graf\in\grapegraph_{\norm}\) by repeatedly applying the operation of picking a grape. Then \(\bbB_2(\graf)\) and \(\bbB_2(\graf')\) are quasi-isometric.
\end{theorem}

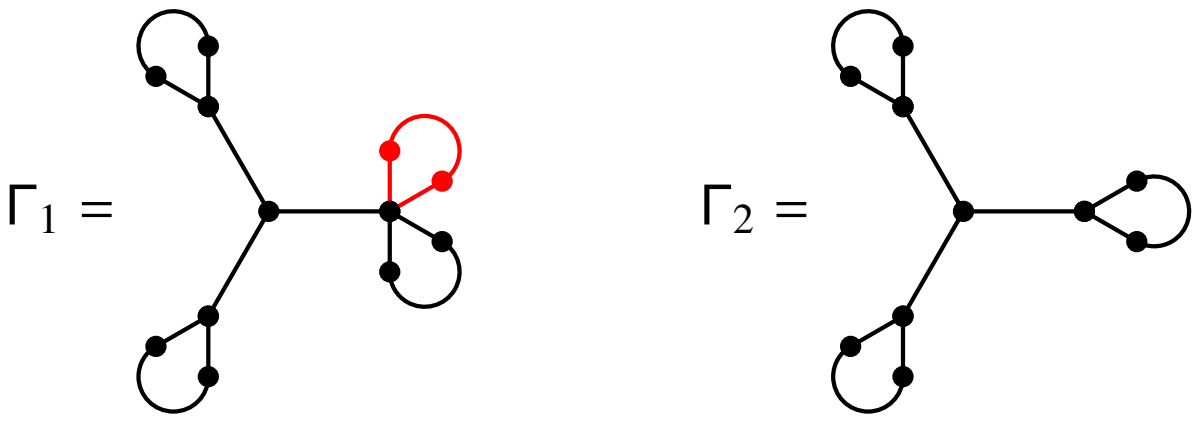
\begin{figure}[ht]
\[
\graf_1=\begin{tikzpicture}[baseline=-.5ex, scale=0.8]
\draw[thick,fill] (0,0) circle (2pt) node (A) {} -- ++(0:1) circle(2pt) node(B) {} 
(0,0) -- +(120:1) circle (2pt) node (C) {} 
(0,0) -- +(240:1) circle (2pt) node(D) {};
\begin{scope}[red]
\grape[60]{B}
\end{scope}
\grape[-60]{B}
\grape[120]{C}
\grape[240]{D}
\end{tikzpicture}
\qquad\qquad
\graf_2=\begin{tikzpicture}[baseline=-.5ex, scale=0.8]
\draw[thick,fill] (0,0) circle (2pt) node (A) {} -- ++(0:1) circle(2pt) node(B) {} 
(0,0) -- +(120:1) circle (2pt) node (C) {} 
(0,0) -- +(240:1) circle (2pt) node(D) {};
\grape[0]{B}
\grape[120]{C}
\grape[240]{D}
\end{tikzpicture}
\]
\caption{Removing a non-pickable grape can change the quasi-isometry type.}
\label{RemovingOneLoop}
\end{figure}

\begin{example}\label{Ex:NonPickableGrape}
Let \(\graf_1\) and \(\graf_2\) be the two normal bunches over the \(3\)-star \(\sfS_3\) shown in \Cref{RemovingOneLoop}; the grape drawn in red in \(\graf_1\) is not pickable, and removing it gives \(\graf_2\). By \Cref{Lem:RIconnected}, the three maximal products of \(\cUP_2(\graf_i)\) correspond to the twigs of \(\sfS_3\). For the vertex corresponding to the twig joining the center to a leaf \(\sfw\), the fundamental group of the label is \(\bbF_{\loops(\sfw)}\times\bbF_{\loops(\sfS_3)-\loops(\sfw)}\), with \(\loops\) taken in the respective bunch.
Thus \(\bar{\cUP_2(\graf_1)}\) contains a maximal product quasi-isometric to \(\bbF_2\times\bbF_2\), whereas every maximal product of \(\bar{\cUP_2(\graf_2)}\) is quasi-isometric to \(\bbZ\times\bbF_2\). The upstairs intersection complexes are therefore not isomorphic, so \Cref{theorem:IsobetInt,Thm:QIbetweenGBGs} show that the braid groups are not quasi-isometric. After forgetting the labels, however, the two intersection complexes are isomorphic: both are trees in which every vertex has countably infinite valence.
\end{example}

Since pickability at a vertex depends only on its valence in the stem and the number of grapes it carries, we may adjust the grape multiplicities vertex by vertex using picking moves and their inverses.

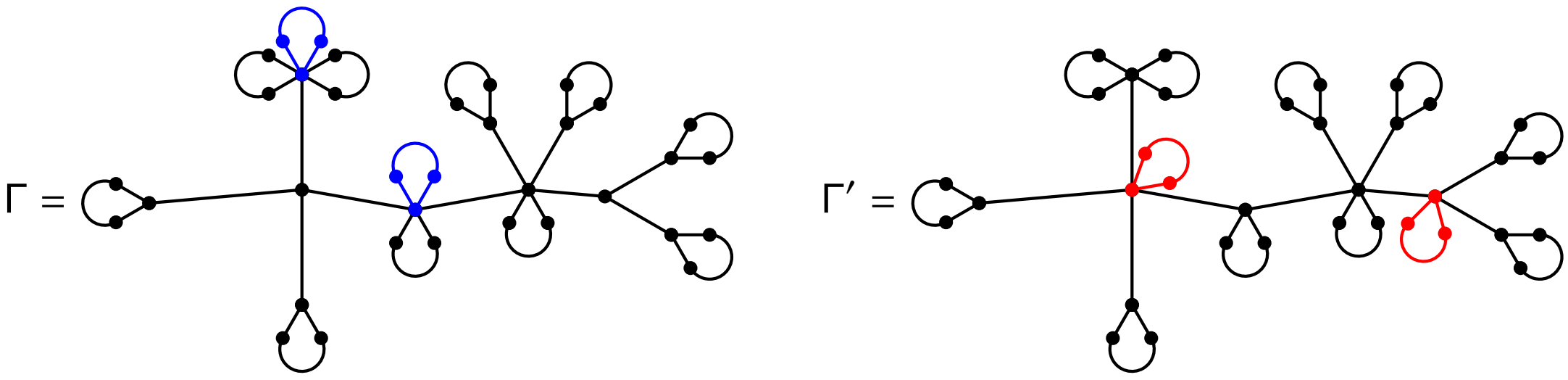
\begin{figure}[ht]
\[\graf=\begin{tikzpicture}[baseline=-.5ex, scale=0.7]
\draw[thick,fill] (0,0) circle (2pt) node (A) {} -- ++(5:2) circle(2pt) node(B) {} -- +(0,1.5) circle (2pt) node (C) {}+(0,0) -- +(0,-1.5) circle (2pt) node(D) {} +(0,0) -- ++(-10:1.5) circle(2pt) node(E) {} -- ++(10:1.5) circle(2pt) node(F) {} -- +(120:1) circle(2pt) node(G) {} +(0,0) -- +(60:1) circle (2pt) node(H) {} +(0,0) -- ++(-5:1) circle (2pt) node(I) {} -- +(30:1) circle(2pt) node(J) {} +(0,0) -- +(-30:1) circle (2pt) node(K) {};
\grape[180]{A}
\grape[0]{C} \grape[180]{C}
\grape[-90]{D}
\grape[-90]{F}
\grape[120]{G}
\grape[60]{H}
\grape[-30]{K}
\grape[30]{J}
\grape[-90]{E}
\begin{scope}[blue]
\grape[90]{C}
\grape[90]{E}
\end{scope}
\end{tikzpicture}
\qquad
\graf'=\begin{tikzpicture}[baseline=-.5ex, scale=0.7]
\draw[thick,fill] (0,0) circle (2pt) node (A) {} -- ++(5:2) circle(2pt) node(B) {} -- +(0,1.5) circle (2pt) node (C) {}+(0,0) -- +(0,-1.5) circle (2pt) node(D) {} +(0,0) -- ++(-10:1.5) circle(2pt) node(E) {} -- ++(10:1.5) circle(2pt) node(F) {} -- +(120:1) circle(2pt) node(G) {} +(0,0) -- +(60:1) circle (2pt) node(H) {} +(0,0) -- ++(-5:1) circle (2pt) node(I) {} -- +(30:1) circle(2pt) node(J) {} +(0,0) -- +(-30:1) circle (2pt) node(K) {};
\grape[180]{A}
\grape[0]{C} \grape[180]{C}
\grape[-90]{D}
\grape[-90]{F}
\grape[120]{G}
\grape[60]{H}
\grape[-30]{K}
\grape[30]{J}
\grape[-90]{E}
\begin{scope}[red]
\grape[40]{B}
\grape[-105]{I}
\end{scope}
\end{tikzpicture}\]
\caption{The rich representative \(\graf'\) of \(\graf\) is obtained by picking the grapes in blue and attaching the grapes in red.}
\label{figure:minimal rich representative}
\end{figure}

\begin{definition}[Rich representative]\label{def:richrepresentative}
For \(\graf=(\sfT,\loops)\in\grapegraph_\norm\), its \emph{rich representative} is the bunch \(\graf_{\mathsf{rich}}=(\sfT,\loops')\in\grapegraph_\rich\) defined by
\[
\loops'(\sfv)=
\begin{cases}
\min\{\loops(\sfv),2\} & \text{if } \val_{\sfT}(\sfv)=1,\\
1 & \text{if } \val_{\sfT}(\sfv)\ge2.
\end{cases}
\]
See \Cref{figure:minimal rich representative} for an example.
\end{definition}

\begin{corollary}\label{cor:rich}
Let \(\graf\in\grapegraph_{\norm}\) and let \(\graf'\in\grapegraph_{\rich}\) be the rich representative of \(\graf\).
Then \(\bbB_2(\graf)\) and \(\bbB_2(\graf')\) are quasi-isometric. 
\end{corollary}
\begin{proof}
If the multiplicity at a vertex exceeds the value in \Cref{def:richrepresentative}, then any grape at that vertex is pickable, so we pick grapes there until the prescribed value is reached. Since the bunch is normal and we use the minimal simplicial model, every stem vertex carrying no grape has valence at least three in the stem, so a grape attached there is pickable. Thus each step is either a picking move or its inverse, and \Cref{theorem:loop reducing} gives a quasi-isometry in either direction.
\end{proof}

In this subsection and the next, we use the stem vertices as marked points. For \(\graf=(\sfT,\loops)\in\grapegraph_\norm\), set
\begin{equation}\label{Eq:MarkedStemVertices}
\mathcal W(\graf)=V(\sfT),\qquad
\mathcal W(\cUD_2(\graf))=\{\{\sfu,\sfv\}\mid \sfu,\sfv\in V(\sfT),\ \sfu\ne\sfv\}.
\end{equation}
On a subgraph of \(\graf\) or a subcomplex of \(\cUD_2(\graf)\), we restrict the corresponding marked set, and on a universal cover we take its full inverse image. For a standard product structure with image \(K\), we mark the preimage of \(\mathcal W(K)\) in its domain. Unless otherwise specified, a relative quasi-isometry \(X\to Y\) is understood with respect to \(\mathcal W(X)\) and \(\mathcal W(Y)\), as in \Cref{Def:RelQI}.

To prove \Cref{theorem:loop reducing}, it suffices to consider a single move. For the rest of this subsection, let \(\graf'=(\sfT,\loops')\) be obtained from \(\graf=(\sfT,\loops)\) by picking a grape at \(\sfv\). We use the following notation:
\begin{itemize}
\item Let \(\sfT_1,\ldots,\sfT_n\) be the components of \(\sfT\setminus\{\sfv\}\), let \(\sfT_i^+\) be the corresponding extended \(\hat{\sfv}\)-component of \(\sfT\), and let \(\sfT_i^c\) be the complement of \(\sfT_i\) in \(\sfT\). If \(\sfv\) is a leaf of \(\sfT\), then \(n=1\) and \(\sfT_1^+=\sfT\).
\item Index the twigs of \(\sfT\) as \(\{\sft_a\mid a\in I\}\), taking \(\sft_i=[\sfv,\sfv_i]\) to be the twig joining \(\sfv\) to \(\sfT_i\) for \(1\le i\le n\).
\end{itemize}

\begin{lemma}\label{lem:Twigs of intersection}
If \(K={\graf_{\sfT_x}}\itimes{\graf_{\sfT_y}}\) is the intersection of maximal product subcomplexes of \(\cUP_2(\graf)\), then, up to interchanging \(\sfT_x\) and \(\sfT_y\), one of the following holds:
\begin{enumerate}
\item\label{item:T_1} \(\sfT_x,\sfT_y\subseteq\sfT_i\) for some \(i\).
\item\label{item:T_2} \(\sfT_x\subseteq\sfT_i\) and \(\sfT_y\subseteq\sfT_j\) for some \(i\ne j\).
\item\label{item:T_3} \(\sfT_x\subseteq\sfT_i\) and \(\sfT_i^c\subseteq\sfT_y\) for some \(i\).
\end{enumerate}
\end{lemma}
\begin{proof}
Let \(\sfP\) be the path substem associated to \(K\) by \Cref{Lem:RIconnected}, and let \(\sfv'\) be the vertex of \(\sfP\) nearest to \(\sfv\). If \(\sfv'\) is an endpoint of \(\sfP\), then the two factors lie as in \eqref{item:T_3}. If \(\sfv'\) is an interior vertex of \(\sfP\), then the two endpoints of \(\sfP\) lie in different \(\hat{\sfv}\)-components when \(\sfv'=\sfv\), giving \eqref{item:T_2}, and in the same \(\hat{\sfv}\)-component otherwise, giving \eqref{item:T_1}.
\end{proof}

Let \(\Phi:|\cI(\cUP_2(\graf))|\to|\cI(\cUP_2(\graf'))|\) be the simplicial isomorphism of \Cref{Lem:IsometricRI} matching vertices corresponding to the same twig. We will construct relative quasi-isometries between the lifts of corresponding maximal products and glue them along their intersections to obtain a quasi-isometry \(\bar{\cUP_2(\graf)}\to\bar{\cUP_2(\graf')}\) and an isomorphism of the upstairs intersection complexes covering \(\Phi\).

\begin{proposition}\label{prop:coherent}
For each \(1\le i\le n\), there is a relative \(L_i\)-quasi-isometry \(\varphi_i:\bar\graf\to\bar{\graf'}\) with the following property. If a substem \(\sfT'\subseteq\sfT\) contains \(\sfT_i^c\) or is contained in some \(\sfT_j\), then \(\varphi_i\) matches the copies of \(\bar{\graf_{\sfT'}}\) bijectively with those of \(\bar{\graf'_{\sfT'}}\). With the copies identified as in the proof below, the restriction to each copy is the same relative \(L_i\)-quasi-isometry \(\varphi_{i,\sfT'}:\bar{\graf_{\sfT'}}\to\bar{\graf'_{\sfT'}}\).
\end{proposition}
\begin{proof}
It suffices to construct \(\varphi_1\). After suppressing the centers of the connecting \(2\)-stars, we have
\[
\graf\cong(\graf_{\sfT_1^c},\sfv)*(\graf_{\sfT_1},\sfv_1)
\qquad\text{and}\qquad
\graf'\cong(\graf'_{\sfT_1^c},\sfv)*(\graf_{\sfT_1},\sfv_1).
\]
Only the first factor changes when we pick the grape.

\begin{claim}\label{Claim:InductiononN}
There is a relative \(L_1\)-quasi-isometry \(\varphi_1^c:\bar{\graf_{\sfT_1^c}}\to\bar{\graf'_{\sfT_1^c}}\) that maps the fiber over \(\sfv\) bijectively to the corresponding fiber. For each \(2\le k\le n\), it bijectively matches the lifts of \(\graf_{\sfT_k}=\graf'_{\sfT_k}\) and covers the identity on each copy.
\end{claim}

Assuming the claim, we construct \(\varphi_1\) by patching together copies of \(\varphi_1^c\) and isometries covering the identity on \(\graf_{\sfT_1}=\graf'_{\sfT_1}\). To keep track of the basepoints, collapse \(\graf_{\sfT_1}\) together with the connecting twig \(\sft_1\) to \(\sfv\). The resulting retraction lifts to a map \(\bar\graf\rightarrow\bar{\graf_{\sfT_1^c}}\) which identifies each lift of \(\graf_{\sfT_1^c}\) with its universal cover. In particular, the connecting twigs meeting any one copy of \(\bar{\graf_{\sfT_1}}\) have their other endpoints identified with the same lift of \(\sfv\). Make the analogous choice in \(\bar{\graf'}\).

As in \Cref{Lemma1.1inPW}, start with a pair of copies of \(\bar{\graf_{\sfT_1^c}}\) and \(\bar{\graf'_{\sfT_1^c}}\). The bijection induced by \(\varphi_1^c\) on the fibers over \(\sfv\) matches the connecting twigs. On each adjacent copy of \(\bar{\graf_{\sfT_1}}\), use the isometry covering the identity that matches their endpoints. By the preceding observation, we can again use the same \(\varphi_1^c\) on all the next copies. Since collapsing the copies to points gives a tree, this defines \(\varphi_1\) inductively.

If \(\sfT'\subseteq\sfT_j\), then the restriction to each lift of \(\graf_{\sfT'}\) covers the identity, by construction for \(j=1\) and by \Cref{Claim:InductiononN} otherwise. If \(\sfT'=\sfT_1^c\), then the restriction is \(\varphi_1^c\) by construction. If \(\sfT_1^c\subsetneq\sfT'\), then, after suppressing the center of the connecting \(2\)-star,
\[
\graf_{\sfT'}\cong(\graf_{\sfT_1^c},\sfv)*(\graf_{\sfT'\cap\sfT_1},\sfv_1).
\]
Thus the construction restricts to the same patching on each lift of \(\graf_{\sfT'}\). Indeed, choose the deck transformation taking a point in one starting copy of \(\bar{\graf_{\sfT_1^c}}\) to the point in the other with the same image under the lifted retraction. By uniqueness of lifts, this transformation preserves the lifted retraction, and similarly for \(\bar{\graf'}\). The restrictions therefore agree under these identifications, since each intervening isometry covering the identity is determined by one endpoint. This gives \(\varphi_{1,\sfT'}\), enlarging \(L_1\) if necessary. For nested substems containing \(\sfT_1^c\), we take the lifts containing the same initial copy.

It remains to prove \Cref{Claim:InductiononN}. Since the grape at \(\sfv\) is pickable, \(\loops(\sfv)\ge\max\{1,4-n\}\).

\noindent\emph{Case \(n=1\).} Both \(\graf_{\sfT_1^c}\) and \(\graf'_{\sfT_1^c}\) are bouquets of at least two cycles, so \Cref{Lem:MarkedTreeMatching} gives the required \(\varphi_1^c\); see also \cite{P95}.

\noindent\emph{Case \(n=2\).} After suppressing the centers of the connecting \(2\)-stars, we have
\[\graf_{\sfT_1^c}\cong(\graf_{\sfT_2},\sfv_2)*(\graf_\sfv,\sfv)\qquad\text{and}\qquad \graf'_{\sfT_1^c}\cong(\graf_{\sfT_2},\sfv_2)*(\graf'_\sfv,\sfv),\]
where the bouquets at \(\sfv\) have \(\loops(\sfv)\ge2\) and \(\loops(\sfv)-1\ge1\) cycles, respectively. By the proof of \Cref{Lem:PWLem1}, the universal covers of both graphs, marked over \(\sfv_2\), are relatively quasi-isometric to the universal cover of \((\graf_{\sfT_2},\sfv_2)*(\graf_{\sfT_2},\sfv_2)\) marked over the two basepoints. On each lift of \(\graf_{\sfT_2}\) the maps cover the identity.

\noindent\emph{Case \(n\ge3\).} We obtain \(\graf_{\sfT_1^c}\) and \(\graf'_{\sfT_1^c}\) from
\[
*\{(\graf_{\sfT_j},\sfv_j)\mid 2\le j\le n\}
\]
by attaching \(\loops(\sfv)\) and \(\loops(\sfv)-1\) cycles, respectively, at the center of the connecting star. By the proof of \Cref{Lem:PWLem5}, the universal covers of both graphs admit relative quasi-isometries to the universal cover of this free product, marked over \(\sfv_2,\ldots,\sfv_n\), covering the identity on each lift of \(\graf_{\sfT_j}\). If \(\loops(\sfv)=1\), then we take the identity for the second graph.

In either case with \(n\ge2\), we choose a quasi-inverse of the second map that agrees with the inverse isometries on the matched lifts. Composing the first map with this quasi-inverse gives a relative quasi-isometry
\[
\bar{(\graf_{\sfT_1^c},\{\sfv_2,\ldots,\sfv_n\})}\longrightarrow\bar{(\graf'_{\sfT_1^c},\{\sfv_2,\ldots,\sfv_n\})}
\]
that matches the lifts of each \(\graf_{\sfT_j}\), \(2\le j\le n\), and covers the identity on each of them. In both covers, the lifts of \(\sft_2=[\sfv,\sfv_2]\) identify the fibers over \(\sfv\) and \(\sfv_2\). Using these identifications, redefine this map on the fiber over \(\sfv\) by its bijection on the fiber over \(\sfv_2\). This bounded change preserves the prescribed restrictions. Since the matched lifts of the \(\graf_{\sfT_j}\), \(2\le j\le n\), account for all marked vertices except those over \(\sfv\), the resulting map is bijective on the full marked sets. Its restriction to these sets is bilipschitz by uniform discreteness, giving \(\varphi_1^c\) after increasing \(L_1\) if necessary.
\end{proof}

We use the identifications of \Cref{prop:coherent} throughout, so that the maps agree under restriction to nested substems as in the proposition. We may move the image of each vertex to a nearest vertex, resolving ties at edge midpoints by choosing the terminal vertex with respect to a fixed orientation of the corresponding edge downstairs. The nearest-vertex map on \(\bar{\graf'}\) commutes with deck transformations and fixes every vertex, so this modification respects the chosen identifications and preserves the prescribed maps on marked vertices and on lifts of the \(\graf_{\sfT_j}\). Extending over edges by geodesics preserves these restrictions since lifts of sub-bunches are subtrees.

For each twig \(\sft_a\), the universal covers of the corresponding labels are
\[
\bar{\mathbf M}_a=\bar{\graf_{\sft_a,1}}\times\bar{\graf_{\sft_a,2}}
\qquad\text{and}\qquad
\bar{\mathbf M}'_a=\bar{\graf'_{\sft_a,1}}\times\bar{\graf'_{\sft_a,2}}.
\]
By \Cref{prop:coherent,Lem:RelQIProduct}, we obtain a family of relative \(L\)-quasi-isometries
\begin{equation}\label{setofQI}
\{\phi_a:(\bar{\mathbf{M}}_a,\mathcal{W}(\bar{\mathbf{M}}_a))\to(\bar{\mathbf{M}}'_{a},\mathcal{W}(\bar{\mathbf{M}}'_a))\mid a\in I\}
\end{equation}
where \(L=\max_i L_i\). If \(\sft_a\subseteq\sfT_i^+\), then the two factors of \(\phi_a\) are the restrictions of \(\varphi_i\) to the lifted graph factors of \(\bar{\mathbf M}_a\).

To choose the product structures in \(\bar{\cUP_2(\graf)}\) simultaneously, lift the map \(\bar{\cUP_2(\graf)}\to\cUD_2(\graf)\) to the double cover obtained by ordering the two points, and then lift the two coordinate maps to \(\bar\graf\). Each maximal product is thereby identified with a product of two subtrees of \(\bar\graf\). For a twig in \(\sfT_i^+\), use on these subtrees the restrictions of \(\varphi_i\) described above. In \(\bar{\cUP_2(\graf')}\) we take elevations of the corresponding product inclusions.

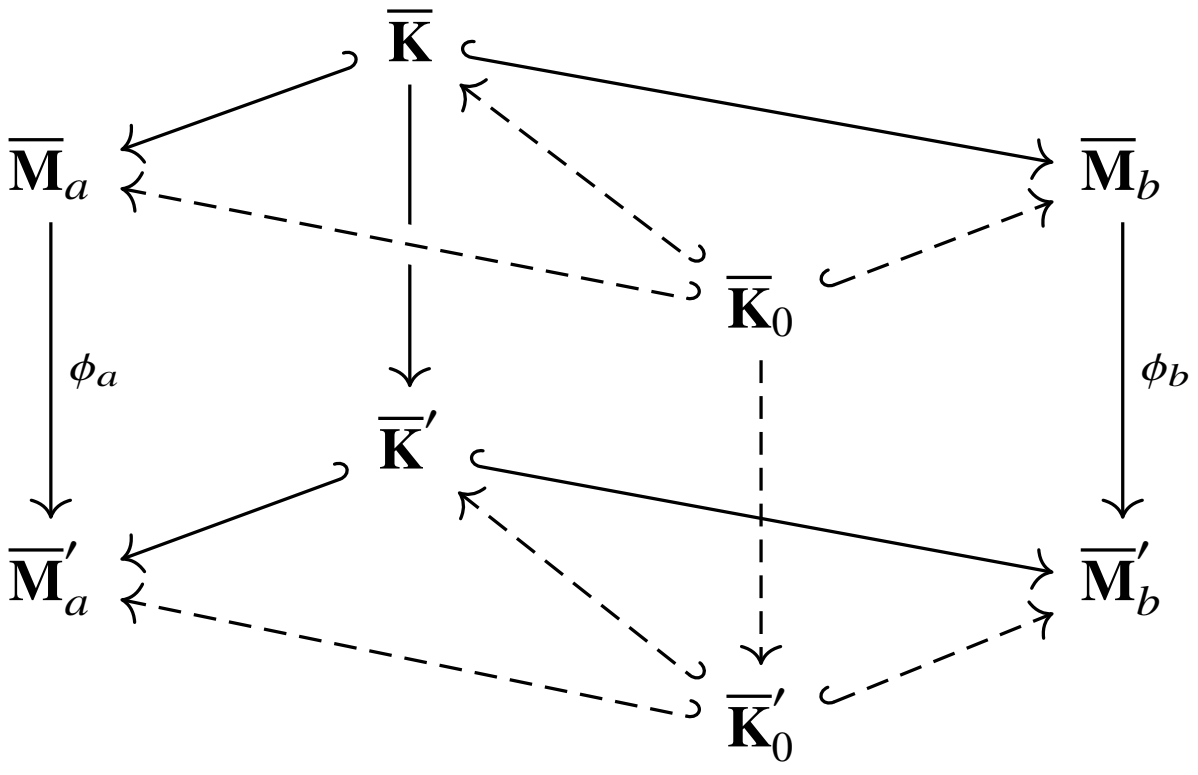
\begin{figure}[ht]
\[
\begin{tikzcd}[column sep=4em, row sep=0.5em]
& \bar{\mathbf{K}}\arrow[hookrightarrow,rrd," "]\arrow[ddd," "]\arrow[dashed,hookleftarrow,rdd," "] && \\
\bar{\mathbf{M}}_a\arrow[ddd,"\phi_{a}"]\arrow[hookleftarrow,ru," "]\arrow[dashed,hookleftarrow,crossing over,rrd," "] &&& \bar{\mathbf{M}}_b\arrow[ddd,"\phi_{b}"]\\
&  &\bar{\mathbf{K}}_0\arrow[dashed,hookrightarrow,ru," "]\arrow[dashed,ddd," "] & \\
& \bar{\mathbf{K}}'\arrow[hookrightarrow,rrd," "]\arrow[dashed,hookleftarrow,rdd," "] && \\
\bar{\mathbf{M}}'_a\arrow[hookleftarrow,ru," "]\arrow[dashed,hookleftarrow,rrd," "]&&& \bar{\mathbf{M}}'_b\\
&  &\bar{\mathbf{K}}'_0\arrow[dashed,hookrightarrow,ru," "] &
\end{tikzcd}
\]
\caption{Compatibility of the product maps with further intersections of maximal product subcomplexes.}
\label{Figure:UniversalPropertyOfIntersection}
\end{figure}

For distinct vertices \(\barbfv,\barbfu\) of \(\cI(\bar{\cUP_2(\graf)})\), let \(\bar M_{\barbfv}\) and \(\bar M_{\barbfu}\) be the corresponding maximal product subcomplexes with standard product structures \(\bar\iota_{\barbfv}:\bar{\mathbf M}_a\to\bar{\cUP_2(\graf)}\) and \(\bar\iota_{\barbfu}:\bar{\mathbf M}_b\to\bar{\cUP_2(\graf)}\), and suppose that their intersection \(\bar K\) is nonempty. By \Cref{lem:Intofmaximal}, it has domain \(\bar{\mathbf K}=\bar{\graf_{\sfT_x}}\times\bar{\graf_{\sfT_y}}\). We group the three cases of \Cref{lem:Twigs of intersection} according to whether the two twigs lie in the same extended component:
\begin{itemize}
\item If \(\sft_a\) and \(\sft_b\) both lie in \(\sfT_i^+\), then \eqref{item:T_1} or \eqref{item:T_3} applies, and the two product maps restrict on \(\bar K\) to the same pair of maps from \(\varphi_i\).
\item If the twigs lie in different extended components, then \eqref{item:T_2} applies. On each factor of \(\bar K\), both maps cover the identity.
\end{itemize}
In either case, the two maps on \(\bar K\) agree after projection to \(\cUP_2(\graf')\). With the corresponding elevations of the factor inclusions, the solid arrows in \Cref{Figure:UniversalPropertyOfIntersection} commute, with \(\bar{\mathbf K}'=\bar{\graf'_{\sfT_x}}\times\bar{\graf'_{\sfT_y}}\) and the diagonal arrows given by the relative isometric embeddings of the factors. If we intersect \(\bar K\) with further maximal products and obtain a nonempty intersection with domain \(\bar{\mathbf K}_0=\bar{\graf_{\sfT_p}}\times\bar{\graf_{\sfT_q}}\), then the inclusions into \(\bar{\mathbf K}\), \(\bar{\mathbf M}_a\) and \(\bar{\mathbf M}_b\) come from inclusions of substems. The compatibility on nested substems in \Cref{prop:coherent} gives the dashed arrows in the same diagram.

\begin{figure}[ht]
\[
\begin{tikzcd}[column sep=4pc, row sep=2pc]
\bar{M}_{\barbfv} (\subset \bar{\cUP_2(\graf)})\arrow[r,"\phi_{\barbfv}"] & \bar{M}'_{\barbfv'} (\subset \bar{\cUP_2(\graf')})\\ \bar{\mathbf{M}}_{a} \arrow[u,"\bar\iota_{\barbfv} "] \arrow[r,"\phi_{a}"] & \bar{\mathbf{M}}'_{a}\arrow[u,"\bar\iota'_{\barbfv'} "]
\end{tikzcd}
\]
\caption{The map on a pair of maximal products obtained from the map \(\phi_a\) in \eqref{setofQI}.}
\label{Figure:mapbetweenMPS}
\end{figure}
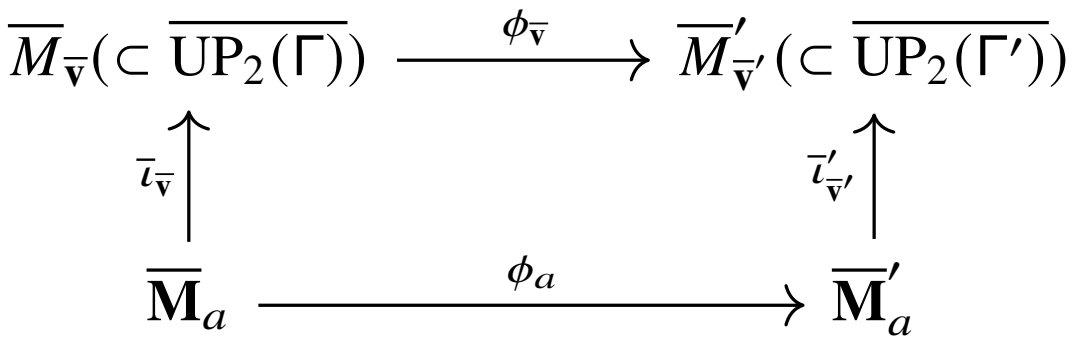

For a vertex \(x\) in an intersection complex, let \(\mathcal N_k(x)\) be the full subcomplex on the vertices at edge distance at most \(k\) from \(x\). Let \(\rho\) and \(\rho'\) denote the canonical quotient maps for \(\cUP_2(\graf)\) and \(\cUP_2(\graf')\), respectively. Choose vertices \(\barbfv\) and \(\barbfv'\) upstairs with \(\Phi(\rho(\barbfv))=\rho'(\barbfv')\), and let \(\sft_a\) be their common twig downstairs. In \Cref{Figure:mapbetweenMPS}, the product structure of \(\bar M_{\barbfv}\) and the map \(\phi_a\) are fixed; choosing an elevation of the target product inclusion with image \(\bar M'_{\barbfv'}\) gives the relative \(L\)-quasi-isometry \(\phi_{\barbfv}:\bar M_{\barbfv}\to\bar M'_{\barbfv'}\).

\begin{lemma}\label{ReducingLoops}
Let \(\barbfv\), \(\barbfv'\) and \(\phi_{\barbfv}\) be given as above.
If \(\barbfu\) is a neighbor of \(\barbfv\), then there is a unique choice of a neighbor \(\barbfu'\) of \(\barbfv'\) and a relative \(L\)-quasi-isometry \(\phi_{\barbfu}:\bar M_{\barbfu}\to\bar M'_{\barbfu'}\) as in \Cref{Figure:mapbetweenMPS} such that
\[
\rho'(\barbfu')=\Phi(\rho(\barbfu))
\qquad\text{and}\qquad
\phi_{\barbfu}=\phi_{\barbfv}\quad\text{on }\bar M_{\barbfu}\cap\bar M_{\barbfv}.
\]

Moreover, if \(\barbfu_0,\ldots,\barbfu_k\) span a simplex in \(\mathcal N_1(\barbfv)\), then the maps \(\phi_{\barbfu_j}\) restrict to the same relative \(L\)-quasi-isometry \(\bigcap_{j=0}^k\bar M_{\barbfu_j}\rightarrow \bigcap_{j=0}^k\bar M'_{\barbfu'_j}\).
\end{lemma}
\begin{proof}
Let \(\bar\iota_{\barbfu}:\bar{\mathbf{M}}_{b}\to\bar{\cUP_2(\graf)}\) be the chosen standard product structure of \(\bar{M}_{\barbfu}\).
By \Cref{lem:Intofmaximal}, \(\bar{M}_{\barbfv}\cap\bar{M}_{\barbfu}\) is a standard product subcomplex \(\bar K\) with domain \(\bar{\mathbf{K}}=\bar{\graf_{\sfT_x}}\times\bar{\graf_{\sfT_y}}\). 
The solid arrows in \Cref{Figure:GluingAlongSharedDomain} are those of \Cref{Figure:UniversalPropertyOfIntersection,Figure:mapbetweenMPS}. Choose a point of \(\mathcal W(\bar{\mathbf K})\). By \Cref{Figure:UniversalPropertyOfIntersection}, the two ways of mapping \(\bar{\mathbf K}\) to \(\cUP_2(\graf')\), through \(\bar{\mathbf M}'_a\) and through \(\bar{\mathbf M}'_b\), agree. Hence there is a unique elevation \(\bar\iota':\bar{\mathbf M}'_b\to\bar{\cUP_2(\graf')}\) of the product inclusion for which the two maps agree at the chosen point upstairs. Since \(\bar{\mathbf K}\) is connected, uniqueness of lifts gives agreement on all of \(\bar{\mathbf K}\). Let \(\barbfu'\) be the vertex corresponding to \(\bar\iota'(\bar{\mathbf M}'_b)\). The dashed arrows in \Cref{Figure:GluingAlongSharedDomain} are the resulting elevation and the induced map on the union.
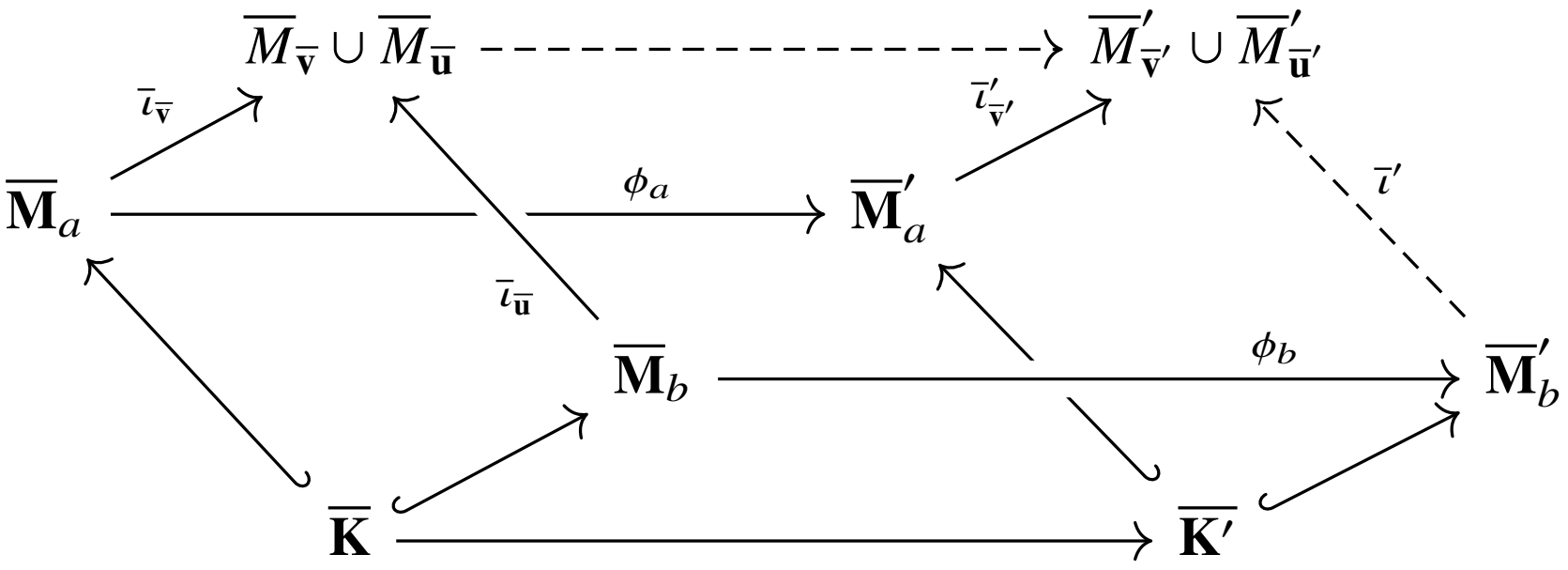
\begin{figure}[ht]
\[\begin{tikzcd}[column sep=2em, row sep=1em]
& \bar M_{\barbfv}\cup\bar M_{\barbfu}\arrow[dashed,rrr] &&& \bar M'_{\barbfv'}\cup\bar M'_{\barbfu'} & \\
\bar{\mathbf{M}}_a\arrow[hookleftarrow,rdd," "']\arrow[ru,"\bar\iota_{\barbfv} "]\arrow[rrr,"\phi_{a}" near end] &&& \bar{\mathbf{M}}'_a\arrow[hookleftarrow,rdd," "]\arrow[ru,"\bar\iota'_{\barbfv'} "]&&\\
&& \bar{\mathbf{M}}_b\arrow[luu,crossing over,"\bar\iota_{\barbfu}" near start]\arrow[ rrr,crossing over,"\phi_b" near end] &&& \bar{\mathbf{M}}'_b\arrow[dashed,luu,"\bar\iota' "']\\
& \bar{\mathbf{K}}\arrow[hookrightarrow,ru," "]\arrow[rrr,"  "] &&& \bar{\mathbf{K}'}\arrow[hookrightarrow,ru," "] &
\end{tikzcd}\]
\caption{Extending a product map across a common intersection.}
\label{Figure:GluingAlongSharedDomain}
\end{figure}

Thus the two target products meet, and \(\rho'(\barbfu')=\Phi(\rho(\barbfu))\) by construction. Hence \(\barbfu'\) is the required neighbor and \(\phi_{\barbfu}\) is uniquely determined by the agreement at the chosen point.
  
If neighbors \(\barbfu_0,\ldots,\barbfu_k\) of \(\barbfv\) form a simplex, then flagness implies that they span a simplex together with \(\barbfv\). Their common intersection with \(\bar M_{\barbfv}\) therefore contains a marked point. The restrictions to \(\bigcap_j\bar M_{\barbfu_j}\) agree after projection by \Cref{Figure:UniversalPropertyOfIntersection} and have the same image at this point; hence the corresponding lifts agree on the whole intersection. By \Cref{prop:coherent,Lem:RelQIProduct}, the common restriction is a relative \(L\)-quasi-isometry, since its two factors are precisely the restrictions to the matched lifts of the corresponding sub-bunches.
\end{proof}

Fix a neighbor of \(\rho(\barbfv)\) downstairs. By \Cref{lem:Intofmaximal}, the neighbors of \(\barbfv\) over it correspond bijectively to the components of the preimage in \(\bar M_{\barbfv}\) of the downstairs intersection. By \Cref{prop:coherent}, the factor maps induce a bijection between the two families of components and restrict to bijections between the marked sets of corresponding components. Thus the correspondence on all neighbors is bijective and reflects simplices in the link: if the target components meet, then a common marked point has a unique marked preimage, which belongs to all the corresponding source components. Together with \Cref{ReducingLoops}, this gives an isomorphism of links.

\begin{proof}[Proof of \Cref{theorem:loop reducing}]
Fix the initial pair of products and the map \(\phi_{\barbfv}\) between them. Along an edge path \(\gamma=(\barbfv=\bar\bfv_0,\ldots,\bar\bfv_m)\), successive applications of \Cref{ReducingLoops} give a relative quasi-isometry \(\phi_\gamma:\bar M_{\barbfv_m}\to\bar M'_{\barbfv'_m}\). Since the source intersection complex is simply connected by \Cref{theorem:structureofI}, any two edge paths with the same endpoints are related by the following moves and their inverses:
\begin{enumerate}
\item cancel a backtrack, \((\ldots,\bar\bfv_i,\bar\bfv_{i+1},\bar\bfv_i,\ldots)\longleftrightarrow(\ldots,\bar\bfv_i,\ldots)\);
\item replace two sides of a triangle by the third, \((\ldots,\bar\bfv_i,\bar\bfv_{i+1},\bar\bfv_{i+2},\ldots)\longleftrightarrow(\ldots,\bar\bfv_i,\bar\bfv_{i+2},\ldots)\).
\end{enumerate}
Neither move changes the map on the last product. For a backtrack this follows from uniqueness in \Cref{ReducingLoops}. For a triangle, the maps obtained by extending directly from the first vertex to the other two agree on their overlap by \Cref{ReducingLoops}. By uniqueness in the same lemma, extending along the two successive edges therefore gives the same map as extending along the third edge.

Thus both the terminal vertex \(\barbfv'_m\) and the map \(\phi_\gamma\) depend only on \(\barbfv_m\). The assignment \(\bar\Phi(\barbfv_m)=\barbfv'_m\) defines a simplicial map that induces an isomorphism on every link and is therefore a covering. Since the source is connected and the target simply connected by \Cref{theorem:structureofI}, it is an isomorphism, with \(\rho'\circ\bar\Phi=\Phi\circ\rho\). The product maps agree on intersections, so their restrictions along face chains satisfy \Cref{Def:Morphism}. Since the maximal products cover the two spaces, the maps glue to a map \(\phi:\bar{\cUP_2(\graf)}\to\bar{\cUP_2(\graf')}\).

The inverse bijections on marked sets agree on overlaps because each product map matches the marked sets of the intersections bijectively. To extend them, first move each non-stem vertex in either coordinate to the adjacent stem vertex along the lifted grape edge. These bounded moves respect all substems, so the extensions give compatible quasi-inverses of the product maps. The local constants are uniform by the finiteness of \eqref{setofQI} up to isometries. Applying \Cref{Lem:RelQI} once to the entire cover shows that \(\phi\) is a relative quasi-isometry.
The desired quasi-isometry of the braid groups now follows from \Cref{Thm:QIbetweenGBGs}.
\end{proof}

\subsection{Pruning redundant substems}\label{Subsection:Quasi-folding}
The last operation applies when at least three of the extended components at a stem vertex contain a twig and are mutually isomorphic as rooted graphs. We show that pruning all but two of the corresponding substems preserves the quasi-isometry type of the \(2\)-braid group.

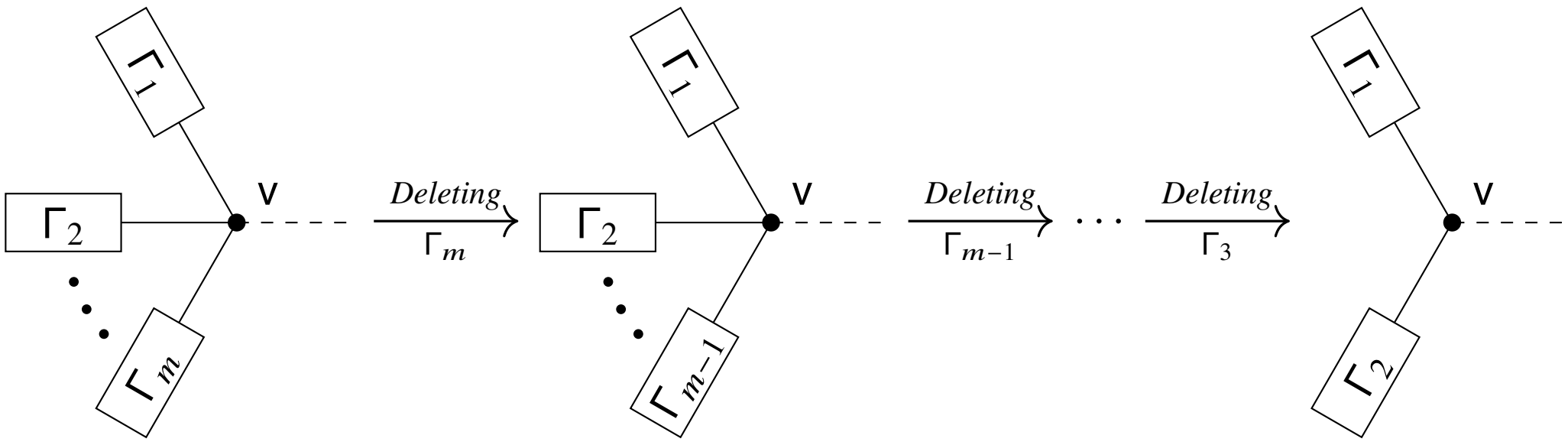
\begin{figure}[ht]
\[
\begin{tikzcd}[ampersand replacement=\&, row sep=2pc, column sep=3pc]
\begin{tikzpicture}[baseline=-.5ex]
\draw[fill] (0,0) circle (2pt) node[above right] {\(\sfv\)};
\draw[dashed] (0,0) -- (1,0);
\begin{scope}[rotate=120]
\draw (0,0) -- (1,0);
\draw (1,-0.25) rectangle node[rotate={-60},above=-2ex] {\(\graf_1\)} (2,0.25);
\end{scope}
\begin{scope}[rotate=180]
\draw (0,0) -- (1,0);
\draw (1,-0.25) rectangle node[rotate={0},above=-2ex] {\(\graf_2\)} (2,0.25);
\end{scope}
\begin{scope}[rotate=240]
\draw (0,0) -- (1,0);
\draw (1,-0.25) rectangle node[rotate={60},above=-2ex] {\(\graf_m\)} (2,0.25);
\end{scope}
\foreach \i in {1,2,3} {
\draw[fill] ({\i*10+190}:1.5) circle (1pt);
}
\end{tikzpicture}
\arrow[r,"\textit{Deleting}","\graf_m"'] 
\&
\begin{tikzpicture}[baseline=-.5ex]
\draw[fill] (0,0) circle (2pt) node[above right] {\(\sfv\)};
\draw[dashed] (0,0) -- (1,0);
\begin{scope}[rotate=120]
\draw (0,0) -- (1,0);
\draw (1,-0.25) rectangle node[rotate={-60},above=-2ex] {\(\graf_1\)} (2,0.25);
\end{scope}
\begin{scope}[rotate=180]
\draw (0,0) -- (1,0);
\draw (1,-0.25) rectangle node[rotate={0},above=-2ex] {\(\graf_2\)} (2,0.25);
\end{scope}
\begin{scope}[rotate=240]
\draw (0,0) -- (1,0);
\draw (1,-0.25) rectangle node[rotate={60},above=-2ex] {\(\graf_{m-1}\)} (2,0.25);
\end{scope}
\foreach \i in {1,2,3} {
\draw[fill] ({\i*10+190}:1.5) circle (1pt);
}
\end{tikzpicture}
\arrow[r,"\textit{Deleting}","\graf_{m-1}"'] 
\&
\cdots
\arrow[r,"\textit{Deleting}","\graf_3"'] 
\&
\begin{tikzpicture}[baseline=-.5ex]
\draw[fill] (0,0) circle (2pt) node[above right] {\(\sfv\)};
\draw[dashed] (0,0) -- (1,0);
\foreach \i in {1,2} {
\begin{scope}[rotate={\i*120}]
\draw (0,0) -- (1,0);
\draw (1,-0.25) rectangle node[rotate={\i*120-180},above=-2ex] {\(\graf_{\i}\)} (2,0.25);
\end{scope}
}
\end{tikzpicture}
\end{tikzcd}
\]
\caption{Pruning redundant substems at \(\sfv\). The grapes at \(\sfv\) are retained.}
\label{figure:quasi-folding_2}
\end{figure}

\begin{definition}[Pruning redundant substems]\label{Def:Quasi-foldingonSuperrich}
Let \(\graf=(\sfT,\loops)\in\grapegraph_{\rich}\), and let \(\sfv\) be a vertex of \(\sfT\). Write \(\mathcal B^+(\graf,\sfv)\) for the subset of \(\mathcal C^+(\graf,\sfv)\) consisting of the extended \(\hat{\sfv}\)-components that contain a twig. Two such components are \emph{equivalent} if they are isomorphic by a map fixing \(\sfv\). In fact, any isomorphism between them fixes \(\sfv\): it preserves the \(3\)-cycles and hence the stem, and \(\sfv\) is the only stem vertex that carries no grape in either extended component.

If \(\{\graf^+_1,\dots,\graf^+_m\}\) is an equivalence class in \(\mathcal B^+(\graf,\sfv)\) with \(m\ge3\), then we call each \(\graf_i^+\cap\sfT\) a \emph{redundant substem} at \(\sfv\) and the union \(\bigcup_{i=1}^m\graf_i^+\) a \emph{scope} of pruning. The operation of \emph{pruning a redundant substem} consists of choosing one such substem and deleting the corresponding \(\hat{\sfv}\)-component \(\graf_i\) from \(\graf\) while retaining \(\sfv\) and all the grapes at \(\sfv\). The resulting graph is the complement \(\graf_i^c\) in \(\graf\). To \emph{prune redundant substems} in a given scope, we repeat this operation until two members of the class remain; see \Cref{figure:quasi-folding_2}.
\end{definition}

After each pruning, the resulting bunch of grapes is still rich: every remaining stem vertex retains its grapes, and at least two members of the class remain.

It suffices to compare the groups before and after a single pruning.

\begin{theorem}\label{theorem:quasi folding}
If \(\grafl\) is obtained from \(\graf\in\grapegraph_{\rich}\) by pruning a redundant substem, then \(\bbB_2(\graf)\) is quasi-isometric to \(\bbB_2(\grafl)\).
\end{theorem}

For the rest of this subsection, write \(\mathcal B^+(\graf,\sfv)=\{\graf_1^+,\ldots,\graf_n^+\}\) and suppose that \(\grafl\) is obtained by pruning the substem \(\graf_n^+\cap\sfT\). For \(1\le i\le n\), let \(\graf_i\) be the \(\hat{\sfv}\)-component in \(\graf_i^+\), and let \(\sfv_i\) be the vertex of \(\graf_i\) adjacent to \(\sfv\). Under the inclusion \(\iota:\grafl\hookrightarrow\graf\), denote the preimages of \(\sfv\), \(\sfv_j\), \(\graf_j\), and \(\graf_j^+\) by \(\sfw\), \(\sfw_j\), \(\grafl_j\), and \(\grafl_j^+\), respectively, for \(1\le j<n\).

We use the decomposition at \(\sfv\) from \Cref{Section:GOGdecomposition}. Here the indices in \(I'\) are precisely \(1,\ldots,n\): each \(\graf_i\) contains a grape, and the remaining components come from the grapes at \(\sfv\). Thus
\[
\cUP_2(\graf;\sfv)=\bigcup_{i=1}^n\graf_i\itimes\graf_i^c,\qquad \cUD_2(\graf;\sfv)=\cUP_2(\graf;\sfv)\cup\bigcup_{i=1}^n \cUD_2(\graf_i^+).
\]
The spaces \(\cUD_2(\graf_i^+)\) are pairwise disjoint, and each meets \(\cUP_2(\graf;\sfv)\) along \(\graf_i\itimes\{\sfv\}\). The same description holds for \((\grafl,\sfw)\).

By \Cref{Rmk:GOGIntersectionComplex}, the underlying graph of \(\mathcal G(\bbB_2(\graf;\sfv))\) is obtained from \(\lvert\cI(\cUP_2(\graf;\sfv))\rvert\) by attaching an edge at each vertex. At the vertex for \(\graf_i\itimes\graf_i^c\), the new vertex space is \(\cUD_2(\graf_i^+)\) and the edge space is \(\graf_i\itimes\{\sfv\}\). The Bass--Serre tree therefore consists of copies of \(\cI(\bar{\cUP_2(\graf;\sfv)})\) joined through vertices corresponding to lifts of the \(\cUD_2(\graf_i^+)\). The map \(\mathfrak g_{\mathcal T}\) of \eqref{Eq:SetmapforT} assigns to each vertex or open edge the corresponding lifted space. We first compare \(\bar{\cUP_2(\graf;\sfv)}\) with \(\bar{\cUP_2(\grafl;\sfw)}\), keeping track of their attaching spaces, and then extend the comparison across the Bass--Serre trees.

For each equivalence class in \(\mathcal B^+(\graf,\sfv)\), fix a representative and identify all members of the class, including those retained in \(\grafl\), with it. Set
\[
R=\{(i,j)\mid (\graf_i^+,\sfv)\cong(\grafl_j^+,\sfw)\}.
\]
For each \((i,j)\in R\), let \(\theta^+_{i,j}:(\graf_i^+,\sfv)\to(\grafl_j^+,\sfw)\) be the resulting isometry and let \(\theta_{i,j}:(\graf_i,\sfv_i)\to(\grafl_j,\sfw_j)\) be its restriction. Let \(\bar Q_R\) be the collection of all elevations of the maps \(\theta_{i,j}\) for \((i,j)\in R\). Passing through the same representative makes these identifications compatible under composition.

Fix \((i,j)\in R\). Since at least two members of the class of \(\graf_n^+\) remain after pruning, each \(\graf_{i'}^+\) with \(i'\ne i\) is isomorphic to some \(\grafl_{j'}^+\) with \(j'\ne j\), and conversely.
With \(\mathcal W\) as in \eqref{Eq:MarkedStemVertices}, we first construct a relative quasi-isometry
\[\bar{(\graf^c_i,\mathcal W(\graf^c_i)\setminus\{\sfv\})}\longrightarrow\bar{(\grafl^c_j,\mathcal W(\grafl^c_j)\setminus\{\sfw\})}\]
that matches the lifts of \(\graf_{i'}\), \(i'\ne i\), bijectively with those of \(\grafl_{j'}\), \(j'\ne j\), and restricts on each to an isometry in \(\bar Q_R\).
\begin{itemize}
\item If \(n\ge4\), then \(\graf_i^c\) and \(\grafl_j^c\) are free products of \(n-1\) and \(n-2\) based graphs, respectively, with grapes attached at the centers of the connecting stars. Apply \Cref{Lemma:PWConclusion} with elevations of the chosen isometries.
\item If \(n=3\), then \(\graf_1^+,\graf_2^+,\graf_3^+\) are equivalent. By \Cref{Lem:PWLem5}, we may first remove the grapes at \(\sfv\) from \(\graf_i^c\), leaving the free product of two copies of the same based graph. Since \(\grafl_j^c\) consists of one such copy joined by a twig to a bouquet of \(\loops(\sfv)\ge1\) grapes at \(\sfw\), we can apply \Cref{Lem:PWLem1} up to subdivision.
\end{itemize}
In both cases, the prescribed isometries on the matched lifts preserve the stem vertices and hence give a bijection between the marked sets in the preceding display. It remains to match the fibers over \(\sfv\) and \(\sfw\). Each complement contains a grape at the base vertex and at least one other grape, so both fundamental groups are nonabelian free. By \Cref{Lem:MarkedTreeMatching}, a bounded change on the fiber over \(\sfv\) gives a relative quasi-isometry
\[
\varphi_{i,j}:\bar{\graf_i^c}\longrightarrow\bar{\grafl_j^c}
\]
matching these fibers bijectively without changing the prescribed isometries. As in \Cref{Subsection:PickingGrapes}, we choose the maps and their quasi-inverses to send vertices to vertices and require the latter to agree with the exact inverses on the matched lifts and fibers. Since \(R\) is finite, the constants are uniform; let \(L\) bound the bilipschitz constants on the marked sets. These bounds are unchanged by deck transformations and elevations of isometries permuting equivalent extended components.

\begin{lemma}\label{Lem:Generalization1}
There exists a relative quasi-isometry \(\phi_{\sfv}:\bar{\cUP_2(\graf;\sfv)}\to\bar{\cUP_2(\grafl;\sfw)}\) with the following properties:
\begin{enumerate}
\item it induces a bijection between the maximal product subcomplexes, matching each lift of \(\graf_i\itimes\graf^c_i\) with a lift of \(\grafl_j\itimes\grafl^c_j\) with \((i,j)\in R\);
\item its restriction to the nonempty intersection of two distinct maximal product subcomplexes is an isometry;
\item it gives a bijection between the families of lifts of the attaching spaces \(\graf_i\itimes\{\sfv\}\) and \(\grafl_j\itimes\{\sfw\}\); on each matched pair its restriction belongs to \(\bar Q_R\) under the identifications with the first factors.
\end{enumerate}
\end{lemma}
\begin{proof}
Choose intersecting maximal products \(\bar M,\bar M'\subset\bar{\cUP_2(\graf;\sfv)}\), and write \(\bar K=\bar M\cap\bar M'\). In their standard product structures, order the factors so that \(\bar M\) has domain \(\bar{\graf_i}\times\bar{\graf_i^c}\) and \(\bar M'\) has domain \(\bar{\graf_{i'}^c}\times\bar{\graf_{i'}}\), where \(i\ne i'\). Choosing compatible elevations of the product inclusions, we can write the two coordinate descriptions of the inclusion of \(\bar K\) as
\[
\bar\iota_{\bar M}\circ(\mathrm{id}_i\times\bar\iota_{i'})
=\bar\iota_{\bar M'}\circ(\bar\iota_i\times\mathrm{id}_{i'})
:\bar{\graf_i}\times\bar{\graf_{i'}}\longrightarrow\bar K\subset\bar{\cUP_2(\graf;\sfv)}.
\]
Here \(\bar\iota_i:\bar{\graf_i}\hookrightarrow\bar{\graf_{i'}^c}\) and \(\bar\iota_{i'}:\bar{\graf_{i'}}\hookrightarrow\bar{\graf_i^c}\) are elevations of the inclusions of \(\graf_i\) and \(\graf_{i'}\), respectively.

Choose \(j\) with \((i,j)\in R\), a lift \(\bar N\) of \(\grafl_j\itimes\grafl_j^c\), and an elevation \(\bar\theta_{i,j}\in\bar Q_R\) of \(\theta_{i,j}\). In these coordinates, \Cref{Lem:RelQIProduct} gives the relative \(L\)-quasi-isometry
\[
\phi_{\sfv,0}=\bar\theta_{i,j}\times\varphi_{i,j}:\bar M\longrightarrow\bar N.
\]
The map \(\varphi_{i,j}\) takes \(\bar\iota_{i'}(\bar{\graf_{i'}})\) to a lift of \(\grafl_{j'}\) for some \((i',j')\in R\). Denote the inclusion of this lift by \(\bar\iota'_{j'}:\bar{\grafl_{j'}}\hookrightarrow\bar{\grafl_j^c}\). This determines the adjacent maximal product \(\bar N'\) and the intersection \(\bar K'=\bar N\cap\bar N'\). Write \(\bar\iota'_j:\bar{\grafl_j}\hookrightarrow\bar{\grafl_{j'}^c}\) for the corresponding inclusion in the other factor. To define \(\phi'_{\sfv,0}:\bar M'\to\bar N'\) extending the isometry already prescribed on \(\bar K\), choose its two factor maps as follows:
\begin{itemize}
\item On \(\bar{\graf_{i'}}\), use the isometry \(\bar\theta_{i',j'}\) determined by
\[
\bar\iota'_{j'}\circ\bar\theta_{i',j'}=\varphi_{i,j}\circ\bar\iota_{i'}.
\]
\item On \(\bar{\graf_{i'}^c}\), start with \(\varphi_{i',j'}\). By permuting equivalent extended components and applying deck transformations, we can arrange that it matches the prescribed lifts of \(\graf_i\) and \(\grafl_j\). Its restriction there and the prescribed \(\bar\theta_{i,j}\) cover the same map \(\theta_{i,j}\), since the identifications pass through the fixed representative. A deck transformation stabilizing the target lift makes the two restrictions agree at one point and hence throughout that lift.
\end{itemize}
With these choices the bounds are unchanged, and the lifts and the fibers over \(\sfv\) and \(\sfw\) are still matched bijectively. The resulting product map \(\phi'_{\sfv,0}\) agrees with \(\phi_{\sfv,0}\) on all of \(\bar K\), as shown in \Cref{Figure:GluingTwoRelativeQIs}.

\begin{figure}[ht]
\[
\begin{tikzcd}[column sep=1em, row sep=1em]
& \bar M\cup\bar M' \arrow[dashed, rrr,"\phi_{\sfv,0}\cup\phi'_{\sfv,0} "] &&& \bar N\cup\bar N' & \\
\bar{\graf_i}\times\bar{\graf^c_i}\arrow[hookleftarrow,rdd," \mathrm{id}_i\times\bar\iota_{i'}"']\arrow[ru,"\bar\iota_{\bar M} "]\arrow[rrr,"\bar\theta_{i,j}\times\varphi_{i,j}" near end] &&& \bar{\grafl_j}\times\bar{\grafl^c_j}\arrow[hookleftarrow,rdd,"\mathrm{id}_j\times\bar\iota'_{j'}"',near end]\arrow[ru,"\bar\iota_{\bar N}"'] &&\\
&& \bar{\graf^c_{i'}}\times\bar{\graf_{i'}}\arrow[luu,crossing over,"\bar\iota_{\bar M'}" near start]\arrow[rrr,crossing over,"\varphi_{i',j'}\times\bar\theta_{i',j'}" near end] &&& \bar{\grafl^c_{j'}}\times\bar{\grafl_{j'}}\arrow[luu,"\bar\iota_{\bar N'}"']\\
& \bar{\graf_i}\times\bar{\graf_{i'}}\arrow[hookrightarrow,ru,"\bar\iota_i\times\mathrm{id}_{i'}"]\arrow[rrr,"\bar\theta_{i,j}\times\bar\theta_{i',j'} "] &&& \bar{\grafl_j}\times\bar{\grafl_{j'}}\arrow[hookrightarrow,ru,"\bar\iota'_j\times\mathrm{id}_{j'}"'] &
\end{tikzcd}
\]
\caption{Gluing two relative \(L\)-quasi-isometries along a common product.}
\label{Figure:GluingTwoRelativeQIs}
\end{figure}
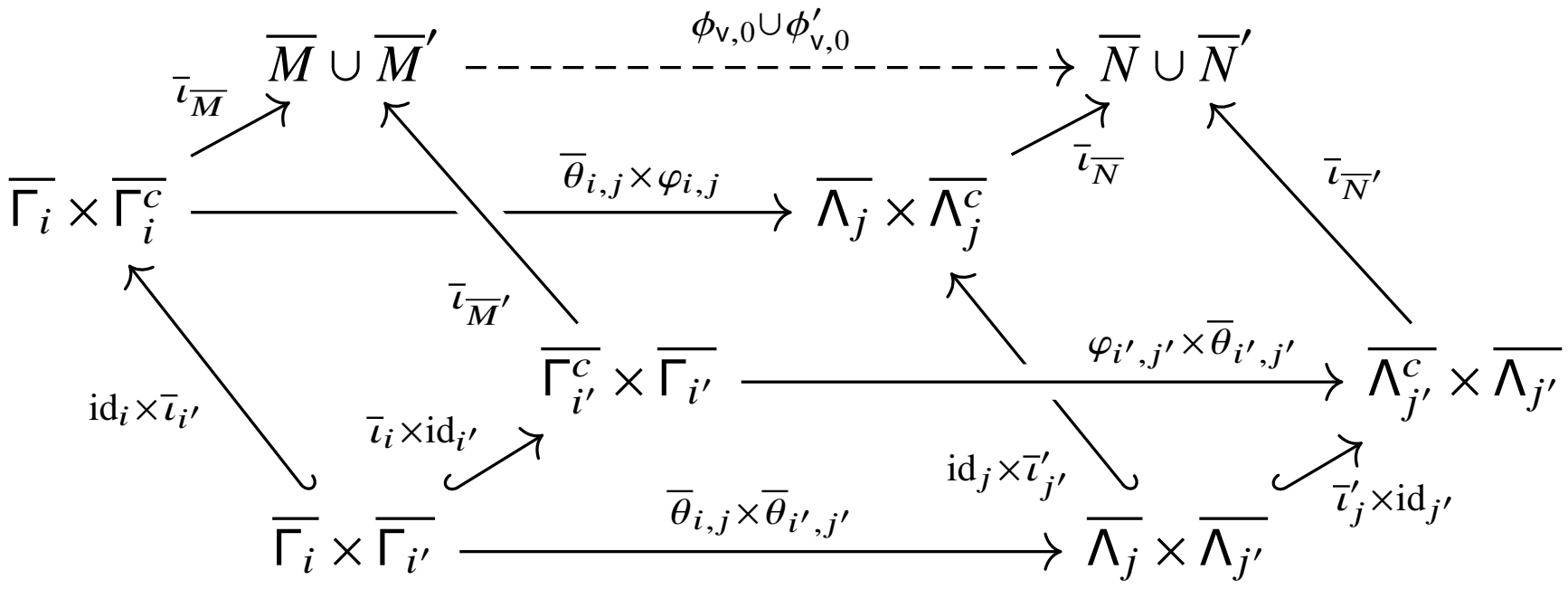

As above, choose quasi-inverses of the factor maps that agree with the inverses on the matched lifts and on the fibers over \(\sfv\) and \(\sfw\). The resulting quasi-inverses of \(\phi_{\sfv,0}\) and \(\phi'_{\sfv,0}\) agree on \(\bar K'\), just as the forward maps agree on \(\bar K\). The bijection between the lifts of \(\graf_{i'}\), \(i'\ne i\), and those of \(\grafl_{j'}\), \(j'\ne j\), matches the edges incident to \(\bar M\) with those incident to \(\bar N\). Since the upstairs intersection complexes are trees, the same extension across all edges at \(\bar M\) gives
\[
\phi_{\sfv,1}:\mathfrak g_{\cI}\bigl(\mathcal N_1(\barbfv_{\bar M})\bigr)\longrightarrow\mathfrak g_{\cI}\bigl(\mathcal N_1(\barbfv'_{\bar N})\bigr),
\]
where \(\barbfv_{\bar M}\) and \(\barbfv'_{\bar N}\) correspond to \(\bar M\) and \(\bar N\), respectively. Since each new vertex has a unique neighbor closer to the initial vertex, induction gives compatible maps
\[
\phi_{\sfv,k}:\mathfrak g_{\cI}\bigl(\mathcal N_k(\barbfv_{\bar M})\bigr)\longrightarrow\mathfrak g_{\cI}\bigl(\mathcal N_k(\barbfv'_{\bar N})\bigr)
\]
with quasi-inverses agreeing on all overlaps. Applying \Cref{Lem:RelQI} once to the entire cover by maximal products gives a relative quasi-isometry \(\phi_{\sfv}=\bigcup_{k\ge0}\phi_{\sfv,k}\) with uniform constants. On each attaching space its restriction is the prescribed first-factor isometry, since the map on the second factor matches the fibers over \(\sfv\) and \(\sfw\) bijectively.
\end{proof}

\begin{proof}[Proof of \Cref{theorem:quasi folding}]
Since \(\sfv\) and \(\sfw\) each carry at least one grape, we have \(I'\ne I\) in both decompositions. Thus \Cref{Lem:D'} gives
\[
\bbB_2(\graf)\cong\bbB_2(\graf;\sfv)*\bbF_N\qquad\text{and}\qquad
\bbB_2(\grafl)\cong\bbB_2(\grafl;\sfw)*\bbF_{N'}\quad\text{for}\quad N,N'\ge1.
\]
The groups \(\bbB_2(\graf;\sfv)\) and \(\bbB_2(\grafl;\sfw)\) are infinite, since each contains a vertex group that is a product of two infinite free groups. By \Cref{PW} and the Milnor--Švarc lemma, it therefore suffices to construct a quasi-isometry between \(\bar{\cUD_2(\graf;\sfv)}\) and \(\bar{\cUD_2(\grafl;\sfw)}\).

Write \(\mathcal T=\mathcal T(\bbB_2(\graf;\sfv))\) and \(\mathcal T'=\mathcal T(\bbB_2(\grafl;\sfw))\). Choose initial copies \(\cI_0\subset\mathcal T\) and \(\cI'_0\subset\mathcal T'\) of the respective upstairs intersection complexes. Collapsing each such copy in \(\mathcal T\) to a vertex gives a tree rooted at the image of \(\cI_0\); call a copy whose image is at distance \(2k\) from the root a \(k\)-level copy. Let \(\mathcal L_k(\mathcal T)\) be the preimage of the closed ball of radius \(2k\) about the root, and define \(\mathcal L_k(\mathcal T')\) similarly. For each \(k\ge0\), we construct an isomorphism of the underlying trees and a relative quasi-isometry
\[
\begin{gathered}
\Phi_k:\mathcal L_k(\mathcal T)\longrightarrow\mathcal L_k(\mathcal T'),\\
\phi_k:\mathfrak g_{\mathcal T}(\mathcal L_k(\mathcal T))\longrightarrow\mathfrak g_{\mathcal T'}(\mathcal L_k(\mathcal T')).
\end{gathered}
\]
At level zero, take \(\phi_0=\phi_{\sfv}\) from \Cref{Lem:Generalization1}, and let \(\Phi_0\) be the induced isomorphism of the intersection complexes. To pass to level one, extend the maps in two steps.

\smallskip
\noindent\emph{Across a lift of \(\cUD_2(\graf_i^+)\).} Let \(\barbfv\) be a vertex adjacent to \(\cI_0\) corresponding to such a lift. The intersection
\[\bar Z_0=\mathfrak g_{\mathcal T}(\cI_0)\cap\mathfrak g_{\mathcal T}(\barbfv)\]
is a lift of \(\graf_i\itimes\{\sfv\}\). By \Cref{Lem:Generalization1}, \(\phi_0\) maps \(\bar Z_0\) onto a lift \(\bar Z'_0\) of \(\grafl_j\itimes\{\sfw\}\) for some \((i,j)\in R\) by an isometry in \(\bar Q_R\). Let \(\barbfv'\) correspond to the adjoining lift of \(\cUD_2(\grafl_j^+)\). The fixed isometry \(\theta^+_{i,j}\) induces an isometry of the discrete configuration spaces; choose its elevation between the vertex spaces of \(\barbfv\) and \(\barbfv'\) so that it agrees with \(\phi_0\) at one point of \(\bar Z_0\). Both restrictions cover the map induced by \(\theta_{i,j}\) on the attaching space, so they agree throughout \(\bar Z_0\). By \Cref{Lem:RelQI}, the resulting extensions are
\begin{equation}\label{Eq:AlittlebitExtended}
\begin{gathered}
\cI_0\cup\{\barbfv\}\longrightarrow\cI'_0\cup\{\barbfv'\},\\
\phi_0^+:\mathfrak g_{\mathcal T}(\cI_0)\cup_{\bar Z_0}\mathfrak g_{\mathcal T}(\barbfv)\longrightarrow
\mathfrak g_{\mathcal T'}(\cI'_0)\cup_{\bar Z'_0}\mathfrak g_{\mathcal T'}(\barbfv').
\end{gathered}
\end{equation}
Here the unions in the first line denote the induced subcomplexes, and the map in the second line is an isometry on the added vertex space.

\smallskip
\noindent\emph{Into the next copy of the intersection complex.} Let \(\barbfv_1\) be a vertex of a \(1\)-level copy \(\cI_1\) adjacent to \(\barbfv\). The edge \([\barbfv,\barbfv_1]\) corresponds to a lift \(\bar Z_1\) of \(\graf_i\itimes\{\sfv\}\). Its image under \(\phi_0^+\) is a lift of \(\grafl_j\itimes\{\sfw\}\) and determines the adjacent maximal product at a vertex \(\barbfv'_1\) in a copy \(\cI'_1\). Start the construction of \Cref{Lem:Generalization1} on \(\cI_1\) with the first-factor isometry prescribed on \(\bar Z_1\). On the second factor, compose with a deck transformation so that the point over \(\sfv\) corresponding to \(\bar Z_1\) is mapped to the prescribed point over \(\sfw\). The product map now agrees with \(\phi_0^+\) on all of \(\bar Z_1\), with the same bounds as before. The maps in \eqref{Eq:AlittlebitExtended} therefore extend to
\begin{equation*}
\begin{gathered}
\cI_0\cup\{\barbfv\}\cup\cI_1\longrightarrow\cI'_0\cup\{\barbfv'\}\cup\cI'_1,\\
\mathfrak g_{\mathcal T}(\cI_0)\cup\mathfrak g_{\mathcal T}(\barbfv)\cup\mathfrak g_{\mathcal T}(\cI_1)\longrightarrow \mathfrak g_{\mathcal T'}(\cI'_0)\cup\mathfrak g_{\mathcal T'}(\barbfv')\cup\mathfrak g_{\mathcal T'}(\cI'_1).    
\end{gathered}    
\end{equation*}
Since the isometry on each added vertex space induces a bijection between the lifts of the corresponding attaching spaces, performing these two steps at every vertex adjacent to \(\cI_0\) gives \(\Phi_1\) and \(\phi_1\).

At each subsequent level, the tree obtained by collapsing the copies determines a unique edge along which to extend to each new vertex or copy. The same construction thus gives compatible \(\Phi_k,\phi_k\) for all \(k\), with the chosen quasi-inverses agreeing on overlaps. The subtrees \(\mathcal L_k\) exhaust their respective Bass--Serre trees, whose realizations under \eqref{Eq:SetmapforT} are the whole universal covers. Applying \Cref{Lem:RelQI} to all the copies and the lifts of \(\cUD_2(\graf_i^+)\) at once, with the uniform bounds above, shows that \(\phi=\bigcup_{k\ge0}\phi_k\) is the required relative quasi-isometry.
\end{proof}

\section{Rigidity and quasi-isometry classification}\label{section:proofofThm}

In this section, we first show that pruning redundant substems in the rich representative of a large bunch of grapes \(\graf\) yields a unique quasi-minimal representative \(\graf_{\mathsf{min}}\) up to isomorphism. We then show that \(\cI(\bar{\cUP_2(\graf_{\mathsf{min}})})\) determines \(\graf_{\mathsf{min}}\) up to isomorphism, which gives the quasi-isometry classification of the corresponding \(2\)-braid groups.

\subsection{Quasi-minimal representatives}\label{section:quasi-minimal}
For \(\graf\in\grapegraph_{\larg}\), the first two stages of \Cref{section:Operations} give its normal representative \(\graf_{\mathsf{normal}}\) by pruning and splicing twigs, and then its rich representative \(\graf_{\mathsf{rich}}\) by a sequence of picking moves and their inverses. Both representatives are uniquely determined, and the \(2\)-braid groups of all three graphs are quasi-isometric. It remains to show that the result of pruning redundant substems does not depend, up to isomorphism, on the order in which we prune them.
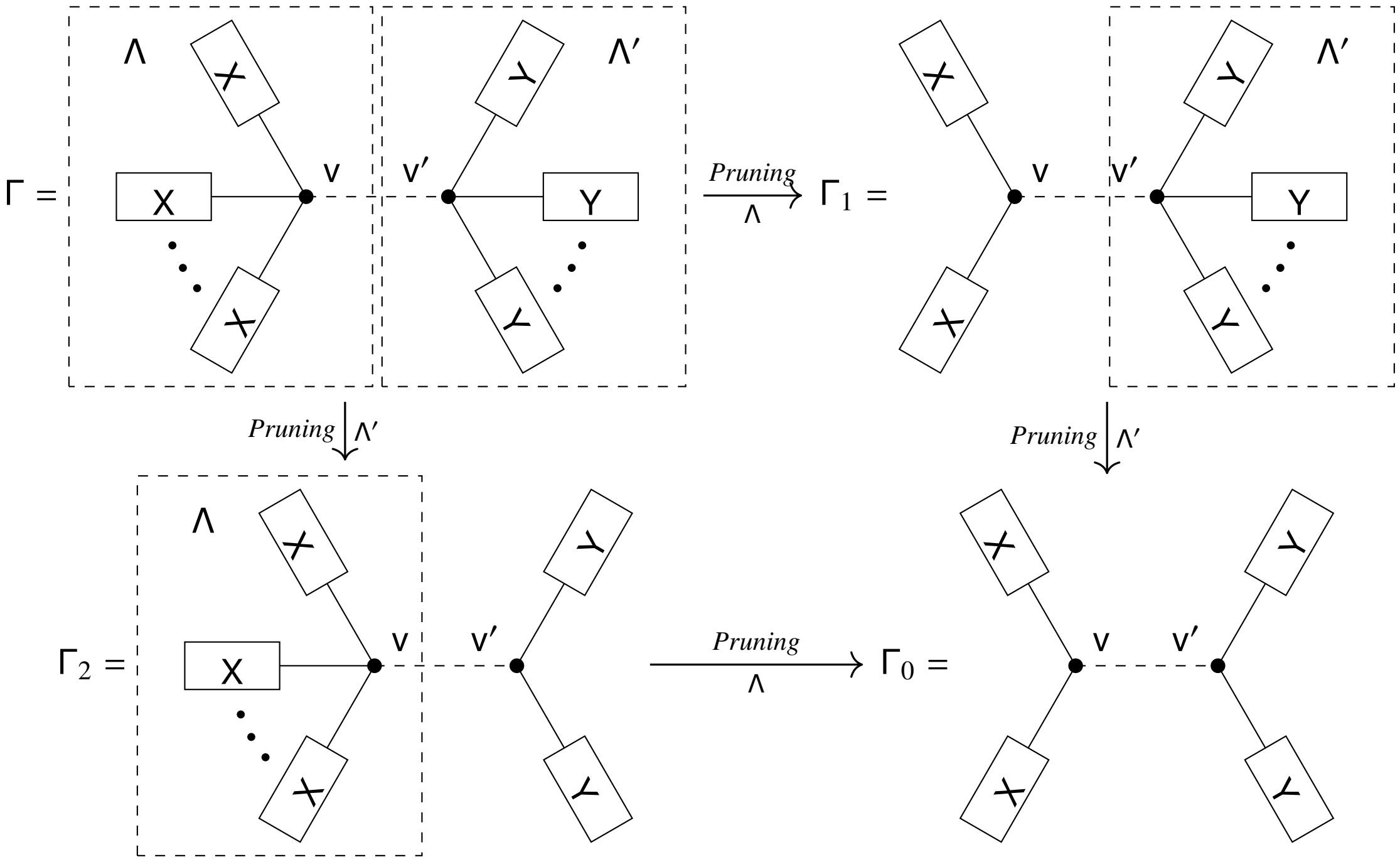
\begin{figure}[ht]
\[
\begin{tikzcd}[ampersand replacement=\&, row sep=1.5pc, column sep=2.5pc]
\graf=\begin{tikzpicture}[baseline=-.5ex]
\draw[fill] (0,0) circle (2pt) node[above right] {\(\sfv\)} (1.5,0) circle (2pt) node[above left] {\(\sfv'\)};
\draw[dashed] (0,0) -- (1.5,0);
\foreach \i in {120,180,240} {
\begin{scope}[rotate=\i]
\draw (0,0) -- (1,0);
\draw (1,-0.25) rectangle node[rotate={\i-180},above=-2ex] {\(\mathsf{X}\)} (2,0.25);
\end{scope}
\draw[fill] ({\i/60*10+180}:1.5) circle (1pt);
}
\draw[dashed] (-2.5,-2) rectangle (0.7, 2);
\draw (-1.5,1.5) node[left] {\(\grafl\)};
\begin{scope}[xshift=1.5cm]
\foreach \i in {-60,0,60} {
\begin{scope}[rotate=\i]
\draw (0,0) -- (1,0);
\draw (1,-0.25) rectangle node[rotate=\i,above=-2ex] {\(\mathsf{Y}\)} (2,0.25);
\end{scope}
\draw[fill] ({\i/60*10-30}:1.5) circle (1pt);
}
\draw[dashed] (-.7,-2) rectangle (2.5, 2);
\draw (1.5,1.5) node[right] {\(\grafl'\)};
\end{scope}
\end{tikzpicture}
\arrow[r,"\textit{Pruning}","\grafl"'] 
\arrow[d,"\textit{Pruning}"',"\grafl'"]
\&
\graf_1=\begin{tikzpicture}[baseline=-.5ex]
\draw[fill] (0,0) circle (2pt) node[above right] {\(\sfv\)} (1.5,0) circle (2pt) node[above left] {\(\sfv'\)};
\draw[dashed] (0,0) -- (1.5,0);
\foreach \i in {120,240} {
\begin{scope}[rotate=\i]
\draw (0,0) -- (1,0);
\draw (1,-0.25) rectangle node[rotate={\i-180},above=-2ex] {\(\mathsf{X}\)} (2,0.25);
\end{scope}
}
\begin{scope}[xshift=1.5cm]
\foreach \i in {-60,0,60} {
\begin{scope}[rotate=\i]
\draw (0,0) -- (1,0);
\draw (1,-0.25) rectangle node[rotate=\i,above=-2ex] {\(\mathsf{Y}\)} (2,0.25);
\end{scope}
\draw[fill] ({\i/60*10-30}:1.5) circle (1pt);
}
\draw[dashed] (-.5,-2) rectangle (2.5, 2);
\draw (1.5,1.5) node[right] {\(\grafl'\)};
\end{scope}
\end{tikzpicture}
\arrow[d,"\textit{Pruning}"',"\grafl'"]
\\
\graf_2=\begin{tikzpicture}[baseline=-.5ex]
\draw[fill] (0,0) circle (2pt) node[above right] {\(\sfv\)} (1.5,0) circle (2pt) node[above left] {\(\sfv'\)};
\draw[dashed] (0,0) -- (1.5,0);
\foreach \i in {120,180,240} {
\begin{scope}[rotate=\i]
\draw (0,0) -- (1,0);
\draw (1,-0.25) rectangle node[rotate={\i-180},above=-2ex] {\(\mathsf{X}\)} (2,0.25);
\end{scope}
\draw[fill] ({\i/60*10+180}:1.5) circle (1pt);
}
\draw[dashed] (-2.5,-2) rectangle (0.5, 2);
\draw (-1.5,1.5) node[left] {\(\grafl\)};
\begin{scope}[xshift=1.5cm]
\foreach \i in {-60,60} {
\begin{scope}[rotate=\i]
\draw (0,0) -- (1,0);
\draw (1,-0.25) rectangle node[rotate=\i,above=-2ex] {\(\mathsf{Y}\)} (2,0.25);
\end{scope}
}
\end{scope}
\end{tikzpicture}
\arrow[r,"\textit{Pruning}","\grafl"']
\&
\graf_0=\begin{tikzpicture}[baseline=-.5ex]
\draw[fill] (0,0) circle (2pt) node[above right] {\(\sfv\)} (1.5,0) circle (2pt) node[above left] {\(\sfv'\)};
\draw[dashed] (0,0) -- (1.5,0);
\foreach \i in {120,240} {
\begin{scope}[rotate=\i]
\draw (0,0) -- (1,0);
\draw (1,-0.25) rectangle node[rotate={\i-180},above=-2ex] {\(\mathsf{X}\)} (2,0.25);
\end{scope}
}
\begin{scope}[xshift=1.5cm]
\foreach \i in {-60,60} {
\begin{scope}[rotate=\i]
\draw (0,0) -- (1,0);
\draw (1,-0.25) rectangle node[rotate=\i,above=-2ex] {\(\mathsf{Y}\)} (2,0.25);
\end{scope}
}
\end{scope}
\end{tikzpicture}
\end{tikzcd}
\]
\caption{Pruning redundant substems whose scopes are disjoint or meet only at their common base vertex. Each base vertex carries at least one grape.}
\label{figure:lattice1}
\end{figure}

\begin{lemma}\label{lem:Scopes}
Let \(\graf\in\grapegraph_\rich\) with two scopes \(\grafl\) and \(\grafl'\) of pruning based at \(\sfv\) and \(\sfv'\), respectively. Then, up to exchanging \(\grafl\) and \(\grafl'\), one of the following holds:
\begin{enumerate}
\item \(\grafl=\grafl'\);
\item \(\grafl\cap\grafl'=\varnothing\);
\item \(\sfv=\sfv'\) and \(\grafl\cap\grafl'=\{\sfv\}\);
\item \(\grafl'\subsetneq\grafl\).
\end{enumerate}
\end{lemma}

\begin{proof}
If \(\sfv=\sfv'\), then the two scopes correspond to equivalence classes of extended \(\hat{\sfv}\)-components, so they are either equal or meet only at \(\sfv\). Suppose that \(\sfv\ne\sfv'\) and that the scopes meet. Since each is a union of entire extended components at its base vertex, at least one of the base vertices belongs to the other scope.

Let \(\graf_1\in\mathcal C(\graf,\sfv)\) and \(\graf_2\in\mathcal C(\graf,\sfv')\) be the components containing \(\sfv'\) and \(\sfv\), respectively. If \(\sfv'\in\grafl\) and \(\sfv\in\grafl'\), then \(\graf_2\) contains \(\sfv\) and at least two other \(\hat{\sfv}\)-components in \(\grafl\) isomorphic to \(\graf_1\). Interchanging the two scopes gives the contradiction \(|V(\graf_2)|>2|V(\graf_1)|\) and \(|V(\graf_1)|>2|V(\graf_2)|\).
Thus we may assume that \(\sfv'\in\grafl\) but \(\sfv\notin\grafl'\). Since \(\grafl'\) is connected and contains \(\sfv'\) but not \(\sfv\), we have \(\grafl'\subseteq\graf_1\subsetneq\grafl\).
\end{proof}

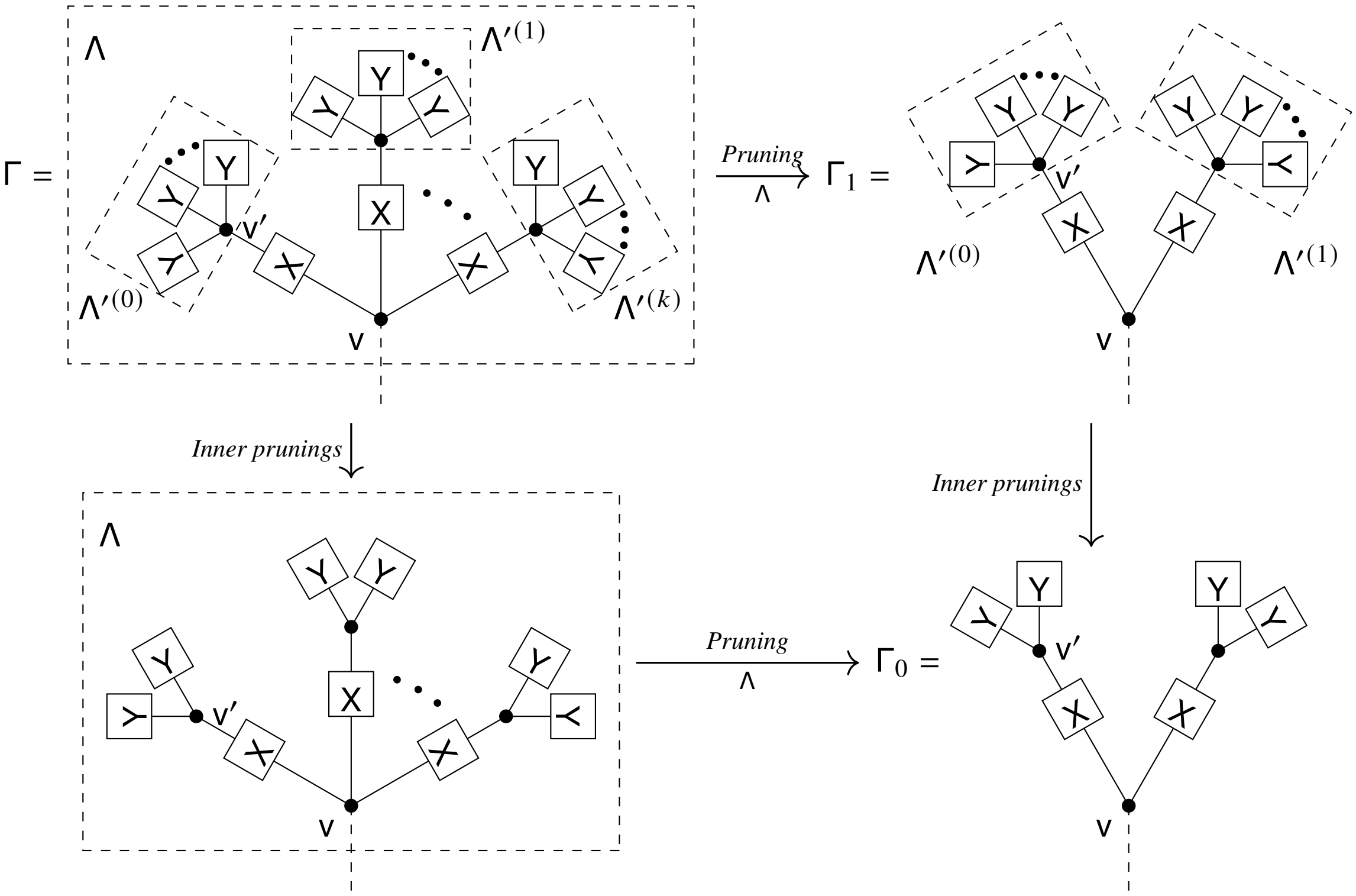
\begin{figure}[ht]
\[
\begin{tikzcd}[ampersand replacement=\&,row sep=1.5pc,column sep=2.5pc]
\graf=\begin{tikzpicture}[baseline=1.5cm, rotate=90]
\draw[fill] (0,0) circle (2pt) node[below left] {\(\sfv\)};
\draw[dashed] (0,0) -- (-1,0);
\foreach \i in {-60,0,60} {
\begin{scope}[rotate=\i]
\draw (0,0) -- (1,0);
\draw (1,-0.25) rectangle node[rotate=\i,above=-2ex] {\(\mathsf{X}\)} (1.5,0.25);
\draw[fill] (1.5,0) -- (2,0) circle (2pt);
\begin{scope}[xshift=2cm]
\foreach \j in {-60,0,60} {
\begin{scope}[rotate=\j]
\draw (0,0) -- (0.5,0);
\draw (0.5,-0.25) rectangle node[rotate={\i+\j},above=-2ex] {\(\mathsf{Y}\)} (1,0.25);
\end{scope}
\draw[fill] ({\j/60*10-30}:1) circle (1pt);
}
\end{scope}
\draw[dashed] (1.9,-1) rectangle (3.25,1);
\end{scope}
\draw[fill] ({\i/60*10-30}:1.5) circle (1pt);
}
\draw[dashed] (-.5,-3.5) rectangle (3.5, 3.5);
\draw (3,3.5) node[right] {\(\grafl\)};
\draw (0,-3) node {\(\grafl'^{(k)}\)};
\draw (3,-1.5) node {\(\grafl'^{(1)}\)};
\draw (0,3) node {\(\grafl'^{(0)}\)};
\draw (60:2) node[right] {\(\sfv'\)};
\end{tikzpicture}
\arrow[r,"\textit{Pruning}","\grafl"'] 
\arrow[d,"\textit{Inner prunings}"']
\&
\graf_1=\begin{tikzpicture}[baseline=1.5cm, rotate=90]
\draw[fill] (0,0) circle (2pt) node[below left] {\(\sfv\)};
\draw[dashed] (0,0) -- (-1,0);
\foreach \i in {-30,30} {
\begin{scope}[rotate=\i]
\draw (0,0) -- (1,0);
\draw (1,-0.25) rectangle node[rotate=\i,above=-2ex] {\(\mathsf{X}\)} (1.5,0.25);
\draw[fill] (1.5,0) -- (2,0) circle (2pt);
\begin{scope}[xshift=2cm]
\foreach \j in {-60,0,60} {
\begin{scope}[rotate=\j]
\draw (0,0) -- (0.5,0);
\draw (0.5,-0.25) rectangle node[rotate={\i+\j},above=-2ex] {\(\mathsf{Y}\)} (1,0.25);
\end{scope}
\draw[fill] ({\j/60*10-30}:1) circle (1pt);
}
\end{scope}
\draw[dashed] (1.9,-1) rectangle (3.25,1);
\end{scope}
}
\draw (0.5,-2) node {\(\grafl'^{(1)}\)};
\draw (0.5,2) node {\(\grafl'^{(0)}\)};
\draw (30:2) node[below=1ex, right] {\(\sfv'\)};
\end{tikzpicture}
\arrow[d,"\textit{Inner prunings}"']
\\
\begin{tikzpicture}[baseline=1.5cm, rotate=90]
\draw[fill] (0,0) circle (2pt) node[below left] {\(\sfv\)};
\draw[dashed] (0,0) -- (-1,0);
\foreach \i in {-60,0,60} {
\begin{scope}[rotate=\i]
\draw (0,0) -- (1,0);
\draw (1,-0.25) rectangle node[rotate=\i,above=-2ex] {\(\mathsf{X}\)} (1.5,0.25);
\draw[fill] (1.5,0) -- (2,0) circle (2pt);
\begin{scope}[xshift=2cm]
\foreach \j in {-30,30} {
\begin{scope}[rotate=\j]
\draw (0,0) -- (0.5,0);
\draw (0.5,-0.25) rectangle node[rotate={\i+\j},above=-2ex] {\(\mathsf{Y}\)} (1,0.25);
\end{scope}
}
\end{scope}
\end{scope}
\draw[fill] ({\i/60*10-30}:1.5) circle (1pt);
}
\draw[dashed] (-.5,-3) rectangle (3.5, 3);
\draw (3,3) node[right] {\(\grafl\)};
\draw (60:2) node[right] {\(\sfv'\)};
\end{tikzpicture}
\arrow[r,"\textit{Pruning}","\grafl"']
\&
\graf_0=\begin{tikzpicture}[baseline=1.5cm, rotate=90]
\draw[fill] (0,0) circle (2pt) node[below left] {\(\sfv\)};
\draw[dashed] (0,0) -- (-1,0);
\foreach \i in {-30,30} {
\begin{scope}[rotate=\i]
\draw (0,0) -- (1,0);
\draw (1,-0.25) rectangle node[rotate=\i,above=-2ex] {\(\mathsf{X}\)} (1.5,0.25);
\draw[fill] (1.5,0) -- (2,0) circle (2pt);
\begin{scope}[xshift=2cm]
\foreach \j in {-30,30} {
\begin{scope}[rotate=\j]
\draw (0,0) -- (0.5,0);
\draw (0.5,-0.25) rectangle node[rotate={\i+\j},above=-2ex] {\(\mathsf{Y}\)} (1,0.25);
\end{scope}
}
\end{scope}
\end{scope}
}
\draw (30:2) node[right] {\(\sfv'\)};
\end{tikzpicture}
\end{tikzcd}
\]
\caption{Nested scopes of pruning. The copies \(\grafl'^{(0)},\ldots,\grafl'^{(k)}\) of the inner scope correspond to the \(k+1\) extended components forming \(\grafl\). Each vertical arrow represents one inner pruning in each surviving copy.}
\label{figure:lattice2}
\end{figure}

\begin{proposition}\label{proposition:quasi-minimal}
If \(\graf'\) and \(\graf''\) are obtained from the same \(\graf\in\grapegraph_{\rich}\) by pruning redundant substems until no further pruning is possible, then \(\graf'\) and \(\graf''\) are isomorphic.
\end{proposition}
\begin{proof}
We argue by induction on the number of vertices of the stem, pruning one redundant substem at a time. Each pruning removes at least one vertex, so the process terminates. If there is no redundant substem, then there is nothing to prove.

Let \(\graf_1\) and \(\graf_2\) be obtained by the first pruning in the two sequences leading to \(\graf'\) and \(\graf''\), respectively, and let \(\grafl\) and \(\grafl'\) be the corresponding scopes. We show that, up to isomorphism, some \(\graf_0\) can be obtained from both \(\graf_1\) and \(\graf_2\) by further pruning, if necessary. If the scopes are equal, then \(\graf_1\) and \(\graf_2\) are isomorphic. If they are disjoint or meet only at their common base vertex, then the two prunings commute; see \Cref{figure:lattice1}.

By \Cref{lem:Scopes}, it remains to consider \(\grafl'\subsetneq\grafl\), after exchanging the scopes if necessary. The inner scope \(\grafl'\) lies in one of the mutually isomorphic extended components forming \(\grafl\). Transport the inner pruning to the other components by rooted isomorphisms and compare the two routes in \Cref{figure:lattice2}:
\begin{itemize}
\item Starting from \(\graf_1\), where the outer pruning has already deleted one copy, perform the inner pruning in each surviving copy.
\item Starting from \(\graf_2\), perform the inner pruning in each copy in which it has not yet been performed. The components originally forming \(\grafl\) are again mutually isomorphic, and there are still at least three, so we can delete the same outer copy as on the first route, even if other components have now become isomorphic to these.
\end{itemize}
Thus we obtain the same \(\graf_0\) up to isomorphism.

Now prune redundant substems of \(\graf_0\) until no further pruning is possible. Since the resulting bunch can be obtained from both \(\graf_1\) and \(\graf_2\), the induction hypothesis applied to these two smaller bunches shows that it is isomorphic to both \(\graf'\) and \(\graf''\).
\end{proof}

\begin{definition}\label{Def:QuasiMinimal}
For \(\graf\in\grapegraph_{\larg}\), let \(\graf_{\mathsf{normal}}\) be its normal representative from \Cref{lemma:elimination} and \(\graf_{\mathsf{rich}}\) the rich representative of \(\graf_{\mathsf{normal}}\) from \Cref{def:richrepresentative}. The \emph{quasi-minimal representative} \(\graf_{\mathsf{min}}\) of \(\graf\) is obtained from \(\graf_{\mathsf{rich}}\) by pruning redundant substems until no further pruning is possible.

We say \(\graf\) is \emph{quasi-minimal} if \(\graf\cong\graf_{\mathsf{min}}\), and denote the set of quasi-minimal bunches of grapes by \(\grapegraph_{\mathsf{min}}\).
\end{definition}

Since pruning a redundant substem leaves at least two twigs at its base, no surviving stem vertex becomes a leaf. Thus a quasi-minimal bunch carries one grape at each non-leaf vertex of its stem and one or two grapes at each leaf.

\begin{theorem}\label{theorem:unique minimal representative}
Let \(\graf\in\grapegraph_{\larg}\). Then there is a unique quasi-minimal representative \(\graf_{\mathsf{min}}\) up to isomorphism.
\end{theorem}
\begin{proof}
This follows from \Cref{lemma:elimination,def:richrepresentative,proposition:quasi-minimal}.
\end{proof}

\Cref{alg:quasi-minimal} in Appendix~\ref{appendix:algorithms} computes this representative from \(\graf\).

\begin{theorem}\label{thm:QIminimal}
For each \(\graf\in\grapegraph_{\larg}\), \(\bbB_2(\graf)\) is quasi-isometric to \(\bbB_2(\graf_{\mathsf{min}})\).
\end{theorem}
\begin{proof}
This follows by applying \Cref{theorem:2-free factor,cor:rich,theorem:quasi folding} to the successive stages in \Cref{Def:QuasiMinimal}.
\end{proof}

These results give the following commutative diagram. The two vertical maps on the right are defined on the classes arising from quasi-minimal representatives, all of which are normal.

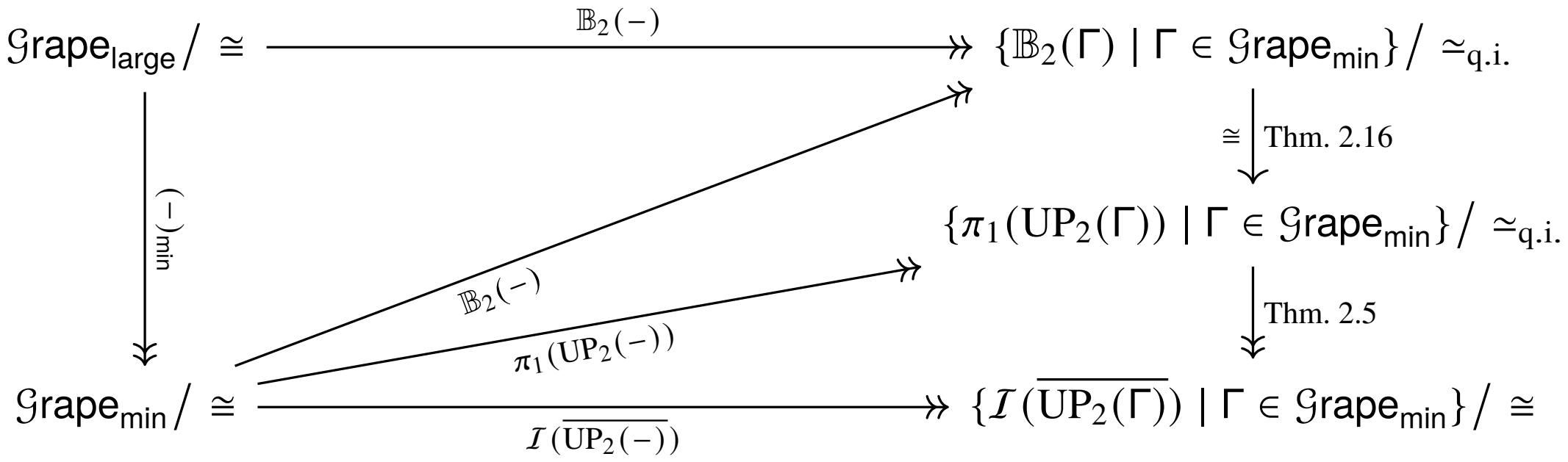
\[
\begin{tikzcd}[column sep=14pc, row sep=2pc]
\grapegraph_{\larg}\big/\cong
\ar[r,->>,"\bbB_2(-)"]
\ar[dd,->>, sloped, yshift=1ex, "(-)_{\mathsf{min}}"] 
&
\{\bbB_2(\graf)\mid \graf\in \grapegraph_{\mathsf{min}}\}\big/\qisom
\ar[d, "\cong"',"\text{Thm.~\ref{Thm:QIbetweenGBGs}}"]\\
& \{\pi_1(\cUP_2(\graf))\mid \graf\in \grapegraph_{\mathsf{min}}\}\big/\qisom
\ar[d,->>,"\text{Thm.~\ref{theorem:IsobetInt}}"] \\
\grapegraph_{\mathsf{min}}\big/\cong
\ar[ruu,->>, pos=0.35, sloped, end anchor=south west, "\bbB_2(-)"'] 
\ar[ru,->>, end anchor=south west, "\pi_1(\cUP_2(-))"',sloped]
\ar[r,->>, "\cI(\bar{\cUP_2(-)})"']
& \{\cI(\bar{\cUP_2(\graf)})\mid \graf\in\grapegraph_{\mathsf{min}}\}\big/\cong
\end{tikzcd}
\]

Our goal in the rest of \Cref{section:proofofThm} is to prove that the bottom map is injective: a quasi-minimal bunch of grapes can be recovered up to isomorphism from its intersection complex \(\cI(\bar{\cUP_2(\graf)})\). It will then follow from the diagram that both vertical maps on the right and all three maps from \(\grapegraph_{\mathsf{min}}\big/\cong\) to the right are bijections.

\begin{theorem}[Rigidity]\label{theorem:Quasi-minimalRepresentative}
Let \(\graf,\graf'\in\grapegraph_{\mathsf{min}}\).
If there is an isomorphism between \(\cI(\bar{\cUP_2(\graf)})\) and \(\cI(\bar{\cUP_2(\graf')})\), then \(\graf\) and \(\graf'\) are isomorphic.
\end{theorem}

Before proving \Cref{theorem:Quasi-minimalRepresentative} in \Cref{section:QIBetweenConfSpaces}, we record its consequences for the classification problem. 

\begin{corollary}\label{corollary:quasi-isometry invariant}
Let \(\graf,\graf'\in\grapegraph_{\larg}\). Then the following are equivalent:
\begin{enumerate}
\item \(\bbB_2(\graf)\qisom\bbB_2(\graf')\);
\item \(\cI(\bar{\cUP_2(\graf_{\mathsf{min}})})\cong\cI(\bar{\cUP_2(\graf'_{\mathsf{min}})})\);
\item \(\graf_{\mathsf{min}}\cong\graf'_{\mathsf{min}}\).
\end{enumerate}
\end{corollary}

\begin{proof}
For \((1)\Rightarrow(2)\), \Cref{thm:QIminimal} allows us to replace \(\graf\) and \(\graf'\) by their quasi-minimal representatives. Since these are normal, \Cref{Thm:QIbetweenGBGs} gives \(\pi_1(\cUP_2(\graf_{\mathsf{min}}))\qisom\pi_1(\cUP_2(\graf'_{\mathsf{min}}))\).
By the Milnor--Švarc lemma, the universal covers of the two compact complexes are quasi-isometric, and hence their intersection complexes are isomorphic by \Cref{theorem:IsobetInt}.

The implication \((2)\Rightarrow(3)\) is \Cref{theorem:Quasi-minimalRepresentative}, and \((3)\Rightarrow(1)\) follows from \Cref{thm:QIminimal}.
\end{proof}

If \(\graf=(\sfT,\loops)\) is not large, then \(\bbB_2(\graf)\) is free by \Cref{lemma:large}. Its rank is the first Betti number of \(\cUC_2(\graf)\), which by \cite[Proposition~3.8, Theorem~4.3, and Equations~(3.5) and~(4.4)]{AKim25} is
\begin{equation}\label{Eq:FreeRank}
\sum_{\sfv\in V(\sfT)} N\bigl(\val_{\sfT}(\sfv),\loops(\sfv)\bigr),\qquad\text{where }N(n,c)= \frac{(n+c)(n+3c-3)}{2} + 1.
\end{equation}
Two finitely generated free groups are quasi-isometric if and only if their ranks are both zero, both one, or both at least two. A large bunch has two disjoint grapes, so its \(2\)-braid group contains \(\bbZ^2\) and cannot be quasi-isometric to a free group. Together with \Cref{corollary:quasi-isometry invariant}, this gives the following decision procedure, stated explicitly in \Cref{alg:quasi-isom}.

\begin{theorem}\label{thm:existenceofAlgorithm}
There is an algorithm that, given two bunches of grapes \(\graf\) and \(\graf'\), decides whether \(\bbB_2(\graf)\) and \(\bbB_2(\graf')\) are quasi-isometric.
\end{theorem}

\subsection{Proof of rigidity of quasi-minimal bunches of grapes}\label{section:QIBetweenConfSpaces}
Let \(\graf=(\sfT,\loops)\) and \(\graf'=(\sfT',\loops')\) be quasi-minimal bunches of grapes, and suppose that there is an isomorphism \(\bar\Phi:\cI(\bar{\cUP_2(\graf)})\to\cI(\bar{\cUP_2(\graf')})\). For convenience, attach one additional grape at every non-leaf vertex of each stem. Two observations allow us to work with these modified bunches:
\begin{enumerate}
\item Each added grape is pickable, so the modification preserves the quasi-isometry type of the corresponding \(2\)-braid group by \Cref{theorem:loop reducing}. Since the bunches are normal, \Cref{Thm:QIbetweenGBGs}, the Milnor--Švarc lemma, and \Cref{theorem:IsobetInt} allow us to transport \(\bar\Phi\) to the modified bunches.
\item For each stem vertex \(\sfv\), two extended \(\hat{\sfv}\)-components containing twigs are equivalent before the modification if and only if they are equivalent afterward: a rooted isomorphism preserves the stem and its leaves, so it extends over the added grapes, and the addition can be reversed. Thus the modification neither creates nor removes a scope of pruning.
\end{enumerate}
We keep the notation \(\graf,\graf'\) and \(\bar\Phi\). Thus each non-leaf vertex carries two grapes, each leaf carries one or two, and neither bunch admits further pruning of redundant substems.

For the downstairs and upstairs intersection complexes and the corresponding quotient maps, write
\[
\begin{aligned}
\cRI&=\cI(\cUP_2(\graf)), & \cI&=\cI(\bar{\cUP_2(\graf)}),&\rho&:\cI\longrightarrow\cRI,\\
\cRI'&=\cI(\cUP_2(\graf')), & \cI'&=\cI(\bar{\cUP_2(\graf')}),&\rho'&:\cI'\longrightarrow\cRI'
\end{aligned}
\]
and use the notation
\[\cRI_{\le k},\quad\cI_{\le k},\quad\cRI'_{\le k},\quad\cI'_{\le k}\] 
for the subcomplexes generated by simplices induced from paths of length at most \(k\), as in \Cref{lemma:deformation retract}. By \Cref{Ex:PathofLengthN}, the maximal simplices come from path substems joining two leaves, and a path of length \(k\) gives a simplex of dimension \(k-1\). In particular, the two stems have the same diameter \(D=\dim\cI+1\ge1\).

We first explain how to recognize sub-bunches in the intersection complex. Let \(\sfF=\bigsqcup_{i=1}^n\sfT_i\) be a union of pairwise disjoint substems of \(\sfT\), each containing at least one twig, and let
\[
\underline\iota:\bigsqcup_{i=1}^n\graf_{\sfT_i}\hookrightarrow\graf
\]
denote the inclusion.

\begin{lemma}\label{Lem:EmbeddedRI}
The twig correspondence associated with \(\underline\iota\) has the following properties.
\begin{enumerate}
\item There is an injective morphism
\[
\iota:\bigsqcup_{i=1}^n\cI(\cUP_2(\graf_{\sfT_i}))\longrightarrow\cRI
\]
taking the vertex corresponding to each twig of \(\sfT_i\) to the vertex corresponding to the same twig of \(\sfT\). Write \(\iota_i\) for its restriction to the \(i\)-th component.
\item If \(\mathcal A\) is a component of \(\rho^{-1}(\operatorname{Image}(\iota))\), then for some \(i\) there is an isomorphism
\[
\bar\iota_{\mathcal A}:\cI(\bar{\cUP_2(\graf_{\sfT_i})})\longrightarrow\mathcal A
\qquad\text{such that}\qquad
\rho\circ\bar\iota_{\mathcal A}=\iota_i\circ\rho_i,
\]
where \(\rho_i\) is the canonical quotient map for \(\graf_{\sfT_i}\).
\end{enumerate}
\end{lemma}
Such a component \(\mathcal A\) is called a \emph{block} (with respect to \(\sfF\)) \emph{induced from} \(\sfT_i\).
\begin{proof}
\noindent\emph{(1)} Since the inclusion of \(\sfT_i\) into \(\sfT\) preserves collinearity of twigs, \Cref{Lem:RIconnected} gives an injective simplicial map \(\iota_i\). To compare the labels, consider, for each \(\sfv\in V(\sfT_i)\),
\[
\graf_\sfv\ \subseteq\
\bigcup_{\substack{\graf_j^+\in\mathcal C^+(\graf,\sfv)\\ \graf_j^+\cap\sfT_i=\{\sfv\}}}\graf_j^+.
\]
The union on the right consists of \(\graf_\sfv\) together with the extended \(\hat{\sfv}\)-components whose twig at \(\sfv\) lies outside \(\sfT_i\). If the inclusion is proper, then \(\sfv\) is not a leaf of \(\sfT\) and hence carries two grapes. Both graphs then have nonabelian free fundamental groups, so by \Cref{Lem:MarkedTreeMatching} we may choose a quasi-isometry between their universal covers and a quasi-inverse that together induce mutually inverse bijections on the fibers over \(\sfv\). Otherwise we take the identity in both directions.

These bijections on the fibers match the lifts of each twig of \(\sfT_i\). Patching the maps along these lifts as in the proof of \Cref{Lemma1.1inPW} and extending over edges by geodesics, we obtain a continuous quasi-isometry and a continuous quasi-inverse
\[
q:\bar{\graf_{\sfT_i}}\longrightarrow\bar\graf
\qquad\text{and}\qquad
q^{-1}:\bar\graf\longrightarrow\bar{\graf_{\sfT_i}},
\]
whose restrictions to the respective preimages of \(V(\sfT_i)\) are mutually inverse bijections.
For each path substem \(\sfP\subseteq\sfT_i\), \(q\) and \(q^{-1}\) restrict to quasi-isometries between matched lifts of the corresponding \(\sfP\)-components of \(\graf_{\sfT_i}\) and \(\graf\), which are the factors of the labels by \Cref{Lem:RIconnected}. If we choose the lifts along a fixed lift of \(\sfT_i\), then the products of the restrictions of \(q\) commute with the inclusions along every face chain. Thus each \(\iota_i\) is a morphism, and their images are disjoint since the \(\sfT_i\) have no twigs in common.

\medskip
\noindent\emph{(2)} Suppose that \(\mathcal A\) lies over the image of \(\iota_i\), and put \(U_i=\bigcup_{\sft\subseteq\sfT_i}M(\sft)\).
Any two of these products meet, so \(U_i\) is connected. At a vertex \(\{x,y\}\) of \(U_i\), the twigs of \(\sfT_i\) separating \(x\) from \(y\) form a nonempty path. An incident cell belongs to \(U_i\) precisely when some twig of this path is not a moving edge of the cell. If two incident edges in \(U_i\) spanned a square missing from \(U_i\), then the path would consist of the two moving edges, contradicting their disjointness. Thus \(U_i\) is locally convex.

Each lift of \(U_i\) is therefore a copy of \(\bar U_i\). The lifts of \(M(\sft)\), \(\sft\subseteq\sfT_i\), in each copy cover it and hence have connected nerve. By \Cref{lem:Intofmaximal}, these nerves are precisely the components of \(\rho^{-1}(\operatorname{Image}(\iota_i))\). Fix the lift \(\bar U_i\) corresponding to \(\mathcal A\).

As in \Cref{Subsection:PickingGrapes}, order the particles and lift their coordinates to the universal cover of the graph. Both \(q\times q\) and \(q^{-1}\times q^{-1}\) preserve the condition that the two coordinates lie on opposite sides of a twig of \(\sfT_i\). Projecting, forgetting the order, and lifting again gives maps
\[
\begin{tikzcd}[column sep=8em]
\bar{\cUP_2(\graf_{\sfT_i})}\ar[r,shift left=.6ex,"\text{via }q\times q"] & \bar U_i\ar[l,shift left=.6ex,"\text{via }q^{-1}\times q^{-1}"]
\end{tikzcd}
\]
taking each lifted product into one over the same twig. Choose a basepoint in \(\bar{\cUP_2(\graf_{\sfT_i})}\) over the configuration consisting of the endpoints of a twig of \(\sfT_i\). For the reverse construction, use its image in \(\bar U_i\) as the basepoint and the images under \(q\) of its two lifted coordinates as the initial coordinate lifts. Choose the reverse lift to take this basepoint back to the original one.

By uniqueness of lifts, the compositions act on the lifted coordinates by \(q^{-1}\circ q\) and \(q\circ q^{-1}\), respectively. Each fixes its basepoint and thus maps each lifted product through it into itself. On this product the pair of lifted coordinates is injective, so (1) implies that the composition fixes every point over a pair of vertices of \(\sfT_i\). Every nonempty intersection contains such a point, given by the endpoints of the smallest path containing the corresponding twigs. Since distinct lifts of the same product are disjoint, a fixed point in the intersection forces the adjacent lifted product to map into itself as well. Proceeding along edge paths in the connected nerves, we obtain mutually inverse bijections between the two families of lifted products, preserving all intersections. On each nonempty intersection, the two maps in the diagram above restrict to products of the factor maps from (1), giving the required isomorphism over \(\iota_i\).
\end{proof}

By \Cref{lemma:deformation retract}, we have the following commutative diagram, where \(\bar\Phi_{\le2}\) denotes the restriction of \(\bar\Phi\):
\[
\begin{tikzcd}[column sep=4em, row sep=0.3em]
\cI \arrow[rr,"\bar\Phi"] \arrow[rd,"\bar r_{\le 2}"']\arrow[dd,"\rho"']
&& \cI' \arrow[dd,"\rho'"]\arrow[rd,"\bar r'_{\le 2}"] &\\
& \cI_{\le 2} \arrow[dd,"\rho_{\le 2}"] \arrow[rr,crossing over,"\bar\Phi_{\le 2}" near start] && \cI'_{\le 2} \arrow[dd,"\rho'_{\le 2}"]\\
\cRI \arrow[rd,"r_{\le 2}"'] && \cRI'\arrow[rd,"r'_{\le 2}"] \\
&\cRI_{\le 2} && \cRI'_{\le 2}.
\end{tikzcd}
\]
Write \(\iota_{\le2}\) for the restriction of \(\iota\) to the subcomplexes corresponding to paths of length at most two. Since the smallest path containing any collection of collinear twigs of \(\sfT_i\) lies in \(\sfT_i\), each block is a full subcomplex. For a block \(\mathcal A\), put \(\mathcal A_{\le2}=\mathcal A\cap\cI_{\le2}\). Under the isomorphism of \Cref{Lem:EmbeddedRI}, this is the subgraph consisting of all vertices and the edges corresponding to consecutive twigs of \(\sfT_i\). Thus \Cref{lemma:deformation retract} gives a strong deformation retraction of \(\mathcal A\) onto \(\mathcal A_{\le2}\).

\begin{corollary}\label{corollary:components and retraction}
For \(\iota\) as in \Cref{Lem:EmbeddedRI}, we have the following bijection:
\[
\begin{tikzcd}[row sep=0.5pc]
\pi_0\left(
\rho^{-1}(\operatorname{Image}(\iota))
\right) \arrow[r, leftrightarrow] &
\pi_0\left(
\rho_{\le 2}^{-1}(\operatorname{Image}(\iota_{\le2}))
\right)\\
\mathcal{A} \arrow[r, mapsto, yshift=0.2em, "\text{Deformation retract}"] & \mathcal{A}_{\le2}
\arrow[l, mapsto, yshift=-.2em, "\text{Induced subcomplex}"]
\end{tikzcd}
\]
\end{corollary}

We say that a vertex of \(\cI\) lies \emph{over} a twig \(\sft\) if it projects to \(M(\sft)\).
\begin{remark}\label{Remark:HowtoapplyCorollary}
For \(\sfF\) as in \Cref{Lem:EmbeddedRI}, we have
\[
\rho_{\le2}^{-1}\bigl(\operatorname{Image}(\iota_{\le2})\bigr)
=\cI_{\le2}\setminus\bigcup_{\sft\not\subseteq\sfF}\rho^{-1}(M(\sft)),
\]
where we delete the indicated vertices and all incident edges. If \(\bar\Phi\) sends the deleted vertices onto those deleted for \(\sfF'\subseteq\sfT'\), then by \Cref{corollary:components and retraction} it maps each block with respect to \(\sfF\) isomorphically onto a block with respect to \(\sfF'\).
\end{remark}

By \Cref{Lem:RIconnected,lem:Intofmaximal,Thm:TPBCM}, each simplex downstairs is the image of an upstairs simplex through any prescribed vertex over one of its vertices, since the deck group acts transitively on the lifts of each maximal product. In particular, two twigs are consecutive if and only if every vertex over one has a neighbor over the other in \(\cI_{\le2}\). We use this observation first to recover a sub-bunch with a specified root and then to recover the whole bunch from the center of the stem.

Let \(\sfv\) be a non-leaf vertex of \(\sfT\) and \(\sfT_0\) the union of one or more extended \(\hat{\sfv}\)-components of \(\sfT\). We regard \(\sfT_0\) as rooted at \(\sfv\). Let \(W_{\sfv}\) be the set of vertices of \(\cI(\bar{\cUP_2(\graf_{\sfT_0})})\) over the twigs incident to \(\sfv\), and use analogous notation for \(\sfT'_0\) rooted at \(\sfw\) in \(\sfT'\). Since every non-leaf vertex of either substem carries two grapes, \Cref{Lem:EmbeddedRI,Remark:HowtoapplyCorollary} apply to both sub-bunches.

\begin{claim}\label{ClaimInSection6}
If an isomorphism \(\cI(\bar{\cUP_2(\graf_{\sfT_0})})\rightarrow\cI(\bar{\cUP_2(\graf'_{\sfT'_0})})\) takes \(W_{\sfv}\) onto \(W'_{\sfw}\), then there is an isomorphism from \(\graf_{\sfT_0}\) to \(\graf'_{\sfT'_0}\) taking \(\sfv\) to \(\sfw\).
\end{claim}
\begin{proof}[Proof of \Cref{ClaimInSection6}]
We use \(\cI,\cI_{\le2}\) and their primed counterparts for the corresponding complexes of the two sub-bunches. We induct on the total number of twigs in \(\sfT_0\) and \(\sfT'_0\), considering the extended components of \(\sfT_0\) and \(\sfT'_0\) at their respective roots up to rooted isomorphism preserving the grape multiplicities. Since three such isomorphic components would give a scope of pruning in the full bunch, each isomorphism type occurs at most twice at either root.

\begin{enumerate}[label=(\arabic*)]
\item \emph{Extended components consisting of one twig.}
Let \(x\in W_{\sfv}\) lie over \(\sft=[\sfv,\sfu]\). Since every continuation of \(\sft\) at \(\sfu\) lifts through \(x\), we have
\[
\sfu\text{ is a leaf of }\sfT_0
\quad\Longleftrightarrow\quad
x\text{ has no neighbor outside }W_{\sfv}\text{ in }\cI_{\le2}.
\]
In this case, by \Cref{Ex:PathofLengthN}, \(\pi_1(\operatorname{Label}(x))\cong\bbF_{\loops(\sfu)}\times\bbF_{\loops(\sfT_0)-\loops(\sfu)}\).
Since \(\sfv\) carries two grapes, the second factor is nonabelian. Thus \(\sfu\) carries one grape if a factor is cyclic and two otherwise.

\item \emph{Extended components with at least two twigs.}
By \Cref{corollary:components and retraction,Remark:HowtoapplyCorollary}, the components of \(\cI_{\le2}\setminus W_{\sfv}\) determine the blocks induced from the nontrivial \(\hat{\sfv}\)-components of \(\sfT_0\). Let \(\mathcal A\) be such a block, induced from \(\sfT_i\), and root \(\sfT_i\) at the vertex \(\sfu\) adjacent to \(\sfv\).

Among the twigs of \(\sfT_i\), precisely those at \(\sfu\) are consecutive to \([\sfv,\sfu]\). Thus, with \(W_{\sfu}\) defined for \(\sfT_i\) as above, \Cref{Lem:EmbeddedRI} gives
\[
\bar\iota_{\mathcal A}(W_{\sfu})
=\{x\in\mathcal A^{(0)}\mid x\text{ has a neighbor in }W_{\sfv}\text{ in }\cI_{\le2}\}.
\]
The isomorphism between corresponding blocks therefore matches the sets of vertices over the twigs at the new roots. Since \(\sfu\) is not a leaf of \(\sfT\) and \(\sfT_i\) is the union of all the extended \(\hat{\sfu}\)-components of \(\sfT\) except the one containing \(\sfv\), the induction hypothesis applies. It recovers the rooted sub-bunch \(\graf_{\sfT_i}\), and reattaching \([\sfv,\sfu]\) recovers the corresponding extended \(\hat{\sfv}\)-component with its grape multiplicities.

\item \emph{Determining which isomorphism types occur twice.}
\begin{itemize}
\item In (1), a given grape multiplicity occurs at two leaves adjacent to \(\sfv\) if and only if two vertices of \(W_{\sfv}\) yielding that multiplicity are adjacent in \(\cI_{\le2}\). Indeed, distinct twigs at \(\sfv\) are consecutive, whereas two vertices over the same twig cannot be adjacent.
\item In (2), an isomorphism type occurs twice if and only if two distinct blocks yielding that type are joined by an edge of \(\cI\). Indeed, if the twigs corresponding to the endpoints of such an edge lay in the same \(\hat{\sfv}\)-component, then the unique edge spanned by these twigs downstairs would lie in the image of the map in \Cref{Lem:EmbeddedRI}(1) for that component. The edge upstairs would therefore lie in a single block. Conversely, choose a twig in each of two distinct nontrivial \(\hat{\sfv}\)-components whose extensions have the given type, and lift a point of the intersection of the corresponding maximal products. The resulting vertices lie in distinct blocks and are joined by an edge of \(\cI\).
\end{itemize}
\end{enumerate}
This includes the initial case of a single twig on each side. Since the isomorphism preserves all these conditions, matching the extended components and the two grapes at each root gives the required isomorphism.
\end{proof}

\begin{proof}[Proof of \Cref{theorem:Quasi-minimalRepresentative}]
If \(D=1\), then each stem is a single twig and each intersection complex consists of one vertex. By \Cref{Ex:PathofLengthN}, the number of cyclic factors in the fundamental group of its label determines the two leaf multiplicities up to interchange, proving the theorem in this case. Suppose that \(D\ge2\). Let \(U\) consist of the vertices occupying a middle position in the canonical order of some \((D-1)\)-simplex, taking both middle positions if \(D\) is even. By \Cref{lem:OrderOnSimplex}, \(\bar\Phi\) takes \(U\) onto the corresponding set \(U'\). Since these simplices come from diameter paths, the lifting observation above shows that \(U\) consists of all the vertices over the middle twigs of such paths.

\begin{enumerate}
\item \emph{Odd diameter.} The vertices of \(U\) lie over the central twig. Deleting its interior leaves two substems, each containing a twig since \(D\ge3\). Root them at the endpoints of the central twig. As in the proof of \Cref{ClaimInSection6}, deleting \(U\) from \(\cI_{\le2}\) determines their blocks, and adjacency to \(U\) before deletion identifies the vertices over twigs at the new roots. Both roots carry two grapes. By \Cref{Lem:EmbeddedRI,ClaimInSection6}, the same rooted sub-bunches occur in \(\graf\) and \(\graf'\) up to isomorphism. Since each stem has exactly two such rooted substems, their isomorphism types determine the unordered pair even when the two types coincide. Joining their roots by the central twig gives the required isomorphism.
\item \emph{Even diameter.} Let \(\sfv\) be the central vertex. The twigs represented in \(U\) are exactly the twigs at \(\sfv\) lying on diameter paths. To recover all the twigs at \(\sfv\), we use the following criterion for \(x\notin U\):
\[
x\in W_{\sfv}\quad\Longleftrightarrow\quad
\begin{gathered}
x\text{ has a neighbor in }U\text{ in }\cI_{\le2},\text{ and}\\
\text{no }2\text{-simplex of }\cI\text{ contains }x\text{ and two vertices of }U.
\end{gathered}
\]
Indeed, if the twig of \(x\) is incident to \(\sfv\), then it is consecutive to the twigs represented in \(U\), but no three distinct twigs at \(\sfv\) are collinear. Otherwise, if \(x\) has a neighbor in \(U\) in \(\cI_{\le2}\), then its twig meets a twig represented in \(U\) at the endpoint different from \(\sfv\). Since a diameter path contains two distinct twigs at \(\sfv\), we can choose another twig represented in \(U\). Together these three twigs form a path of length three. The corresponding \(2\)-simplex lifts through \(x\), proving the criterion. Thus \(\bar\Phi\) takes \(W_{\sfv}\) onto the analogous set for \(\sfT'\), and \Cref{ClaimInSection6} applies to the whole stems rooted at their central vertices.
\end{enumerate}
In either case we obtain an isomorphism of the modified bunches. By permuting the two grapes at each non-leaf vertex of the target stem if necessary, we may assume that the added grapes correspond. The isomorphism then restricts to an isomorphism of the original bunches.
\end{proof}

\section{Applications}\label{section:applications}

In this section, we give two applications of the quasi-minimal representative.

\subsection{Comparison with right-angled Artin groups}\label{section:RAAGapplication}

In our companion paper \cite[Theorem~7.9]{AnO26}, we showed that if a path in the stem contains all vertices supporting grapes, then the \(2\)-braid group is isomorphic to a RAAG. Applying this result to the quasi-minimal representative gives a sufficient condition for the original \(2\)-braid group to be quasi-isometric to a RAAG.

\begin{corollary}\label{cor:QItoRAAG}
Let \(\graf\in\grapegraph_\larg\). If the stem of \(\graf_{\mathsf{min}}\) is a path, then \(\bbB_2(\graf)\) is quasi-isometric to a RAAG.
\end{corollary}

\begin{proof}
By \Cref{thm:QIminimal}, \(\bbB_2(\graf)\qisom\bbB_2(\graf_{\mathsf{min}})\). Since \(\graf_{\mathsf{min}}\) is rich and its stem is a path, \cite[Theorem~7.9]{AnO26} implies that \(\bbB_2(\graf_{\mathsf{min}})\) is isomorphic to a RAAG.
\end{proof}

For example, if each vertex of the \(3\)-star carries one grape, then no path contains all three leaves, but pruning one of the three redundant substems at the center leaves a path as the stem.

In the other direction, we showed in \cite[Theorems~7.11 and~7.12]{AnO26} that, for a normal bunch of grapes, either of two configurations in the stem rules out a quasi-isometry between its \(2\)-braid group and any RAAG. Applying these obstructions to the quasi-minimal representative allows us to dispense with the normality assumption on the original bunch.

\begin{corollary}\label{cor:NotQItoRAAG}
Let \(\graf\in\grapegraph_\larg\). If the stem of \(\graf_{\mathsf{min}}\) has two distinct vertices each adjacent to at least two leaves, or if it has three leaves whose pairwise distances are all distinct, then \(\bbB_2(\graf)\) is not quasi-isometric to any RAAG.
\end{corollary}

\begin{proof}
In the first case, the path between the two vertices together with two hanging edges of the stem at each end gives a copy of \(\widetilde D_n\) for some \(n\ge5\). In the second case, the three leaves span a tripod whose arms have pairwise distinct lengths, since their pairwise sums are the distances between the leaves. In either case, the leaves of the subtree are leaves of the stem, so the conclusion follows from \cite[Theorems~7.11 and~7.12]{AnO26} and \Cref{thm:QIminimal}.
\end{proof}

\subsection{\texorpdfstring{\(4\)}{4}-braid groups over trees}\label{section:TreeBraidGroups}
In this subsection, we apply the methods in \Cref{section:proofofThm} to the \(4\)-braid groups over trees. Throughout this subsection, \(\grafl\) is a finite tree with at least one edge.

\begin{definition}[Bunches of grapes grown from trees]\label{definition:bunch of grapes grown from tree}
Given a tree \(\grafl\), we construct a bunch of grapes \(\graf(\grafl)=(\grafl,\loops)\) over the stem \(\grafl\) such that \(\loops(\sfv)=\binom{\val_\grafl(\sfv)-1}2\) for each vertex \(\sfv\in V(\grafl)\). We say that \(\graf(\grafl)\) is \emph{grown from} \(\grafl\), or \(\grafl\) is obtained from \(\graf(\grafl)\) by \emph{crushing grapes}. See \Cref{figure:tree and grapes} for an example.
\end{definition}

\begin{remark}\label{Rmk:SubdivisionAndGrownGrapes}
The formula for \(\loops\) assigns no grape to a bivalent vertex of \(\grafl\), so if \(\grafl\) has bivalent vertices---in particular after subdividing edges of \(\grafl\), as in the cut in \eqref{Eq:TreeCutDecompositions}---the resulting \(\graf(\grafl)\) is not minimal in the sense of \Cref{section:background}. This is harmless: subdivision changes neither the homeomorphism type of \(\grafl\) nor that of \(\graf(\grafl)\), hence neither \(\bbB_n(\grafl)\) nor \(\bbB_2(\graf(\grafl))\); combinatorially, suppressing these bivalent vertices recovers the minimal model without changing the \(2\)-braid group. We therefore subdivide \(\grafl\) freely and, when applying the results of \Cref{section:proofofThm} to \(\graf(\grafl)\), implicitly pass to this minimal model.
\end{remark}

\begin{figure}[ht]
\begin{align*}
\grafl&=
\begin{tikzpicture}[baseline=-.5ex]
\draw[fill] (120:1) circle (2pt) -- (0,0) circle (2pt) -- (240:1) circle (2pt);
\draw[fill] (0,0) -- (1,0) circle (2pt) -- (2,0) circle (2pt) -- +(90:1) circle (2pt) +(0,0) -- +(-90:1) circle (2pt) +(0,0) -- +(1,0) circle (2pt);
\draw[fill] (3,0) -- +(60:1) circle (2pt) +(0,0) -- +(-60:1) circle (2pt);
\end{tikzpicture}&
\graf(\grafl)&=
\begin{tikzpicture}[baseline=-.5ex]
\draw[fill] (120:1) circle (2pt) -- (0,0) node (A) {} circle (2pt) -- (240:1) circle (2pt);
\draw[fill] (0,0) -- (1,0) circle (2pt) -- (2,0) node (B) {} circle (2pt) -- +(90:1) circle (2pt) +(0,0) -- +(-90:1) circle (2pt) +(0,0) -- +(1,0) circle (2pt);
\draw[fill] (3,0) node (C) {} -- +(60:1) circle (2pt) +(0,0) -- +(-60:1) circle (2pt);
\grape[180]{A}
\grape[45]{B}
\grape[-45]{B}
\grape[135]{B}
\grape[0]{C}
\end{tikzpicture}
\end{align*}
\caption{A tree \(\grafl\) and a bunch of grapes \(\graf(\grafl)\) grown from \(\grafl\).}
\label{figure:tree and grapes}
\end{figure}

We make the following observations:
\begin{enumerate}
\item \(\graf(\grafl)\) contains \(\grafl\) and the sets of essential vertices of \(\grafl\) and \(\graf(\grafl)\) are identical.
\item At each essential vertex \(\sfv\) of \(\grafl\), fix an incident edge. The grapes at \(\sfv\) in \(\graf(\grafl)\) can then be indexed by the \(3\)-stars in \(\grafl\) centered at \(\sfv\) and containing that edge. Counting grapes and applying \eqref{Eq:FreeRank} with \(c=0\), we obtain \(\bbB_1(\graf(\grafl))\cong \bbB_2(\grafl)\cong \bbF_N\), where \(N=\sum_{\sfv\in V(\grafl)}\binom{\val_\grafl(\sfv)-1}2\).
\item For each subtree \(\grafl'\subseteq\grafl\) with at least one edge, the inclusion extends to an embedding \(\graf(\grafl')\hookrightarrow\graf(\grafl)\), since vertex valences cannot increase in a subtree.
\item For each \(n\ge3\), put \(c=\binom{n-1}{2}\). Then \(\graf(\sfS_n)\) is the elementary bunch of grapes obtained by attaching \(c\) grapes at the center of \(\sfS_n\), as in \Cref{Ex:FreeGroupCase}. The groups \(\bbB_4(\sfS_n)\) and \(\bbB_2(\graf(\sfS_n))\) are free of ranks
\[
\binom{n+2}{3}(n-2)-\binom{n+2}{4}+1 \quad\text{ and }\quad
N(n,c)=\frac{(n+c)(n+3c-3)}{2}+1,
\]
respectively, by \cite[Theorem~3.10]{AnO26} and \eqref{Eq:FreeRank}. Both ranks are at least \(c\).
Substituting \(c=\binom{n-1}{2}\) gives the rank difference
\begin{align*}
r_n
&=\operatorname{rank}\bbB_2(\graf(\sfS_n))-\operatorname{rank}\bbB_4(\sfS_n)\\
&=\frac{(n+c)(n+3c-3)}{2}-\binom{n+2}{3}(n-2)+\binom{n+2}{4}\\
&=\frac{n(n-1)(n-2)(3n-7)}{12}\ge1.
\end{align*}
\item For every \(e\in E(\grafl)\), there are edge stabilization maps introduced in \cite[Definition~2.4]{ADCK2020}
\[
(e)_*:\bbB_1(\graf(\grafl))\to\bbB_2(\graf(\grafl))
\quad\text{ and }\quad
(e^2)_*:\bbB_2(\grafl)\to \bbB_4(\grafl),
\]
where \((e^2)_*\) denotes stabilization twice along \(e\). Both maps are injective if \(e\) is a hanging edge of \(\grafl\). Indeed, stabilization is then homotopic to pushing the configuration away from the leaf and inserting the new particles there. This map lifts to the cover distinguishing the added particles, where forgetting them gives a left inverse up to homotopy.
\end{enumerate}

For \(x\in \cUC_n(\mathsf{X})\), we write \(\bbB_n(\mathsf{X},x)=\pi_1(\cUC_n(\mathsf{X}),x)\). As a basepoint, \(a^k\) denotes the configuration of \(k\) points on an edge \(a\) obtained by stabilizing the empty configuration \(k\) times there, with \(a=a^1\) and \(a^0=\varnothing\). For distinct edges \(a,b\), write \(a^k b^r\) for the configuration \(a^k\cup b^r\), and set \(a^ka^r=a^{k+r}\).

Let \(E(\sfS_n)=\{e_1,\ldots,e_n\}\) be the edge set of \(\sfS_n\), where \(n\ge3\), and put \(\graf_n=\graf(\sfS_n)\). Write \(p=e_1^{a_1}\cdots e_n^{a_n}\in\mathbb Z[E(\sfS_n)]\) for a monomial of degree \(k=\sum_{i=1}^n a_i\). For distinct hanging edges \(a,b\) of \(\sfS_n\), we join \(a^k\) to \(b^k\) by moving the particles in order along the arc \(a\cup b\). We read paths from left to right, so a path \(u:x\to y\) induces the change of basepoint \(g\mapsto u^{-1}gu\) from \(x\) to \(y\). The basepoint changes \(\tau_i^{\sfS}\) and \(\tau_i^\graf\) are given by conjugation along
\[
e_i^4\longrightarrow e_i^2e_1^2\longrightarrow e_1^4\longrightarrow e_1^2e_2^2
\qquad\text{and}\qquad
e_i^2\longrightarrow e_ie_1\longrightarrow e_1^2\longrightarrow e_1e_2,
\]
respectively. For \(i\ne1\), the first leg is obtained by stabilizing along \(e_i\), and the second and third by stabilizing along \(e_1\), twice for \(\sfS_n\) and once for \(\graf_n\). For \(i=1\), use only the last leg.

\begin{lemma}\label{lem:star-stabilization}
There are free-product decompositions
\[
\bbB_4(\sfS_n)\cong \Bigl(\mathop{*}_{i=1}^n\bbB_2(\sfS_n,e_i^2)\Bigr)*\bbF_{P_n}
\qquad\text{and}\qquad
\bbB_2(\graf_n)\cong \Bigl(\mathop{*}_{i=1}^n\bbB_1(\graf_n,e_i)\Bigr)*\bbF_{Q_n}.
\]
The inclusions of the indexed factors are the transported stabilizations \(\tau_i^{\sfS}\circ(e_i^2)_*\) and \(\tau_i^\graf\circ(e_i)_*\), respectively, and the complementary ranks satisfy \(Q_n=P_n+r_n\).
\end{lemma}

\begin{proof}
Let \(\cUK_k(\sfS_n)\) be the cubical model of \cite[Construction~5.5 and Proposition~5.9]{ADCK2020} with the leaf half-edge intervals contracted.\footnote{In \cite{ADCK2020}, \(\cUK_k(\mathsf{X})\) denotes the model before these contractions.} Write \(\sfv\) for the center, \(H_{\sfS_n}(\sfv)\) for its half-edges, and \(p,q\) for monomials in \(\mathbb Z[E(\sfS_n)]\). The multigraph has
\[
V\bigl(\cUK_k(\sfS_n)\bigr)=\{p:\deg p=k\}\sqcup\{q\sfv:\deg q=k-1\},
\quad E\bigl(\cUK_k(\sfS_n)\bigr)=\{qh:\deg q=k-1,\ h\in H_{\sfS_n}(\sfv)\}.
\]
The endpoints of \(qh\) are \(qe(h)\) and \(q\sfv\), where \(e(h)\) is the edge containing \(h\). Distinct labels \(qh\) are distinct edges even when they have the same endpoints.

Stabilization is multiplication of the labels by the added edge monomial \cite[Section~5.3]{ADCK2020}. Multiplication by \(e_i^2\) maps \(\cUK_2(\sfS_n)\) isomorphically onto a subgraph \(\cUK_2^i(\sfS_n)\) of \(\cUK_4(\sfS_n)\) and is a local isometry for the unit-edge metrics. For \(i\ne j\), the two subgraphs meet only at \(e_i^2e_j^2\); no three meet.

The intersection graph of the subgraphs \(\cUK_2^i(\sfS_n)\) is \(\sfK_n\). Applying van Kampen's theorem along the spanning tree with edges \([1,i]\), \(2\le i\le n\), gives the free product of the subgraph groups and one free generator for each remaining edge \([i,j]\). We base the factors at \(e_1^4\) using the first two legs of the paths defining \(\tau_i^{\sfS}\). Appending the last leg gives the embeddings \(\tau_i^{\sfS}\circ(e_i^2)_*\) at \(e_1^2e_2^2\). The cycle generators use the paths \(e_1^2\to e_i^2\) stabilized in the subgraphs. The union is a connected subgraph, so its fundamental group splits off as a free factor of \(\bbB_4(\sfS_n)\).

The intersection graph contributes \(\binom{n-1}{2}\) generators to \(\bbF_{P_n}\). Outside the union there are \(\binom n4\) squarefree monomials of degree four, \(\binom n3\) vertices \(q\sfv\) with \(q\) squarefree, and \(n\binom n3\) edges \(qh\) with \(q\) squarefree. Thus
\[P_n=\binom{n-1}{2}+(n-1)\binom n3-\binom n4.\]

For \(\graf_n\), suppressing the bivalent vertices of each grape gives a loop at \(\sfv\), so the same model applies with one additional edge variable and two additional half-edges at \(\sfv\) for each grape. Multiplication by \(e_i\) identifies \(\cUK_1(\graf_n)\) with \(\cUK_1^i(\graf_n)\subset\cUK_2(\graf_n)\), and the pairwise intersections are the points \(e_ie_j\), with no triple intersections. The same spanning tree and the paths defining \(\tau_i^\graf\) give the embeddings \(\tau_i^\graf\circ(e_i)_*\) at \(e_1e_2\) and the same indexing of the cycle generators. Since each factor indexed by a hanging edge has rank \(\binom{n-1}{2}\) on both sides, the difference of the total ranks gives \(Q_n=P_n+r_n\).
\end{proof}

\begin{corollary}\label{cor:star-stabilization}
With these basepoint changes, choose an isomorphism \(h_1:\bbB_2(\sfS_n,e_1^2)\to\bbB_1(\graf_n,e_1)\) and, for each \(i\), let \(h_i\) be the isomorphism obtained by transporting \(h_1\) along \(e_1^2\to e_i^2\) and \(e_1\to e_i\). There is an isomorphism \(h_0:\bbF_{P_n}*\bbF_{r_n}\to\bbF_{Q_n}\) matching the cycle generators indexed by \([i,j]\), \(2\le i<j\le n\). Then
\[
f=\Bigl(\mathop{*}_{i=1}^n h_i\Bigr)*h_0:
\bbB_4(\sfS_n)*\bbF_{r_n}\longrightarrow\bbB_2(\graf_n)
\]
is an isomorphism, and the following diagram commutes for every \(i\), where \(\iota\) is the free-product inclusion.
\[
\begin{tikzcd}[column sep=large]
\bbB_2(\sfS_n,e_i^2)
  \arrow[r,"(e_i^2)_*"] \arrow[d,"h_i"',"\cong"]
& \bbB_4(\sfS_n,e_i^4)
  \arrow[r,hookrightarrow,"\iota\circ\tau_i^{\sfS}"]
& \bbB_4(\sfS_n)*\bbF_{r_n} \arrow[d,"f","\cong"'] \\
\bbB_1(\graf_n,e_i) \arrow[rr,"\tau_i^\graf\circ(e_i)_*"']
&& \bbB_2(\graf_n).
\end{tikzcd}
\]
\end{corollary}

\begin{proof}
Choose \(h_0\) by matching the chosen cycle generators and then the remaining basis elements, using \(Q_n=P_n+r_n\). The restriction of \(f\) to the \(i\)-th factor is \(h_i\). The two embeddings of this factor are the transported stabilizations in the proof of \Cref{lem:star-stabilization}, so the diagram commutes.
\end{proof}

Let \(\grafl\) be a tree with at least two essential vertices and put \(\graf=\graf(\grafl)\). Cut at an arbitrary interior point \(\sfv\) of an edge of the minimal subtree containing all essential vertices, subdividing as needed. Denote the two pieces by \(\grafl'\) and \(\grafl''\), each of which contains an essential vertex. Let \(d_1\) and \(d_2\) be the new hanging edges of \(\grafl'\) and \(\grafl''\), respectively.
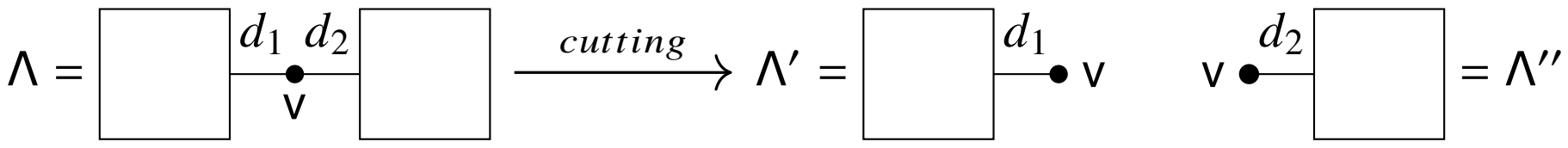
\[
\begin{tikzcd}[column sep=4pc]
\grafl=\begin{tikzpicture}[baseline=-.5ex]
\draw (-1.5,-0.5) rectangle (-0.5,0.5);
\draw (1.5,0.5) rectangle (0.5,-0.5);
\draw (-0.5,0) -- node[midway,above] {\(d_1\)} (0,0)
  -- node[midway,above] {\(d_2\)} (0.5,0);
\fill (0,0) circle (2pt) node[below] {\(\sfv\)};
\end{tikzpicture}
\ar[r,"cutting"] &
\grafl'=\begin{tikzpicture}[baseline=-.5ex]
\draw (-1.5,-0.5) rectangle (-0.5,0.5);
\draw (-0.5,0) -- node[midway,above] {\(d_1\)} (0,0);
\fill (0,0) circle (2pt) node[right] {\(\sfv\)};
\end{tikzpicture}\quad
\begin{tikzpicture}[baseline=-.5ex]
\draw[fill] (0,0) circle (2pt) node[left] {\(\sfv\)} -- node[midway,above] {\(d_2\)} (0.5,0);
\draw (1.5,0.5) rectangle (0.5,-0.5);
\end{tikzpicture}
=\grafl''
\end{tikzcd}
\]
The corresponding cut of \(\graf\) gives \(\graf'=\graf(\grafl')\) and \(\graf''=\graf(\grafl'')\). Use \(d_1^2d_2^2\) as the basepoint of \(\cUC_4(\grafl)\) and \(d_1d_2\) as the basepoint of \(\cUC_2(\graf)\). In the cubical model of \cite[Construction~5.5 and Proposition~5.9]{ADCK2020}, retain the bivalent cut vertex \(\sfv\). When the label at \(\sfv\) is empty, the cubical model splits into pieces indexed by the numbers of particles on the two sides of the cut. For each distribution of all but one of the particles, the vertex and half-edge labels at \(\sfv\) give a cylinder joining consecutive pieces, attached at its ends by stabilization along \(d_1\) and \(d_2\), respectively.

For \(\cUC_4(\grafl)\), the pieces form a chain indexed, in order, by \((4,0),(3,1),(2,2),(1,3),(0,4)\). Since the one-particle factor in the \((3,1)\) piece is contractible, the edge group between \((4,0)\) and \((3,1)\) maps isomorphically onto the \((3,1)\) vertex group. Collapsing this edge gives the composite of two stabilizations at the \((4,0)\) end, and similarly at the \((0,4)\) end. For \(\cUC_2(\graf)\), the corresponding chain is indexed by \((2,0),(1,1),(0,2)\).

For \(\cUC_2(\grafl)\), the same three particle counts give a contractible middle piece and contractible attaching spaces, since each one-particle space on either side is a tree. For \(\cUC_1(\graf)=\graf\), the pieces meet only at \(\sfv\). With the basepoints indicated below, van Kampen's theorem gives
\begin{equation}\label{Eq:TreeCutDecompositions}
\begin{aligned}
\bbB_4(\grafl,d_1^2d_2^2)
&\cong \bbB_4(\grafl',d_1^4)*_{\bbB_2(\grafl',d_1^2)}
   \bigl(\bbB_2(\grafl',d_1^2)\times\bbB_2(\grafl'',d_2^2)\bigr)
   *_{\bbB_2(\grafl'',d_2^2)}\bbB_4(\grafl'',d_2^4),\\
\bbB_2(\grafl,d_1d_2)
&\cong \bbB_2(\grafl',d_1^2)*\bbB_2(\grafl'',d_2^2),
\end{aligned}
\end{equation}
\begin{equation}\label{Eq:GrapeCutDecompositions}
\begin{aligned}
\bbB_2(\graf,d_1d_2)
&\cong \bbB_2(\graf',d_1^2)*_{\bbB_1(\graf',d_1)}
   \bigl(\bbB_1(\graf',d_1)\times\bbB_1(\graf'',d_2)\bigr)
   *_{\bbB_1(\graf'',d_2)}\bbB_2(\graf'',d_2^2),\\
\bbB_1(\graf,\sfv)
&\cong \bbB_1(\graf',d_1)*\bbB_1(\graf'',d_2).
\end{aligned}
\end{equation}
In the amalgamated products, the paths from the middle to the end basepoints move the particles across \(\sfv\) one at a time. With these paths the maps to the end groups are \((d_i^2)_*\) and \((d_i)_*\), respectively, and the maps to the middle groups are the factor inclusions. In the free products, use the crossing paths from the indicated end basepoints to \(d_1d_2\) and \(\sfv\), respectively.

Suppose that \(\grafl\) has at least one essential vertex and put \(\graf=\graf(\grafl)\). Suppress bivalent vertices and fix a hanging edge \(e\) of \(\grafl\). Cut each edge joining two essential vertices at an interior point and write \(\sfS_{\sfv}\) for the resulting star at \(\sfv\). For each hanging edge \(a\) of \(\grafl\) with essential endpoint \(\sfv\), put
\[A_a^\grafl=(a^2)_*\bbB_2(\sfS_{\sfv},a^2)
\qquad\text{and}\qquad
A_a^\graf=(a)_*\bbB_1(\graf(\sfS_{\sfv}),a).\]
Regard these subgroups as based at \(e^4\) and \(e^2\), respectively, by moving the particles in order along the unique arc from \(e\) to \(a\) in \(\grafl\). Thus we transport a loop \(g\) at the endpoint of \(u\) to \(ugu^{-1}\) at its starting point.

\begin{lemma}\label{lem:pendant-star-factor}
There are free-product decompositions
\[\bbB_4(\grafl,e^4)=\Bigl(\mathop{*}_{a}A_a^\grafl\Bigr)*K_\grafl\qquad\text{and}\qquad
\bbB_2(\graf,e^2)=\Bigl(\mathop{*}_{a}A_a^\graf\Bigr)*K_\graf,\]
where \(a\) ranges over all hanging edges of \(\grafl\) before cutting.
\end{lemma}

\begin{proof}
We prove by induction on the number of essential vertices that for each hanging edge \(e\) the stated decompositions can be chosen to satisfy
\[(e^2)_*\bbB_2(\grafl,e^2)\le A_e^\grafl*K_\grafl\qquad\text{and}\qquad
(e)_*\bbB_1(\graf,e)\le A_e^\graf*K_\graf.\]
Let \(\sfv\) be the essential endpoint of \(e\). Cutting only the edges from \(\sfv\) to other essential vertices gives \(\grafl_0=\sfS_{\sfv}\) and branches \(\grafd_1,\ldots,\grafd_k\). Put \(\grafl_j=\grafl_{j-1}\cup\grafd_j\). At the \(j\)-th cut, let \(c_j\) and \(d_j\) be the new hanging edges of \(\grafl_0\) and \(\grafd_j\), respectively. We treat both decompositions together by taking
\[(\mathsf{X}_j,\mathsf{Y}_i,m)=(\grafl_j,\grafd_i,2)
\qquad\text{or}\qquad
(\graf(\grafl_j),\graf(\grafd_i),1).\]
For hanging edges \(a,b\) of the initial star, let \(p_a:e^m\to a^m\) be the ordered path, with \(p_e\) constant. Write \(b^m p\) for the \(m\)-fold stabilization of a path \(p\) on \(b\). Put
\[u_{ab}=(e^m p_a)(a^m p_b):e^{2m}\longrightarrow a^m b^m,
\qquad \ell_{ab}=u_{ab}u_{ba}^{-1},
\qquad A_a=u_{aa}\bigl((a^m)_*\bbB_m(\mathsf{X}_0,a^m)\bigr)u_{aa}^{-1}.\]
Here \(\ell_{eb}=1\), and for distinct \(a,b\ne e\) the loops \(\ell_{ab}\) are the cycle generators in \Cref{lem:star-stabilization} with reference edge \(e\), up to orientation. Thus \(\bbB_{2m}(\mathsf{X}_0,e^{2m})\) is the free product of the \(A_a\) and a free group containing all \(\ell_{ab}\). This proves the star case.

Let \(x_i:c_i^m\to d_i^m\) be the path along which the particles cross the cut in order, and put
\[
t_i=u_{c_i c_i}(c_i^m x_i)(d_i^m x_i):e^{2m}\longrightarrow d_i^{2m}.
\]
For \(j\ge i\), the inclusion \(\mathsf{Y}_i\hookrightarrow\mathsf{X}_j\) and the change of basepoint along \(t_i\) give
\[D_i=(d_i^m)_*\bbB_m(\mathsf{Y}_i,d_i^m)
\ \le\ \bbB_{2m}(\mathsf{Y}_i,d_i^{2m})
\ \hookrightarrow\ \bbB_{2m}(\mathsf{X}_j,e^{2m}).\]
We identify both groups on the left with their images under this embedding. Continuing along the arc to any original leaf of \(\grafl\) lying in \(\grafd_i\) gives the prescribed transport, since the configuration space of an interval is contractible.

For each edge \(a\) of the initial star that is still a hanging edge of \(\grafl_j\), we claim that
\[
u_{aa}\bigl((a^m)_*\bbB_m(\mathsf{X}_j,a^m)\bigr)u_{aa}^{-1}= A_a * \Bigl(\mathop{*}_{i=1}^j\ell_{a c_i}D_i\ell_{a c_i}^{-1}\Bigr).
\]
Indeed, stabilization along a hanging edge is injective, so the free products in \eqref{Eq:TreeCutDecompositions} and \eqref{Eq:GrapeCutDecompositions} give one new factor at each step. At the \(i\)-th step, write \(c=c_i\), \(d=d_i\), \(x=x_i\), and \(p=p_a^{-1}p_c\). The new factor is \(\bbB_m(\mathsf{Y}_i,d^m)\), transported to the basepoint \(a^m\) along \(px\). The paths satisfy
\[(a^m x)(d^m p)\simeq(c^m p)(c^m x),\qquad
u_{aa}(a^m p)(a^m x)(d^m p)\simeq\ell_{ac}u_{cc}(c^m x).
\]
In the cubical model of \cite[Construction~5.5]{ADCK2020}, the moves in \(p\) and \(x\) occur at the star center and the bivalent cut vertex, respectively. Each pair of moves therefore spans a square, giving the first homotopy. The second follows since \(u_{aa}(a^m p)\simeq u_{ac}\) and \(c^m p\simeq u_{ca}^{-1}u_{cc}\). In the middle product, the final path \(d^m p\) moves only the first coordinate, so loops in the second factor are unchanged. At \(c^m d^m\), these loops represent \(D_i\) after transport along \(d^m x\). This gives the claimed conjugate.

By the amalgams in \eqref{Eq:TreeCutDecompositions} and \eqref{Eq:GrapeCutDecompositions}, attaching \(\bbB_{2m}(\mathsf{Y}_j,d_j^{2m})\) makes \(D_j\) commute with the preceding stabilization image at \(c_j\). Thus \(\bbB_{2m}(\mathsf{X}_k,e^{2m})\) is obtained from
\[\bbB_{2m}(\mathsf{X}_0,e^{2m})*\Bigl(\mathop{*}_{j=1}^k\bbB_{2m}(\mathsf{Y}_j,d_j^{2m})\Bigr)\]
by imposing precisely the relations
\[[A_{c_j},D_j]=1\quad(1\le j\le k)\qquad\text{and}\qquad
[\ell_{c_j c_i}D_i\ell_{c_j c_i}^{-1},D_j]=1\quad(1\le i<j\le k).\]
By induction on \(\grafd_j\) with reference edge \(d_j\), the subgroup \(D_j\) lies in the free product of its local \(d_j\)-factor and the complementary free factor in \(\bbB_{2m}(\mathsf{Y}_j,d_j^{2m})\). Hence all these relations involve only the factors corresponding to the edges \(c_j,d_j\) and the complementary factors. Taking the quotient by these relations leaves the factors corresponding to the original hanging edges as free factors and gives the required \(K_\grafl\) or \(K_\graf\). Finally, setting \(a=e\) and \(j=k\) in the claim gives \(A_e*D_1*\cdots*D_k\), proving both inclusions.
\end{proof}

Write \(V_{\mathrm{ess}}(\grafl)\) for the set of essential vertices and \(d_{\sfw}=\val_\grafl(\sfw)\). Put
\[R_\grafl=\sum_{\sfw\in V(\grafl)}\frac{d_{\sfw}(d_{\sfw}-1)(d_{\sfw}-2)(3d_{\sfw}-7)}{12}
\ge\lvert V_{\mathrm{ess}}(\grafl)\rvert.\]
The summands at vertices of valence at most two vanish, so \(R_\grafl=\sum_{\sfw\in V_{\mathrm{ess}}(\grafl)}r_{d_{\sfw}}\), where \(r_n\) is the rank difference computed above for the \(n\)-star.

\begin{proposition}\label{Prop:SingleEdgeStabilization}
Let \(\grafl\) be a tree with at least one edge and put \(\graf=\graf(\grafl)\). For every hanging edge \(e\) of \(\grafl\), there exist isomorphisms
\[F_e:\bbB_4(\grafl,e^4)*\bbF_{R_\grafl}\longrightarrow\bbB_2(\graf,e^2)\qquad\text{and}\qquad
H_e:\bbB_2(\grafl,e^2)\longrightarrow\bbB_1(\graf,e)\]
such that \(F_e\circ\iota_e\circ(e^2)_*=(e)_*\circ H_e\), where \(\iota_e:\bbB_4(\grafl,e^4)\hookrightarrow\bbB_4(\grafl,e^4)*\bbF_{R_\grafl}\) is the free-product inclusion.
\end{proposition}
\begin{proof}
We proceed by induction on the number of essential vertices. If \(\grafl\) is an interval, then all the groups in the statement are trivial. Otherwise, we use the notation from the proof of \Cref{lem:pendant-star-factor}, with superscripts \(\grafl\) and \(\graf\) for the two choices. Putting \(n=\val_\grafl(\sfv)\), we apply \Cref{cor:star-stabilization} with reference edge \(e\). Reversing the final segments of the basepoint paths gives an isomorphism
\[f:\bbB_4(\grafl_0,e^4)*\bbF_{r_n}\longrightarrow\bbB_2(\graf(\grafl_0),e^2),
\qquad f(A_a^\grafl)=A_a^\graf,\qquad f(\ell_{ab}^\grafl)=\ell_{ab}^\graf.\]
For each \(\grafd_j\), we apply the induction hypothesis only at the hanging edge \(d_j\) to obtain
\[F_{d_j}:\bbB_4(\grafd_j,d_j^4)*\bbF_{R_{\grafd_j}}\longrightarrow\bbB_2(\graf(\grafd_j),d_j^2),
\qquad F_{d_j}(D_j^\grafl)=D_j^\graf.\]
By these identities, \(f*F_{d_1}*\cdots*F_{d_k}\) matches both families of commutation relations in the proof of \Cref{lem:pendant-star-factor} in both directions. Since \(R_\grafl=r_n+\sum_{j=1}^k R_{\grafd_j}\), it induces an isomorphism
\[F_e:\bbB_4(\grafl,e^4)*\bbF_{R_\grafl}\longrightarrow\bbB_2(\graf,e^2)
\quad\text{with}\quad
F_e(A_e^\grafl*D_1^\grafl*\cdots*D_k^\grafl)=A_e^\graf*D_1^\graf*\cdots*D_k^\graf.\]
These are exactly the stabilization images at \(e\). Thus \(H_e=(e)_*^{-1}\circ F_e\circ\iota_e\circ(e^2)_*\) is the required isomorphism, with the inverse taken on the image.
\end{proof}

\begin{theorem}\label{Thm:B_4quasi-isometrictoB_2}
Let \(\grafl\) be a tree with at least one edge and put \(\graf=\graf(\grafl)\). Then \(\bbB_4(\grafl)\qisom\bbB_2(\graf)\).
\end{theorem}

\begin{proof}
For an interval both groups are trivial. Otherwise choose a hanging edge \(e\) incident to an essential vertex \(\sfv\), suppressing bivalent vertices if necessary. By \Cref{lem:pendant-star-factor}, splitting off the factor corresponding to \(e\) gives \(\bbB_4(\grafl)\cong K*\bbF_s\), where \(s=\binom{\val_\grafl(\sfv)-1}{2}\ge1\). The complementary factor \(K\) is infinite since it contains the factor corresponding to another hanging edge, and it is finitely generated as a retract of \(\bbB_4(\grafl)\). By \Cref{Prop:SingleEdgeStabilization} and \Cref{PW},
\[\bbB_2(\graf)\cong K*\bbF_{s+R_\grafl}\qisom K*\bbF_s\cong\bbB_4(\grafl).\qedhere\]
\end{proof}

\Cref{Thm:B_4quasi-isometrictoB_2} has the following two consequences.
\begin{corollary}\label{Cor:B_4QIiffB_2QI}
Let \(\grafl_1,\grafl_2\) be trees, and let \(\graf_i=\graf(\grafl_i)\) for \(i=1,2\). Then \(\bbB_4(\grafl_1)\) and \(\bbB_4(\grafl_2)\) are quasi-isometric if and only if \(\bbB_2(\graf_1)\) and \(\bbB_2(\graf_2)\) are.
\end{corollary}

\begin{corollary}\label{corollary:algorithm for tree 4-braid groups}
There is an algorithm that, given two finite trees \(\grafl_1\) and \(\grafl_2\) with at least one edge each, decides whether \(\bbB_4(\grafl_1)\) and \(\bbB_4(\grafl_2)\) are quasi-isometric.
\end{corollary}
\begin{proof}
The proof is a combination of \Cref{thm:existenceofAlgorithm} and \Cref{Cor:B_4QIiffB_2QI}.
\end{proof}

If \(\grafl\) has at most one essential vertex, then it is an interval or a star up to subdivision, and \(\bbB_4(\grafl)\) is free. Otherwise, \(\graf(\grafl)\) is large, so \(\bbB_2(\graf(\grafl))\) and hence \(\bbB_4(\grafl)\) cannot be quasi-isometric to a free group. To prove the last assertion of \Cref{Mainthm:TBGIntro}, it therefore suffices to realize each quasi-minimal bunch as the quasi-minimal representative of a bunch grown from a tree.

\begin{corollary}\label{Cor:TreeRealization}
The quasi-isometry types of \(2\)-braid groups over large bunches of grapes are precisely those of \(4\)-braid groups over finite trees with at least two essential vertices.
\end{corollary}
\begin{proof}
If \(\grafl\) has at least two essential vertices, then \(\graf(\grafl)\) is large, so one direction follows from \Cref{Thm:B_4quasi-isometrictoB_2}. Conversely, by \Cref{thm:QIminimal} it suffices to consider a quasi-minimal bunch \(\graf=(\sfT,\loops)\). Form a tree \(\grafl\) by adjoining leaves to \(\sfT\) so that each original vertex \(\sfv\) has valence
\[
\val_{\grafl}(\sfv)=
\begin{cases}
3 & \text{if \(\sfv\) is a leaf of \(\sfT\) carrying one grape},\\
4 & \text{if \(\sfv\) is a leaf of \(\sfT\) carrying two grapes},\\
\max\{3,\val_{\sfT}(\sfv)\} & \text{otherwise}.
\end{cases}
\]
The essential vertices of \(\grafl\) are exactly the vertices of \(\sfT\), so there are at least two. In \(\graf(\grafl)\), the only bare twigs are the ones just added. Pruning them recovers the stem \(\sfT\), with \(\binom{3-1}{2}=1\) or \(\binom{4-1}{2}=3\) grapes at each leaf according to its prescribed valence. Taking the rich representative therefore gives \(\graf\) by \Cref{def:richrepresentative}. Hence \(\graf(\grafl)_{\mathsf{min}}\cong\graf\), and \Cref{Thm:B_4quasi-isometrictoB_2,thm:QIminimal} give the converse.
\end{proof}

\appendix
\raggedbottom
\section{Algorithms}\label{appendix:algorithms}

In \Cref{alg:quasi-minimal}, let \(\sfT\) be the stem of the rich representative. If the diameter of \(\sfT\) is even, then let \(V_0\) consist of its central vertex; otherwise, let \(V_0\) consist of the two endpoints of its central twig. Put \(h(\sfv)=d(\sfv,V_0)\).

At each stage of pruning, write \(\graf\) for the current bunch. We call an extended \(\hat{\sfv}\)-component in \(\mathcal B^+(\graf,\sfv)\) \emph{outward} if its unique twig \([\sfv,\sfw]\) incident to \(\sfv\) satisfies \(h(\sfw)>h(\sfv)\). If instead the twig points toward \(V_0\) or is the central twig, then the extended component contains a stem vertex farther from \(\sfv\) than any stem vertex in the other extended components. Thus every redundant substem at \(\sfv\) corresponds to an outward component.

Whenever we prune a redundant substem at \(\sfv\), at least two extended components in the corresponding equivalence class remain. If a stem vertex farthest from a surviving vertex \(\sfx\) is deleted, then we may choose one of these components that meets the path from \(\sfx\) to \(\sfv\) only at \(\sfv\). The corresponding vertex in this component is at the same distance from \(\sfx\), so the maximum distance from \(\sfx\) is unchanged. Since the vertices of \(V_0\) survive, \(V_0\) and hence \(h\) are unchanged on the remaining stem. We can therefore process the vertices in order of nonincreasing \(h\). Once a vertex has been processed, any subsequent pruning either removes it or leaves all its outward components unchanged.
\begin{algorithm}[H]
\caption{Computing the quasi-minimal representative}\label{alg:quasi-minimal}
\begin{algorithmic}
\REQUIRE A large bunch of grapes \(\graf=(\sfT,\loops)\)
\ENSURE Its quasi-minimal representative \(\graf_{\mathsf{min}}\)
\STATE Prune bare twigs until none remain, and then splice the twigs at each bivalent stem vertex carrying no grape.
\STATE Replace each leaf multiplicity \(c\) by \(\min\{c,2\}\) and each non-leaf multiplicity by \(1\).
\STATE Compute \(V_0\) and \(h\) for the resulting stem.
\FORALL{stem vertices \(\sfv\) in order of nonincreasing \(h\)}
    \STATE Group the outward members of \(\mathcal B^+(\graf,\sfv)\) into equivalence classes as in \Cref{Def:Quasi-foldingonSuperrich}.
    \STATE In each class of size at least three, prune all but two of the corresponding substems.
\ENDFOR
\RETURN the resulting bunch of grapes.
\end{algorithmic}
\end{algorithm}

\begin{algorithm}[H]
\caption{Deciding quasi-isometry of \(2\)-braid groups over bunches of grapes}\label{alg:quasi-isom}
\begin{algorithmic}
\REQUIRE Two bunches of grapes \(\graf\) and \(\graf'\)
\ENSURE \TRUE\ if \(\bbB_2(\graf)\qisom\bbB_2(\graf')\), and \FALSE\ otherwise
\IF{exactly one of \(\graf,\graf'\) is large}
    \RETURN \FALSE
\ELSIF{neither is large}
    \STATE Compute the two free ranks \(r,r'\) by \eqref{Eq:FreeRank}.
    \RETURN the truth value of \(\min\{r,2\}=\min\{r',2\}\).
\ELSE
    \STATE Compute \(\graf_{\mathsf{min}}\) and \(\graf'_{\mathsf{min}}\) by \Cref{alg:quasi-minimal}.
    \RETURN the truth value of \(\graf_{\mathsf{min}}\cong\graf'_{\mathsf{min}}\).
\ENDIF
\end{algorithmic}
\end{algorithm}

\bibliographystyle{alpha}
\bibliography{Ref}
\end{document}